\documentclass{amsart}
\usepackage{amsmath,amssymb,amsthm}
\usepackage{pict2e,xcolor}
\usepackage{placeins,longtable,array}
\usepackage[hidelinks]{hyperref}

\numberwithin{equation}{section}
\newtheorem{theorem}{Theorem}[section]
\newtheorem{lemma}[theorem]{Lemma}
\newtheorem{proposition}[theorem]{Proposition}
\newtheorem{corollary}[theorem]{Corollary}
\theoremstyle{definition}
\newtheorem{algorithm}{Algorithm}
\theoremstyle{remark}
\newtheorem{remark}[theorem]{Remark}

\newcommand{\Th}{\mathcal T_h}
\newcommand{\Fh}{\mathcal F_h}
\newcommand{\Hw}{H_w}
\newcommand{\En}[1]{\|#1\|_{E,h}}
\newcommand{\jump}[1]{[\![#1]\!]}
\newcommand{\bv}{\mathbf v}
\newcommand{\bn}{\mathbf n}
\newcommand{\Ak}{\mathcal A}

\hypersetup{pdftitle={Cell accuracy and penalty scaling for least-squares weak Galerkin methods on graded meshes},pdfauthor={Chunmei Wang},
pdfsubject={2020 Mathematics Subject Classification 65N30, 65N12, 35J15, 35D35},
pdfkeywords={weak Galerkin finite element method, least squares, non-divergence form, discrete weak Hessian, graded meshes, Cord\`es condition}}

\begin{document}
\lefthyphenmin=2\relax
\righthyphenmin=3\relax

\title[Cell accuracy and penalty scaling on graded meshes]{Cell accuracy and penalty scaling for least-squares weak Galerkin methods on graded meshes}
\author{Chunmei Wang}
\date{}
\address{Department of Mathematics, University of Florida, Gainesville, FL 32611, USA}
\email{chunmei.wang@ufl.edu}

\begin{abstract}
For elliptic equations in non-divergence form, a least-squares weak
Galerkin solution can have a small reconstructed residual and a large
cell Hessian error. We show how the weights on the value and gradient
traces affect these two quantities. With weights $h_T^{-3}$ and $h_T^{-1}$,
the broken $H^2$ cell error is bounded by the local best Hessian
approximation for every $H^2$ strong solution and cell degree $k\ge2$,
where $h_T$ is the cell diameter. On convex polytopes in
two and three dimensions this bound is independent of grading on conforming,
shape-regular simplicial meshes. It extends to polytopal meshes admitting
such a subdivision with child diameters comparable to the parent diameter.
Bounded, uniformly elliptic
Cord\`es coefficients may jump inside cells. With weights $h_T^5$ and
$h_T^7$, the enriched element gives an $O(h^{k+3})$ reconstructed residual
for smooth solutions. For $k\ge2$ and the identity tensor on simplices,
the energy norm controls the cell and traces together with a sharp factor
$h_{\min}^{-4}$, where $h_{\min}$ is the smallest cell diameter. Tests
include an unfitted jump in two dimensions and a corner singularity with
an anisotropic coefficient jump in three.
\end{abstract}

\maketitle

\section{Introduction}

We consider the second-order elliptic equation in non-divergence form
\begin{equation}\label{model}
 \begin{cases}
  A:D^2u=f & \text{in }\Omega,\\
  u=0 & \text{on }\partial\Omega.
 \end{cases}
\end{equation}
The least-squares weak Galerkin (WG) functional adds two trace penalties
to the squared equation residual. We compare how their scaling affects
the residual and the cell polynomial $u_0$. For degree $k\ge2$ on a
conforming, shape-regular simplicial mesh $\Th$ of a convex polytope
in dimension two or three, the natural weights $h_T^{-3}$ and $h_T^{-1}$ give
\[
 \|u-u_0\|_{H^2(\Th)}
 \le C\left(\sum_{T\in\Th}\inf_{p\in P_k(T)}\|D^2(u-p)\|_T^2\right)^{1/2}.
\]
Here $h_T$ is the cell diameter, $P_k(T)$ is the space of polynomials of
degree at most $k$, and $\|\cdot\|_T$ denotes the $L^2(T)$ norm.
The broken $H^2$ estimate is uniform in the ratio of largest to smallest
cell diameter. Corollary~\ref{cor:polytopal} extends it to polytopal meshes
admitting a matching, shape-regular simplicial subdivision with child
diameters comparable to the parent diameter.

Throughout, $d\in\{2,3\}$. Let $\Omega\subset\mathbb R^d$ be a bounded, connected Lipschitz domain,
polygonal for $d=2$ and polyhedral for $d=3$. We assume that
$f\in L^2(\Omega)$ and that $A=(a_{ij})_{i,j=1}^d$ is a symmetric matrix
with entries in $L^\infty(\Omega)$. For matrices $A$ and $M$ we write
$A:M=\sum_{i,j=1}^d a_{ij}M_{ij}$ and $|M|_F=(M:M)^{1/2}$. We assume
uniform ellipticity, so that for some $0<\alpha\le\beta$,
\[
 \alpha|\xi|^2\le\xi^\top A(x)\xi\le\beta|\xi|^2
 \qquad(\xi\in\mathbb R^d,\ \text{a.e. }x\in\Omega).
\]
A strong solution belongs to $H^2(\Omega)\cap H^1_0(\Omega)$ and
satisfies the equation almost everywhere. One sufficient condition for
strong well-posedness on a bounded convex domain is the Cord\`es
condition
\begin{equation}\label{eq:cordes}
 \frac{|A(x)|_F^2}{(\operatorname{tr}A(x))^2}\le\frac{1}{d-1+\varepsilon}
 \quad\text{a.e. in }\Omega,\qquad 0<\varepsilon\le1 .
\end{equation}
Under these hypotheses, for every $f\in L^2(\Omega)$ there is a unique
strong solution $u$ satisfying $\|u\|_{H^2(\Omega)}\le C\|f\|_{L^2(\Omega)}$
\cite[Theorem~3]{SmearsSuli}. In two dimensions the ellipticity bounds
give \eqref{eq:cordes} with $\varepsilon=2\alpha\beta/(\alpha^2+\beta^2)$.
In three dimensions \eqref{eq:cordes} is an
additional assumption in this sufficient criterion.

\smallskip\noindent\textit{Contributions.}
For $u\in H^{k+1}(\Omega)$, Wang and Zhang~\cite[Theorem~4.3]{WangZhang}
prove a projected energy bound of order $h^{k-1}$ for their smaller
natural-weight element on polytopes. Their proof uses uniform piecewise
continuity of $A$ on the mesh. We obtain the following results.
\begin{enumerate}
\renewcommand{\labelenumi}{\textup{(\roman{enumi})}}
\item \emph{Cell accuracy for every $H^2$ strong solution.}
For $k\ge2$ the natural weights give the displayed best-approximation
bound for both the smaller and enriched elements
(Theorem~\ref{thm:natural}, Remark~\ref{rem:cheap}, and
Corollary~\ref{cor:polytopal}). The tensor $A$ need only be essentially
bounded, uniformly elliptic and satisfy \eqref{eq:cordes}. A coefficient
jump may cut through a cell.
\item \emph{Grading-independent control by the WG traces.}
The discrete Miranda--Talenti inequality of Kawecki and Smears
\cite[Corollary~6.5]{KaweckiSmears} already has a grading-independent
constant. To apply it to a WG triplet $v=\{v_0,v_b,\bv_g\}$ with zero
boundary value trace, set $z=v_0$. If $j_T(v)^2$ is the natural trace
penalty and $j_h(v)^2=\sum_T j_T(v)^2$, we prove
\[
 d_h(z)\le Cj_h(v),\qquad \|\Hw v-D^2z\|_T\le Cj_T(v).
\]
The shared traces control the value and gradient jumps measured by $d_h$.
The second estimate compares the Hessian in the residual with that of the
cell polynomial. Both bounds are uniform in $h/h_{\min}$.
\item \emph{Residual order and full-triplet stability.}
Multiplying both natural penalties by $h_T^8$ ($m=2$) gives the enriched
element a residual of order $k+3$ on the polytopal meshes of
Section~\ref{sec:method} for $u\in H^{k+5}(\Omega)$ and every $k\ge0$
(Theorem~\ref{thm:residual}). For $k\ge2$ and $A=I$ on simplices,
a tangential face mode with zero cell value proves the sharp
$h_{\min}^{-4}$ stability loss for the full triplet
(Theorem~\ref{thm:meshstability}).
\end{enumerate}
\smallskip\noindent\textit{Comparison with scalar DG least squares.}
For $k\ge2$ scalar discontinuous Galerkin (DG) least squares with the
classical cell Hessian satisfies the same cell estimate on both mesh
classes. At $k=0,1$ that Hessian vanishes. The enriched WG face fields give
$\Hw(Q_hu)|_T=\Pi_T D^2u$, the componentwise $P_{k+2}(T)$ projection
used in the residual bound (Lemma~\ref{lem:commute}). For $k=0$ on the
simplicial meshes of Remark~\ref{rem:constantcell}, the natural weights
give $\|(u_{h,-2})_0\|_\Omega\le Ch\|f\|_\Omega$, so the cell field
converges to zero for fixed data. At this degree the $m=2$ estimate
controls the reconstructed residual $\|A:\Hw u_h-f\|_\Omega$.
Table~\ref{tab:numPolygon}(b) measures the projected cell error separately.
On a polytope WG keeps one polynomial per original cell and shares the
traces on its faces. The subdivision in Corollary~\ref{cor:polytopal}
adds no discrete unknowns.

At comparable sparse LU storage in Table~\ref{tab:matchedwork}, scalar DG
least squares gives the smallest cell Hessian error on both benchmarks.
The smaller natural-weight element gives the smallest Hessian error among
the four WG methods. Primal-dual WG gives the smallest cell $L^2$ error
and enriched WG with $m=2$ the smallest residual.
Table~\ref{tab:overview} summarizes the mesh and regularity assumptions.

\begin{table}[!htbp]\centering
\caption{Estimates for the smaller and enriched elements. The first row gives the earlier projected-energy bound. The last row requires a cellwise constant tensor. Corollary~\ref{cor:polytopal} extends the two simplicial cell estimates to polytopes with a compatible subdivision.}
\label{tab:overview}
\footnotesize\setlength{\tabcolsep}{3pt}\renewcommand{\arraystretch}{1.13}
\begin{tabular}{@{}>{\raggedright\arraybackslash}p{.29\linewidth}>{\raggedright\arraybackslash}p{.31\linewidth}>{\raggedright\arraybackslash}p{\dimexpr.40\linewidth-4\tabcolsep\relax}@{}}
\hline
Element and weights & Mesh and solution & Estimate and source\\
\hline
Smaller, $k\ge2$, $m=-2$ & Polytopes, $u\in H^{k+1}$ &
Projected energy \cite[Thm.~4.3]{WangZhang}\\
Either WG, $k\ge2$, $m=-2$ & Graded simplices, $u\in H^2$ &
Cell error (Thm.~\ref{thm:natural}, Rem.~\ref{rem:cheap})\\
Enriched, $k\ge0$, $m=2$ & Polytopes, $u\in H^{k+5}$ &
Residual (Thm.~\ref{thm:residual})\\
Enriched, $k\ge2$, $m=2$ & Quasi-uniform simplices, $u\in H^2$ &
Cell error (Thm.~\ref{thm:cellconstant})\\
\hline
\end{tabular}
\end{table}

\smallskip\noindent\textit{Related methods.} Non-divergence operators occur in the linearization of fully nonlinear
elliptic equations. Neilan, Salgado, and Zhang \cite{NSZ} review the
numerical analysis of this class, including Monge--Amp\`ere equations.
For linear equations, Nochetto and Zhang \cite{NochettoZhang} use a
discrete Aleksandrov--Bakelman--Pucci estimate to analyze a two-scale
method in the maximum norm. For continuous coefficients, interior
penalty formulations with continuous trial functions \cite{FHN} and with
discontinuous trial functions \cite{FNS} control discrete second
derivatives. Under a Cord\`es condition, Smears and S\"uli
\cite[Theorem~9]{SmearsSuli} give a local $hp$ estimate for their
DG method assuming $u|_T\in H^{s_T}(T)$
with $s_T>5/2$. Bonnet, Cangiani,
and Nochetto~\cite{BCN} bound the error of an $H^2$-conforming virtual
element solution on polytopal meshes by conforming and piecewise
polynomial approximation errors. Kawecki and Smears
\cite[Theorem~4.6 and Corollary~4.7]{KaweckiSmears} prove near-best
approximation in a mesh norm with jumps and convergence at $H^2$
regularity for DG and interior penalty approximations of Isaacs
equations with continuous coefficients. Their discrete Miranda--Talenti
estimate already has a grading-independent constant. Their adaptive
analysis \cite{KaweckiSmearsAdaptive} proves convergence for DG and
$C^0$ interior penalty methods on conforming simplicial refinements
in two and three dimensions. The comparison following
Theorem~\ref{thm:natural} gives the scalar DG least-squares argument in
the notation of this paper.
Neilan and Wu~\cite{NeilanWu} also use discrete Miranda--Talenti
estimates for linear and nonlinear equations. Gallistl and S\"uli
\cite{GallistlSuli} treat the Hamilton--Jacobi--Bellman equation with a
mixed method.

Least-squares methods differ in which fields they approximate and which
residuals they minimize. For first-order convection in non-divergence form,
Wang and Zhang~\cite{WangZhangConvection} use a discrete weak gradient
in a least-squares functional on polytopal meshes. Gallistl \cite{Gallistl}
studies a symmetric
formulation based on the strong operator. Qiu and Zhang \cite{QiuZhang}
introduce the gradient as an unknown in a first-order system and use
least-squares indicators for adaptive refinement. Lakkis and Mousavi
\cite{LakkisMousavi} analyze recovery of the gradient alone or of both
the gradient and the Hessian. Li and Yang \cite{LiYang} first compute an
irrotational approximation to the gradient and then recover the solution
in a continuous space. Finite element Hessians also appear in the method
of Lakkis and Pryer \cite{LakkisPryer} and in the error estimates and
adaptive computations of Blechschmidt, Herzog, and Winkler \cite{BHW}.
F\"uhrer \cite{Fuhrer} approximates the Hessian as a separate field in
an ultraweak discontinuous Petrov--Galerkin method for Cord\`es
coefficients, including tests with jumps crossing element interiors.

The WG framework represents the cell value and its
traces by separate polynomial fields \cite{MWY,WangYe}. Weak second
derivatives also occur in biharmonic schemes \cite{wgbih} and polytopal
Morley elements \cite{LWWmorley}. Wang and Wang \cite{pdwg} minimize a
trace penalty subject to discrete equation moments. Their discrete $H^2$
analysis uses strong-problem regularity and uniformly piecewise
continuous coefficients relative to the mesh. Cao, Wang, and
Xu~\cite{CWX} formulate the primal-dual problem as a constrained
$L^p$ minimization. A modified primal-dual method is analyzed
in \cite{Wangmpd}.

Section~\ref{sec:weakhessian} recalls the weak Hessian.
Section~\ref{sec:method} defines the method, proves unique solvability
and characterizes the attainable residual. Section~\ref{sec:estimates}
contains the residual, stability and cell error estimates, and
Section~\ref{sec:numerics} the numerical experiments. Appendices~\ref{app:assembly}--\ref{app:tetra}
give the assembly and solver settings, rank and conditioning diagnostics,
and independent checks for the planar and tetrahedral experiments.

For a Lipschitz domain $D$, we use $\|\cdot\|_{m,D}$ and $|\cdot|_{m,D}$
for Sobolev norms and seminorms. We write $\|\cdot\|_D$ for the $L^2(D)$
norm, set $|\cdot|_{0,D}=\|\cdot\|_D$, and omit $D$ when $D=\Omega$. The
$L^2$ inner products on $D$ and $\partial D$ are $(\cdot,\cdot)_D$ and
$\langle\cdot,\cdot\rangle_{\partial D}$, respectively. We use
componentwise $L^2$ norms for vectors and matrices and write
$M_A=\|\,|A|_F\,\|_{L^\infty(\Omega)}$.

\section{Weak Hessian and discrete weak Hessian}\label{sec:weakhessian}

We recall the weak second derivatives used in \cite{wgbih}. Let $T$ be a
polygon or polyhedron with flat faces and let $\bn=(n_1,\dots,n_d)$ be
its outward unit normal. A weak function on $T$ is a triplet
$v=\{v_0,v_b,\bv_g\}$ in
\[
 W(T)=L^2(T)\times L^2(\partial T)\times[L^2(\partial T)]^d .
\]
The components $v_b$ and $\bv_g=(v_{g1},\dots,v_{gd})$ represent
boundary values of a function and its gradient. They can be chosen
independently of the interior component $v_0$. A function
$w\in H^2(T)$ has the natural embedding
\[
 \iota_Tw=\{w,\,w|_{\partial T},\,(\nabla w)|_{\partial T}\}.
\]

For $i,j=1,\dots,d$, the weak derivative $\partial^2_{ij,w}v$ is the
functional on $H^2(T)$ given by
\begin{equation}\label{eq:weakfunctional}
 \langle\partial^2_{ij,w}v,\varphi\rangle_T
 =(v_0,\partial^2_{ji}\varphi)_T-\langle v_bn_i,\partial_j\varphi\rangle_{\partial T}
 +\langle v_{gi},\varphi n_j\rangle_{\partial T}.
\end{equation}
For an integer $r\ge0$, let $P_r(T)$ denote polynomials of total degree
at most $r$. The discrete weak derivative
$\partial^2_{ij,w,r,T}v\in P_r(T)$ is its $L^2(T)$ Riesz representative
on that polynomial space. Thus, for every $\varphi\in P_r(T)$,
\begin{equation}\label{2.4}
 (\partial^2_{ij,w,r,T}v,\varphi)_T
 =(v_0,\partial^2_{ji}\varphi)_T-\langle v_bn_i,\partial_j\varphi\rangle_{\partial T}
 +\langle v_{gi},\varphi n_j\rangle_{\partial T}.
\end{equation}
If $v_0\in H^2(T)$, integration by parts in \eqref{2.4} gives
\begin{equation}\label{eq:ibp}
 (\partial^2_{ij,w,r,T}v,\varphi)_T
 =(\partial^2_{ij}v_0,\varphi)_T
 -\langle(v_b-v_0)n_i,\partial_j\varphi\rangle_{\partial T}
 +\langle v_{gi}-\partial_iv_0,\varphi n_j\rangle_{\partial T}.
\end{equation}
The $d\times d$ matrix of the derivatives in \eqref{2.4} is the discrete
weak Hessian on $T$. Its off-diagonal entries can differ because the
independent face data enter the two tests differently. For a symmetric
coefficient tensor $A$, the scalar contraction satisfies
$A:M=A:(M+M^\top)/2$ for every matrix $M$. For $A=I$, the trace of the
weak Hessian depends on the face gradient only through its normal
component, as follows by summing the diagonal tests in \eqref{2.4}.

\section{The least-squares weak Galerkin method}\label{sec:method}

Let $\Th$ be a partition of $\Omega$ into polygons in two dimensions or
polyhedra in three dimensions. Let $\Fh$ be the set of mesh faces (edges
when $d=2$) and $\Fh^0$ its subset of interior faces. Every interior
face is an interface between two cells. For $T\in\Th$ let
$h_T=\operatorname{diam}(T)$, $h=\max_{T\in\Th}h_T$, and
$h_{\min}=\min_{T\in\Th}h_T$. We assume the polytopal shape conditions
of \cite{WangYe} giving the uniform trace and inverse inequalities in
Section~\ref{sec:estimates}. We explicitly assume the following covering
property. Each cell lies in a shape-regular simplex $S(T)$ with
$\operatorname{diam}S(T)\le Ch_T$, and there is a mesh-independent
constant $N_*$ such that
\[
 \sum_{T\in\Th}\mathbf 1_{S(T)}(x)\le N_*\qquad
 \text{for almost every }x\in\mathbb R^d .
\]

Fix an integer $k\ge0$. The local space $W_k(T)\subset W(T)$ consists
of triplets with $v_0\in P_k(T)$ in the cell. On each face $e$ of $T$,
the two remaining components satisfy
\[
 v_b|_e\in P_{k+1}(e),\qquad \bv_g|_e\in[P_{k+2}(e)]^d .
\]
Here $P_r(e)$ uses the intrinsic coordinates of the flat face. For an
interior face $e$, let $\jump{\cdot}_e$ be the difference of the two
traces, taken in the same Cartesian coordinates for vector data. Define
\[
 \begin{aligned}
 W_h&=\bigl\{v:\ v|_T\in W_k(T)\ \text{for all }T,\
      \jump{v_b}_e=0,\ \jump{\bv_g}_e=0\ \text{for all }e\in\Fh^0\bigr\},\\
 W_h^0&=\{v\in W_h:\ v_b=0\ \text{on }\partial\Omega\}.
 \end{aligned}
\]
In particular, adjacent cells share the scalar face value and all
components of the face gradient. On the exterior boundary only the
scalar face value is prescribed. For a Hessian test in $P_{k+2}(T)$,
the boundary pairings in \eqref{2.4} test the scalar trace through degree
$k+1$ and the gradient trace through degree $k+2$. The chosen face
spaces reproduce these moments in Lemma~\ref{lem:commute}. For $k\ge2$, Remark~\ref{rem:cheap} discusses a smaller
choice that suffices for the natural-weight analysis.

Take $r=k+2$ in \eqref{2.4}. On each $T$, write
$\Hw v=(\partial^2_{ij,w,k+2,T}v)_{i,j=1}^d$ and define the scalar
operator $L_hv=A:\Hw v$. For triplets $w=\{w_0,w_b,\mathbf w_g\}$ and
$v=\{v_0,v_b,\bv_g\}$ and $m\in\mathbb R$, set
\[
 \begin{aligned}
 a(w,v)&=\sum_{T\in\Th}(L_hw,L_hv)_T,\\
 s_m(w,v)&=\sum_{T\in\Th}\bigl(
 h_T^{2m+1}\langle w_0-w_b,v_0-v_b\rangle_{\partial T}\\
 &\hspace{53pt}{}+h_T^{2m+3}\langle\nabla w_0-\mathbf w_g,
                         \nabla v_0-\bv_g\rangle_{\partial T}\bigr),\\
 B_{h,m}(w,v)&=a(w,v)+s_m(w,v).
 \end{aligned}
\]

\begin{algorithm}[Least-squares weak Galerkin method]
Find $u_{h,m}\in W_h^0$ such that
\begin{equation}\label{fem}
 B_{h,m}(u_{h,m},v)=\sum_{T\in\Th}(f,L_hv)_T\qquad(v\in W_h^0).
\end{equation}
\end{algorithm}

These are the normal equations for minimizing
\begin{equation}\label{eq:functional}
 J_{h,m}(v)=\sum_{T\in\Th}\|L_hv-f\|_T^2+s_m(v,v)\qquad(v\in W_h^0).
\end{equation}
The natural weights correspond to $m=-2$, with minimizer $u_{h,-2}$.
At $m=2$ we abbreviate
$s_2,B_{h,2},J_{h,2},u_{h,2}$ by $s,B_h,J_h,u_h$, respectively.
The associated energy is
\begin{equation}\label{eq:energy}
 \En v=\bigl(B_h(v,v)\bigr)^{1/2}.
\end{equation}

\begin{theorem}[Unique solvability]\label{thm:solvable}
On each fixed mesh, $B_{h,m}$ is symmetric positive definite
on $W_h^0$ for each $k\ge0$ and $m\in\mathbb R$ under the stated boundedness and uniform ellipticity
assumptions on $A$. Thus \eqref{eq:energy} is a norm on $W_h^0$, and
\eqref{fem} has a unique solution for every $f\in L^2(\Omega)$.
\end{theorem}

\begin{proof}
The form $B_{h,m}$ is symmetric and all face weights are positive. If
$B_{h,m}(v,v)=0$, then $L_hv=0$ in every cell and
\[
 v_0=v_b,\qquad \nabla v_0=\bv_g\qquad\text{on }\partial T\quad(T\in\Th).
\]
Since $v_b$ is shared, the interior traces of $v_0$ agree. The exterior
trace vanishes, so the piecewise polynomial $v_0$ belongs to
$H^1_0(\Omega)$, with weak gradient given by its elementwise gradient.
Each component of this gradient has matching traces across interior
faces because $\bv_g$ is shared. Applying the same $H^1$ gluing argument
componentwise yields $v_0\in H^2(\Omega)$. In both applications, the
interior face terms cancel in elementwise integration by parts against a
smooth compactly supported test function.

For $k=0,1$ the cell Hessian of $v_0$ is zero. The gluing argument shows
that its distributional Hessian is also zero, hence $v_0$ is affine on
$\Omega$. The homogeneous trace forces this affine function to vanish.
This argument uses only the face penalties. For $k\ge2$, each entry of
$D^2(v_0|_T)$ belongs to $P_{k-2}(T)\subset P_{k+2}(T)$. The matching
traces in \eqref{eq:ibp} therefore give $\Hw v=D^2(v_0|_T)$ on each
cell. The weak derivatives of $v_0$ of orders zero, one and two are
polynomials on each cell of a fixed finite mesh and hence essentially
bounded. Thus $v_0\in W^{2,\infty}(\Omega)$. On this Lipschitz domain it
has a continuous representative on $\overline\Omega$ with zero boundary
values. Since $A:D^2v_0=0$ almost everywhere, the
Aleksandrov--Bakelman--Pucci maximum principle applied to $v_0$ and
$-v_0$ gives $v_0=0$ \cite[Theorem~9.1]{GT}. In both cases the trace
identities force $v_b=0$ and $\bv_g=0$. The conclusion follows by
finite-dimensional linear algebra.
\end{proof}

\subsection{The attainable residual and the constrained limit}
On a fixed mesh, let $Y_h=L_h(W_h^0)\subset L^2(\Omega)$ and let
$P_{Y_h}$ be its orthogonal projector. For $r\ge0$ write
$Z_{r,h}=\prod_{T\in\Th}P_r(T)$ and denote its scalar $L^2$ projector by
$\pi_{r,h}$. The residual splits exactly as
\[
 \|L_hv-f\|^2=\|L_hv-P_{Y_h}f\|^2+\|(I-P_{Y_h})f\|^2 .
\]
The second term depends only on the data and the image space. A
polynomial space containing $Y_h$ yields a lower bound on this term.

\begin{proposition}[Range and vanishing penalty]\label{prop:range}
If $A$ is constant on each cell and the strong Dirichlet problem is
solvable for every $L^2$ load, then $Y_h=Z_{k+2,h}$ for every $k\ge0$.
In particular this holds on a convex domain under \eqref{eq:cordes}. For
general $A$, fix any face penalty $S$ obtained by multiplying the local
penalties in $s$ by positive numbers. Let $v_\delta$ minimize
$\|L_hv-f\|^2+\delta S(v,v)$ over $W_h^0$, $\delta>0$. As
$\delta\downarrow0$, $v_\delta$ converges to the unique solution $v_*$ of
\[
 \min\{S(v,v):\ v\in W_h^0,\ L_hv=P_{Y_h}f\}.
\]
\end{proposition}

\begin{proof}
For a cellwise constant tensor, $Y_h\subset Z_{k+2,h}$. Given
$g\in Z_{k+2,h}$, choose a strong solution $w$ with $A:D^2w=g$. Its
cell, value-trace and gradient-trace projections form
$Q_hw\in W_h^0$. The commuting identity of Lemma~\ref{lem:commute}
gives $L_hQ_hw=\pi_{k+2,h}(A:D^2w)=g$. For the limit, $S$ is positive
definite on $\ker L_h$ by the kernel argument in
Theorem~\ref{thm:solvable}. The constraint is feasible by definition of
$Y_h$, and the minimum on its affine space is unique. Comparison with
$v_*$ gives
\[
 \|L_hv_\delta-P_{Y_h}f\|^2+\delta S(v_\delta,v_\delta)\le\delta S(v_*,v_*).
\]
This bounds $v_\delta$ in the fixed-mesh norm
$(\|L_hv\|^2+S(v,v))^{1/2}$. Every limit point satisfies the constraint
and minimizes $S$, which proves convergence.
\end{proof}

The limit is a constrained weak Galerkin method. Its multiplier acts on
$Y_h$. The method of Wang and Wang \cite{pdwg} instead prescribes
moments in a space between $P_{k-2}$ and $P_{k-1}$ and uses $P_k$ value
traces and $[P_{k-1}]^d$ gradient traces for $k\ge2$.

When all cell diameters agree, changing the exponent rescales a fixed
penalty $S$. Two distinct positive scalings have the same minimizer
precisely when that minimizer fits the least-squares residual optimally
and has zero penalty. Indeed, subtracting the normal equations gives
$S(v,w)=0$ for all $w$, and either equation then gives residual
optimality. The converse follows directly from the objective. On a
graded mesh the exponent also changes the relative weights of cells.

For a cellwise affine $A$, the inclusion $Y_h\subset Z_{k+3,h}$ can be
strict. For instance, $A(x)=(1+x_1)I$ on the unit square gives
$Y_h=(1+x_1)Z_{k+2,h}$ by the identity-tensor case. The constant
polynomial $1$ is outside this image. Section~\ref{sec:numerics} tests
the rank for this tensor and for a different affine tensor.

\section{Cell stability, approximation and residual estimates}\label{sec:estimates}

For each cell $T$, let $Q_0$ be the $L^2(T)$ projection onto $P_k(T)$.
On a face $e$, let $Q_b$ and $Q_g$ be the $L^2(e)$ projections onto
$P_{k+1}(e)$ and $[P_{k+2}(e)]^d$, respectively. For $w\in H^2(T)$ write
\[
 (Q_hw)|_T=\{Q_0w,\ Q_bw,\ Q_g(\nabla w)\},
\]
where the face projections act on the corresponding traces. For
$w\in H^2(\Omega)$ these projections give a member of $W_h$, since the
traces of both $w$ and $\nabla w$ agree across interior faces. If
$w\in H^1_0(\Omega)$ as well, then $Q_hw\in W_h^0$. We write $\Pi_T$ for
the $L^2(T)$ projection onto $P_{k+2}(T)$, applied componentwise to
matrices, and define the cellwise projection by
$(\Pi_h G)|_T=\Pi_T(G|_T)$. We denote the cell projection error
$u-Q_0u$ by $\zeta_h$.

The mesh assumptions give the trace inequality
\begin{equation}\label{eq:trace}
 \|\phi\|_{\partial T}^2\le C\bigl(h_T^{-1}\|\phi\|_T^2+h_T|\phi|_{1,T}^2\bigr)
 \qquad(\phi\in H^1(T))
\end{equation}
and the inverse inequality $|p|_{1,T}\le C_rh_T^{-1}\|p\|_T$ for
$p\in P_r(T)$ of fixed degree \cite{WangYe}. Constants in the
approximation estimates may depend on the fixed degree, dimension,
domain, and mesh regularity, and are independent of $h$.

\begin{lemma}[Polynomial approximation]\label{lem:approx}
Let $P^{(r)}_T$ be the $L^2(T)$ projection onto $P_r(T)$, where $r\ge0$.
For $w\in H^{r+1}(\Omega)$ and each integer $0\le j\le\min\{2,r+1\}$,
\begin{equation}\label{eq:approx}
 \sum_{T\in\Th}h_T^{2j}|w-P^{(r)}_Tw|_{j,T}^2\le Ch^{2(r+1)}|w|_{r+1,\Omega}^2 .
\end{equation}
\end{lemma}

\begin{proof}
Extend $w$ to $\widetilde w\in H^{r+1}(\mathbb R^d)$ by a bounded Sobolev
extension for the Lipschitz domain $\Omega$. On the shape-regular
simplex $S(T)$ choose $p\in P_r(S(T))$ by polynomial approximation
\cite{BrennerScott,WangYe}, so that
\[
 |\widetilde w-p|_{j,S(T)}\le Ch_T^{r+1-j}|\widetilde w|_{r+1,S(T)}
 \qquad(0\le j\le\min\{2,r+1\}).
\]
The projection fixes $p|_T$ and is contractive in $L^2(T)$. Applying the
polynomial inverse inequality successively when $j=1,2$ gives
\[
 |w-P^{(r)}_Tw|_{j,T}\le|w-p|_{j,T}+Ch_T^{-j}\|P^{(r)}_T(p-w)\|_T
 \le Ch_T^{r+1-j}|\widetilde w|_{r+1,S(T)} .
\]
After multiplication by $h_T^j$, squaring and summing, the bounded
overlap of the simplices and the extension bound first give the
estimate with $\|w\|_{r+1,\Omega}$ on the right. On the fixed domain
choose $p_\Omega\in P_r$ with $\|w-p_\Omega\|_{r+1,\Omega}\le C_\Omega|w|_{r+1,\Omega}$
by the higher-order Poincar\'e inequality on $\Omega$. Applying the
preceding projection estimate to $w-p_\Omega$ proves \eqref{eq:approx},
since every cell projection fixes $p_\Omega$.
\end{proof}

\begin{lemma}[Commuting weak Hessian]\label{lem:commute}
For every $T\in\Th$ and $w\in H^2(T)$,
\begin{equation}\label{eq:commute}
 \Hw(Q_hw)=\Pi_TD^2w=\Hw(\iota_Tw)\qquad\text{on }T.
\end{equation}
\end{lemma}

\begin{proof}
Let $\varphi\in P_{k+2}(T)$. In \eqref{2.4}, the interior test
$\partial^2_{ji}\varphi$ belongs to $P_k(T)$. On each flat face $e$,
$n_i\partial_j\varphi$ belongs to $P_{k+1}(e)$ and $n_j\varphi$ belongs
to $P_{k+2}(e)$, since the normal is constant there. The three
projection identities thus replace $Q_0w$, $Q_bw$, and $(Q_g\nabla w)_i$
by $w$, $w$, and $\partial_iw$ in the respective pairings. The result
equals $(\partial^2_{ij}w,\varphi)_T$ by integration by parts, which
gives both equalities in \eqref{eq:commute}.
\end{proof}

\noindent\textit{Regularity for the residual estimate.}
To bound the $L^2$ error of the $P_{k+2}(T)$ projection of $D^2u$ by
$O(h^{k+3})$, the standard approximation estimate uses $k+3$ derivatives
of the Hessian. This accounts for the $H^{k+5}$ assumption on $u$
($H^7$ for quadratic cells). The trace estimate uses only derivatives
through order $\max\{2,k+1\}$. A smooth manufactured solution is
compatible with a bounded discontinuous coefficient by taking $f=A:D^2u$.
For a general $H^2$ strong solution, Corollary~\ref{cor:limited} gives
residual convergence.

\begin{theorem}[Residual and projected error]\label{thm:residual}
Let $u\in H^{k+5}(\Omega)\cap H^1_0(\Omega)$ solve \eqref{model}, and
let $u_h$ solve \eqref{fem} with $m=2$. For fixed $k\ge0$ set
$\nu_k=\max\{2,k+1\}$. Then
\begin{equation}\label{est1}
 \bigl(J_h(u_h)+\En{Q_hu-u_h}^2\bigr)^{1/2}
 \le Ch^{k+3}\bigl(M_A|u|_{k+5,\Omega}+\|u\|_{\nu_k,\Omega}\bigr).
\end{equation}
For $k=0$ we use $h\le1$ in this compact bound. The constant depends on
the degree, dimension, domain, and mesh regularity. In particular,
\eqref{est1} bounds each of $\|A:\Hw u_h-f\|_{L^2(\Omega)}$,
$s(u_h,u_h)^{1/2}$, and $\En{Q_hu-u_h}$ by the same right-hand side.
\end{theorem}

\begin{proof}
For any $w_h\in W_h^0$, set $\delta_h=w_h-u_h$. Testing \eqref{fem} with
$\delta_h$ gives
\[
 \sum_{T\in\Th}(L_hu_h-f,L_h\delta_h)_T+s(u_h,\delta_h)=0 .
\]
Expanding the squares in \eqref{eq:functional} and using this
orthogonality yields
\begin{equation}\label{eq:orth}
 J_h(w_h)=J_h(u_h)+\En{w_h-u_h}^2 .
\end{equation}
Take $w_h=Q_hu$. Since $f=A:D^2u$, Lemma~\ref{lem:commute} gives the
exact identity
\begin{equation}\label{eq:identity}
 J_h(u_h)+\En{Q_hu-u_h}^2
 =\sum_{T\in\Th}\|A:(\Pi_TD^2u-D^2u)\|_T^2+s(Q_hu,Q_hu).
\end{equation}
Since $A$ acts after the Hessian projection, the Frobenius inequality
and \eqref{eq:approx} with $r=k+2$, $j=0$, applied to the entries of
$D^2u$, give
\begin{equation}\label{eq:hessproj}
 \begin{aligned}
 \sum_{T\in\Th}\|A:(\Pi_TD^2u-D^2u)\|_T^2
 &\le M_A^2\sum_{T\in\Th}\|\Pi_TD^2u-D^2u\|_T^2\\
 &\le CM_A^2h^{2k+6}|u|_{k+5,\Omega}^2 .
 \end{aligned}
\end{equation}

It remains to estimate the stabilization in \eqref{eq:identity}.
On every face, $Q_b$ fixes the trace of $Q_0u$ and
$Q_g$ fixes the trace of $\nabla Q_0u$. Therefore
\[
 Q_0u-Q_bu=-Q_b\zeta_h,\qquad \nabla Q_0u-Q_g(\nabla u)=-Q_g(\nabla\zeta_h)
 \qquad\text{on }\partial T .
\]
Facewise $L^2$ contractivity followed by \eqref{eq:trace} applied to $\zeta_h$
and to the components of $\nabla\zeta_h$ gives
\begin{equation}\label{eq:stabbound}
 \begin{split}
 s(Q_hu,Q_hu)&\le\sum_{T\in\Th}\bigl(h_T^5\|\zeta_h\|_{\partial T}^2+h_T^7\|\nabla\zeta_h\|_{\partial T}^2\bigr)\\
 &\le C\sum_{T\in\Th}\bigl(h_T^4\|\zeta_h\|_T^2+h_T^6|\zeta_h|_{1,T}^2+h_T^8|\zeta_h|_{2,T}^2\bigr).
 \end{split}
\end{equation}
For $k\ge1$, bound the common factor $h_T^4$ on the last line by $h^4$.
Applying \eqref{eq:approx} with $r=k$ and $j=0,1,2$ yields
\begin{equation}\label{eq:stabk1}
 s(Q_hu,Q_hu)\le Ch^{2k+6}|u|_{k+1,\Omega}^2 .
\end{equation}
For $k=0$, $Q_0u$ is constant on $T$, so $D^2\zeta_h=D^2u$ there. Use
\eqref{eq:approx} with $r=0$ and $j=0,1$ for the first two terms in
\eqref{eq:stabbound} and sum the last term directly. This gives
\begin{equation}\label{eq:stabk0}
 s(Q_hu,Q_hu)\le C\bigl(h^6|u|_{1,\Omega}^2+h^8|u|_{2,\Omega}^2\bigr).
\end{equation}
For $h\le1$ the right-hand side of \eqref{eq:stabk0} is bounded by
$Ch^6\|u\|_{2,\Omega}^2$. Inserting \eqref{eq:hessproj} and the
respective stabilization bound into \eqref{eq:identity} proves
\eqref{est1}.
\end{proof}

The identity \eqref{eq:identity} uses only least-squares orthogonality
and the commuting projection. It holds for any strong solution in
$H^2(\Omega)\cap H^1_0(\Omega)$, before any approximation or stability
bound is applied. In particular the contraction error on its right is
bounded by $M_A$ times the best elementwise $L^2$ approximation error of
$D^2u$ in $[P_{k+2}]^{d\times d}$.

For a local version, suppose in addition that each cell is star-shaped
with respect to a ball of radius $\rho h_T$, with $\rho>0$ fixed. The
local Bramble--Hilbert estimate \cite[Chapter~4]{BrennerScott} and the
inverse estimate used in Lemma~\ref{lem:approx} give
\[
 |w-P^{(r)}_Tw|_{j,T}\le Ch_T^{r+1-j}|w|_{r+1,T},\qquad 0\le j\le\min\{2,r+1\}.
\]
For a global strong solution with $D^2u\in H^{k+3}(T)$ on each cell, the
local bounds in \eqref{eq:hessproj} and \eqref{eq:stabbound} take the
form
\[
 \begin{aligned}
 \sum_T\|A:(\Pi_TD^2u-D^2u)\|_T^2&\le CM_A^2\sum_Th_T^{2k+6}|D^2u|_{k+3,T}^2,\\
 s(Q_hu,Q_hu)&\le
 \begin{cases}
  C\sum_Th_T^{2k+6}|u|_{k+1,T}^2, & k\ge1,\\[2pt]
  C\sum_T\bigl(h_T^6|u|_{1,T}^2+h_T^8|u|_{2,T}^2\bigr), & k=0.
 \end{cases}
 \end{aligned}
\]
Higher derivatives may therefore jump across fitted faces.

\begin{corollary}[Energy of the error with the exact traces]\label{cor:exacttraces}
Under the assumptions of Theorem~\ref{thm:residual}, embed $u$ cellwise
as $(\iota u)|_T=\iota_T(u|_T)$. Extend the expression
\eqref{eq:energy} to triplets with $H^2$ cell interiors and $L^2$ face
data using \eqref{2.4} with $r=k+2$. Then
\begin{equation}\label{eq:exacttraces}
 \En{\iota u-u_h}\le Ch^{k+3}\bigl(M_A|u|_{k+5,\Omega}+\|u\|_{\nu_k,\Omega}\bigr).
\end{equation}
\end{corollary}

\begin{proof}
The extended energy is a seminorm, being the norm of a tuple of linear
residuals. Lemma~\ref{lem:commute} implies $\Hw(\iota u-Q_hu)=0$. Both
trace discrepancies of $\iota u$ vanish, so
$\En{\iota u-Q_hu}=s(Q_hu,Q_hu)^{1/2}$. Hence
\[
 \En{\iota u-u_h}\le s(Q_hu,Q_hu)^{1/2}+\En{Q_hu-u_h}.
\]
Apply \eqref{eq:stabk1} or \eqref{eq:stabk0} to the first term and
\eqref{est1} to the second.
\end{proof}

\subsection{Norm comparison and stability}
For a triplet $v\in W_h^0$ set
\[
 \begin{aligned}
 j_T(v)^2&=h_T^{-3}\|v_0-v_b\|_{\partial T}^2+h_T^{-1}\|\nabla v_0-\bv_g\|_{\partial T}^2,
 \qquad j_h(v)^2=\sum_{T\in\Th}j_T(v)^2,\\
 \|v\|_{2,h}^2&=\|D_h^2v_0\|_\Omega^2+j_h(v)^2,
 \end{aligned}
\]
where $D_h^2$ is the cellwise Hessian. These are the face weights used
in second-derivative scaling \cite{pdwg}. If $\|v\|_{2,h}=0$, the trace
gluing in Theorem~\ref{thm:solvable} makes $v_0$ affine on $\Omega$. Its
boundary trace is zero, so $v_0$ and both face fields vanish. Thus
$\|\cdot\|_{2,h}$ is a norm, and
\begin{equation}\label{eq:sj}
 s(v,v)=\sum_{T\in\Th}h_T^8j_T(v)^2 .
\end{equation}

\begin{remark}[Effect of the penalty weights]\label{rem:scaling}
The family in \eqref{eq:functional} satisfies
$s_m(v,v)=\sum_Th_T^{2m+4}j_T(v)^2$. Write
$\|v\|_{E,h,m}=B_{h,m}(v,v)^{1/2}$. Least-squares orthogonality gives
\eqref{eq:identity} with these substitutions. Set $\mu_{k,m}=k+m+1$ for any $m\in\mathbb R$. On the meshes of Section~3, for $h\le1$
and the smooth solution of Theorem~\ref{thm:residual}, all $k\ge0$
satisfy
\[
 \begin{split}
 &\bigl(J_{h,m}(u_{h,m})+\|Q_hu-u_{h,m}\|_{E,h,m}^2\bigr)^{1/2}\\
 &\qquad\le C\Bigl(M_Ah^{k+3}|u|_{k+5,\Omega}
 +\bigl(\max_{T\in\Th}h_T^{\mu_{k,m}}\bigr)\|u\|_{\nu_k,\Omega}\Bigr).
 \end{split}
\]
To see the dependence on $k$ and $m$, apply the face projection and
trace estimates from \eqref{eq:stabbound} to obtain
$j_T(Q_hu)^2\le C\sum_{i=0}^2h_T^{2i-4}|\zeta_h|_{i,T}^2$. For $k\ge1$, the
local approximation argument on the covering simplex $S(T)$ in
Lemma~\ref{lem:approx} bounds $j_T(Q_hu)$ by
$Ch_T^{k-1}|\widetilde u|_{k+1,S(T)}$, where $\widetilde u$ is the
Sobolev extension used in that lemma. On a shape-regular simplex one can
take $S(T)=T$ and use $|u|_{k+1,T}$ directly. For $k=0$, approximating
$u$ by a constant bounds $\|\zeta_h\|_T$ by $Ch_T|\widetilde u|_{1,S(T)}$,
while $\nabla\zeta_h=\nabla u$ and $D^2\zeta_h=D^2u$. This gives
\[
 j_T(Q_hu)^2\le C\bigl(h_T^{-2}|\widetilde u|_{1,S(T)}^2+|u|_{2,T}^2\bigr).
\]
Multiplying by $h_T^{2m+4}$, summing with the bounded overlap of $S(T)$
and using \eqref{eq:hessproj} in the least-squares identity gives the
stated bound.

On a quasi-uniform family the resulting order is $\min\{k+3,k+m+1\}$.
The same order holds on graded meshes when $\mu_{k,m}\ge0$.
When $\mu_{k,m}<0$, the maximum in the face term equals
$h_{\min}^{\mu_{k,m}}$ and can grow under refinement. Thus $m=2$ is the smallest exponent for which this
estimate reaches the Hessian projection order. Comparison with the zero
trial function also bounds the scalar residual by $\|f\|_\Omega$ for
every $m$.
\end{remark}

\begin{proposition}[Sharp growth of the constant-cell projected error]\label{prop:growth}
Let $k=0$ and $m<-1$. Under the smoothness hypotheses of
Theorem~\ref{thm:residual}, take a nonconstant solution on a
quasi-uniform family of the meshes of Section~3. Then
$\|Q_hu-u_{h,m}\|_{E,h,m}\asymp h^{m+1}$ as $h\to0$.
\end{proposition}

\begin{proof}
Since $u\in H^5(\Omega)\subset C^1(\overline\Omega)$ for $d\le3$ and $u$
is nonconstant, we may choose interior balls $B'\Subset B\Subset\Omega$,
a unit vector $\mathbf t$, and $b>0$ such that $\nabla u\cdot\mathbf
t\ge b$ on $B$. The face gradient projection preserves constants. On any
cell $T\subset B$, its face averages and the Cauchy--Schwarz inequality
give $\|Q_g\nabla u\|_{\partial T}^2\ge b^2|\partial T|$. Here
$\nabla Q_0u=0$. The divergence theorem gives $d|T|\le h_T|\partial T|$.
Since $2m+2<0$ and the cells contained in $B$ cover $B'$ up to a null
set for small $h$, the gradient part of the penalty satisfies
\[
 s_m(Q_hu,Q_hu)\ge d\,b^2\sum_{T\subset B}h_T^{2m+2}|T|\ge d\,b^2|B'|h^{2m+2}.
\]
Optimality gives $J_{h,m}(u_{h,m})\le J_{h,m}(0)=\|f\|_\Omega^2$.
Subtracting this bound in \eqref{eq:identity} shows that
$\|Q_hu-u_{h,m}\|_{E,h,m}^2\ge d\,b^2|B'|h^{2m+2}-\|f\|_\Omega^2$.
Combining this inequality with the upper bound in
Remark~\ref{rem:scaling} proves the assertion. In particular the
projected energy error grows at order $h^{-1}$ for the natural weights.
\end{proof}

\begin{lemma}[Discrete Miranda--Talenti inequality of Kawecki and Smears]\label{lem:dmt}
Let $\Omega$ be a bounded convex polytope in dimension $d=2$ or $3$,
and let $\Th$ be a conforming shape-regular simplicial mesh. For a
piecewise polynomial $z$ of degree at most $k$, $k\ge2$, put
$h_e=\operatorname{diam}(e)$ and
\[
 d_h(z)^2=\sum_{e\in\Fh^0}h_e^{-1}\|\jump{\nabla_hz}\|_e^2
          +\sum_{e\in\Fh}h_e^{-3}\|\jump z\|_e^2 .
\]
On an interior face a jump is the difference of the two traces.
On a boundary face $\jump z$ is the single trace. With
$\Delta_h z=\operatorname{tr}(D_h^2z)$, the absolute difference of the
two norms satisfies
\begin{equation}\label{eq:dmt}
 \Bigl|\,\|D_h^2z\|_\Omega-\|\Delta_hz\|_\Omega\,\Bigr|
 \le C_{\rm MT}d_h(z).
\end{equation}
The constant $C_{\rm MT}$ depends only on $d$, $k$, the shape regularity and
$\Omega$, independently of $h$ and $h/h_{\min}$.
\end{lemma}

\begin{proof}
Apply \cite[Corollary~6.5, (6.17)]{KaweckiSmears} to their
space $V_{\mathcal T}^0$ of discontinuous piecewise
polynomials, defined in their (3.4), with $s=0$ and $p=k$. The left
side of (6.17) is the absolute difference of the two $L^2$ norms.
Their jump seminorm (3.5) sums gradient jumps over interior faces and
value jumps over all faces, as in $d_h$. By shape regularity their face
size $|e|^{1/(d-1)}$ is comparable to $h_e$. This changes only the
constant multiplying $d_h$ and preserves the unit coefficient of
$\|\Delta_h z\|_\Omega$. Their Remark~4.4 describes the domain dependence.
On each boundary face $e$, scaling the inverse inequality for
$z|_e\in P_k(e)$ gives $\|\nabla_e z\|_e\le C h_e^{-1}\|z\|_e$ for
the tangential gradient. Since $\jump z=z$ there, the boundary value
penalty also gives
\[
 \sum_{e\in\Fh\setminus\Fh^0}h_e^{-1}\|\nabla_e z\|_e^2
 \le C\sum_{e\in\Fh\setminus\Fh^0}h_e^{-3}\|\jump z\|_e^2
 \le C d_h(z)^2 .
\]
\end{proof}

\begin{theorem}[Stability in a discrete second-derivative norm]\label{thm:meshstability}
Define
\[
 c_h=\inf_{0\ne v\in W_h^0}\frac{\En v}{\|v\|_{2,h}} .
\]
\smallskip\noindent\textup{(a) Polytopal meshes.}
On the meshes of Section~\ref{sec:method}, $c_h\ge h_{\min}^4$ for
$k=0,1$. If $A=I$, all cells have diameter $h$, and there is an interior
face, then $c_h\le h^4$ for every $k\ge0$, with equality for $k=0,1$.

\smallskip\noindent\textup{(b) Simplicial meshes.}
Suppose that $\Omega$ is a convex polytope, the mesh is a conforming
shape-regular simplicial partition, and $A$ satisfies \eqref{eq:cordes}.
For $k\ge2$,
\begin{equation}\label{eq:stability}
 \|v\|_{2,h}\le C\bigl(\|L_hv\|_\Omega+j_h(v)\bigr)\quad
 \text{for all }v\in W_h^0,\qquad
 c_h\ge C^{-1}\min\{1,h_{\min}^4\}.
\end{equation}
Here $C$ can depend on $\Omega$, the shape regularity, $k$, the
ellipticity bounds, and $\varepsilon$, independently of the mesh size.
In particular, for $A=I$ on conforming shape-regular simplicial meshes
of a convex polytope with $h\le1$, $c_h\asymp h_{\min}^4$ for every
$k\ge0$, with constants independent of the grading.
\end{theorem}

\begin{proof}
\textit{Part (a).} For $k=0,1$, $D_h^2v_0=0$ and $\|v\|_{2,h}=j_h(v)$, so the lower bound
follows from \eqref{eq:sj}. To obtain the upper bound, take
$v_0=v_b=0$ and choose $\bv_g$ to be one fixed unit tangent to an
interior face $e$ on that face and zero on all other faces. When $A=I$,
summing the diagonal equations in \eqref{2.4} gives
$(L_hv,\varphi)_T=\langle\bv_g\cdot\bn,\varphi\rangle_{\partial T}=0$ for
every polynomial test. Here $L_hv$ is itself a test polynomial, so
$L_hv=0$. With common diameter $h$, the two cells incident to $e$ give
$\En v^2=2h^7|e|$ and $\|v\|_{2,h}^2=2h^{-1}|e|$, where $|e|$ is the
face measure. Their norm ratio is $h^4$ for every $k$.

\textit{Part (b).} Set $z=v_0$. The single-valued face traces and
$v_b=0$ on the boundary give $d_h(z)\le Cj_h(v)$ by the triangle
inequality and comparability of adjacent face and cell diameters.
In Lemma~\ref{lem:dmt} the coefficient of $\|\Delta_hz\|_\Omega$ in the
upper bound for $\|D_h^2z\|_\Omega$ is one. This permits the Cord\`es
absorption below. Set $B_{ij}=(\Hw v-D^2z)_{ij}$ on $T$. Since
$B_{ij}\in P_{k+2}(T)$, take $\varphi=B_{ij}$ in \eqref{eq:ibp}.
Inverse trace estimates for $\nabla B_{ij}$ and $B_{ij}$ give
\[
 \|B_{ij}\|_T^2
 \le C\bigl(h_T^{-3/2}\|z-v_b\|_{\partial T}
            +h_T^{-1/2}\|\nabla z-\bv_g\|_{\partial T}\bigr)\|B_{ij}\|_T .
\]
Summing the squared component bounds gives $\|\Hw v-D^2z\|_T\le Cj_T(v)$.
Set $\gamma_A=\operatorname{tr}(A)/|A|_F^2$. Uniform ellipticity bounds
$\gamma_A$, and the Cord\`es condition gives
$|I-\gamma_A A|_F^2=d-(\operatorname{tr}A)^2/|A|_F^2\le1-\varepsilon$
pointwise. Inserting $I=(I-\gamma_A A)+\gamma_A A$ into $\Delta_hz$ and using
$A:D_h^2z=L_hv+A:(D_h^2z-\Hw v)$ yields
\[
 \|\Delta_hz\|_\Omega\le\sqrt{1-\varepsilon}\,\|D_h^2z\|_\Omega
 +\|\gamma_A\|_\infty\bigl(\|L_hv\|_\Omega+CM_Aj_h(v)\bigr).
\]
Inserting this bound into \eqref{eq:dmt} and absorbing
$\sqrt{1-\varepsilon}\,\|D_h^2z\|_\Omega$ gives the first
inequality in \eqref{eq:stability}. For the
second, use $\|L_hv\|_\Omega\le\En v$ and the bound
$j_h(v)\le h_{\min}^{-4}\En v$ from \eqref{eq:sj}. For $A=I$, take a face $e$ of a smallest simplex. A boundary face is
also admissible because the gradient trace is free there. Denote by
$\mathcal T(e)$ the one or two simplices incident to $e$. Their diameters
are comparable to $h_{\min}$ by shape regularity. The tangential mode
therefore has squared norm ratio
\[
 \frac{\En v^2}{\|v\|_{2,h}^2}
 =\frac{\sum_{T\in\mathcal T(e)}h_T^7}
        {\sum_{T\in\mathcal T(e)}h_T^{-1}}\le C h_{\min}^8 .
\]
Together with the lower bound this proves the last assertion. The
mode has $v_0=0$, so it measures stability of the full triplet.
\end{proof}

\begin{corollary}[Convergence of the interior solution for $k\ge2$]\label{cor:physical}
Under the hypotheses of Theorem~\ref{thm:meshstability}\textup{(b)},
assume in addition $h_{\min}\ge\theta h$
with fixed $0<\theta\le1$ and $h\le1$. If $k\ge2$ and $u$ satisfies the
regularity assumptions of Theorem~\ref{thm:residual}, then
\begin{equation}\label{eq:actualinterior}
 \|Q_hu-u_h\|_{2,h}+\|u-u_0\|_{H^2(\Th)}
 \le Ch^{k-1}\bigl(M_A|u|_{k+5,\Omega}+\|u\|_{k+1,\Omega}\bigr),
\end{equation}
where $\|w\|_{H^2(\Th)}^2=\sum_T\|w\|_{H^2(T)}^2$.
\end{corollary}

\begin{proof}
Theorems~\ref{thm:residual} and \ref{thm:meshstability} give the bound
for $v=Q_hu-u_h$. Its cell component is $z=Q_0u-u_0$. The discrete
Poincar\'e--Friedrichs inequality \cite[Theorem~3.1, (3.6)]{KaweckiSmears}
and $d_h(z)\le Cj_h(v)$ give
$\|z\|_{H^2(\Th)}\le C(\|D_h^2z\|_\Omega+d_h(z))\le C\|v\|_{2,h}$.
Cellwise approximation on shape-regular simplices gives
$\|u-Q_0u\|_{H^2(\Th)}\le Ch^{k-1}|u|_{k+1,\Omega}$. The triangle
inequality completes the proof.
\end{proof}

The broken $H^2$ order $k-1$ is the general best-approximation order for
degree-$k$ cell values. For example, a smooth compactly supported
solution can equal $x_1^{k+1}$ on an interior ball. Its second
$x_1$-derivative there has degree $k-1$, whereas
$\partial_{11}(P_k(T))\subset P_{k-2}(T)$. Scaling on a uniform
simplicial family gives a lower bound of order $h^{k-1}$ on the ball.

For $k=0,1$ the same energy-to-$\|\cdot\|_{2,h}$ comparison on
quasi-uniform meshes gives only $O(h^{k-1})$ for the projected error. It
yields no decaying bound for either degree. In particular the observed
low-degree $L^2$ rates for $u_0$ can depend on the mesh and data, as
seen in Section~\ref{sec:numerics}. There is also a degree obstruction
for the classical cell derivatives. For $k=0,1$ one has
$\|D_h^2(u-u_0)\|_\Omega=\|D^2u\|_\Omega$ on every mesh, and for
$k=0$ also $\|\nabla_h(u-u_0)\|_\Omega=\|\nabla u\|_\Omega$. The scalar
residual in \eqref{est1} uses the reconstructed weak Hessian, which
includes both face fields.

\subsection{Cell approximation with the natural trace weights}
In the penalty family of Remark~\ref{rem:scaling}, $m=-2$ is the unique
exponent for which the multiplier $h_T^{2m+4}$ of $j_T(v)^2$ equals one
at every cell size. For $z=v_0$, the shared traces give
$d_h(z)\le Cj_h(v)$, the jump bound needed in Lemma~\ref{lem:dmt}.
Weak integration by parts gives $\|\Hw v-D^2z\|_T\le Cj_T(v)$,
relating the cell Hessian to the weak Hessian in the residual.

\begin{theorem}[Natural weights on graded simplicial meshes]\label{thm:natural}
Let $\Omega$ be a bounded convex polytope in dimension two or three. Let
$\Th$ be a conforming shape-regular simplicial mesh.
Suppose $A$ is essentially bounded, uniformly elliptic and satisfies
\eqref{eq:cordes}. Fix $k\ge2$ and use the face weights $h_T^{-3}$ and
$h_T^{-1}$. For the strong solution $u\in H^2(\Omega)\cap H^1_0(\Omega)$,
define
\[
 a_T(u)=\inf_{p\in P_k(T)}\|D^2(u-p)\|_T,\qquad
 \Ak_{k,h}(u)=\Bigl(\sum_{T\in\Th}a_T(u)^2\Bigr)^{1/2}.
\]
Then
\begin{equation}\label{eq:natural}
 \|Q_hu-u_{h,-2}\|_{2,h}+\|u-(u_{h,-2})_0\|_{H^2(\Th)}\le C\Ak_{k,h}(u).
\end{equation}
The constant depends only on $\Omega$, $d$, $k$, mesh shape regularity,
the ellipticity bounds $\alpha,\beta$, and the Cord\`es parameter
$\varepsilon$ in \eqref{eq:cordes}. The coefficient norm $M_A$ in the
proof satisfies $M_A\le\sqrt{d}\,\beta$.
The right-hand side tends to zero for every
strong solution as $h\to0$. If $u|_T\in H^{k+1}(T)$, it is bounded by
$C(\sum_Th_T^{2k-2}|u|_{k+1,T}^2)^{1/2}$. The mesh grading does not
enter the constant.
\end{theorem}

\begin{proof}
Given $p\in P_k(T)$, subtract an affine
function from $u-p$ to give the remainder $w$ zero mean and zero mean
gradient. Two scaled Poincar\'e inequalities on the simplex give
$\|w\|_T+h_T|w|_{1,T}\le Ch_T^2\|D^2(u-p)\|_T$. Since $\zeta_h=(I-Q_0)w$,
$L^2$ contractivity and polynomial inverse estimates yield
\begin{equation}\label{eq:localapprox}
 \sum_{i=0}^2h_T^{i-2}|u-Q_0u|_{i,T}\le Ca_T(u).
\end{equation}
The trace estimate in Remark~\ref{rem:scaling} gives
$j_T(Q_hu)\le Ca_T(u)$. Also $D^2p$ belongs to the Hessian test space,
so $\|(I-\Pi_T)D^2u\|_T\le a_T(u)$ by orthogonal projection. Here
$\Pi_T$ acts on each entry of the Hessian.

Set $e_h=Q_hu-u_{h,-2}$. The commuting identity and the least-squares
identity with $s_{-2}=j_h^2$ give
\[
 \begin{split}
 \|L_he_h\|_\Omega^2+j_h(e_h)^2&\le J_{h,-2}(Q_hu)
 =\|A:(I-\Pi_h)D^2u\|_\Omega^2+j_h(Q_hu)^2\\
 &\le(M_A^2+C)\Ak_{k,h}(u)^2 .
 \end{split}
\]
Now \eqref{eq:stability} bounds $\|e_h\|_{2,h}$. Since
$d_h((e_h)_0)\le Cj_h(e_h)$, the discrete Poincar\'e--Friedrichs
inequality \cite[Theorem~3.1, (3.6)]{KaweckiSmears} controls its cell
component in broken $H^2$. For the projection error,
\eqref{eq:localapprox} gives
$\|u-Q_0u\|_{H^2(T)}\le C(1+h_T+h_T^2)a_T(u)$.
Since $h_T\le\operatorname{diam}\Omega$, summing the squares gives the
claimed bound on every mesh in the stated class.

For an arbitrary strong solution choose on each simplex a quadratic with
Hessian equal to the mean of $D^2u$ on that simplex, as in the proof
of \cite[Corollary~4.7]{KaweckiSmears}. Density of smooth
functions in $L^2$ and contractivity of the cellwise mean show that
these Hessians converge to $D^2u$ in $L^2$. For the rate, scaled
polynomial approximation on each simplex gives
$a_T(u)\le Ch_T^{k-1}|u|_{k+1,T}$.
\end{proof}

\smallskip\noindent\textit{Comparison with scalar DG least squares.}
Under the hypotheses of Theorem~\ref{thm:natural}, let $p_h$ minimize
$J_{\rm DG}(p)=\|A:D_h^2p-f\|_\Omega^2+d_h(p)^2$ over all piecewise
$P_k$ functions. For each such $w$, Lemma~\ref{lem:dmt},
Cord\`es absorption and the discrete Poincar\'e--Friedrichs inequality
give $\|w\|_{H^2(\Th)}\le C(\|A:D_h^2w\|_\Omega+d_h(w))$.
This bound implies uniqueness. For $q=Q_0u$, \eqref{eq:localapprox}
and $d_h(q)\le Cj_h(Q_hu)\le C\Ak_{k,h}(u)$ give
$J_{\rm DG}(q)^{1/2}\le C\Ak_{k,h}(u)$. Applying the stability bound
to $p_h-q$ and using $J_{\rm DG}(p_h)\le J_{\rm DG}(q)$ gives
$\|p_h-q\|_{H^2(\Th)}\le C J_{\rm DG}(q)^{1/2}$.
Adding the projection error gives
$\|u-p_h\|_{H^2(\Th)}\le C\Ak_{k,h}(u)$ independently of grading.
For $A=I$, the classical cell Laplacian has degree at most $k-2$ for
$k\ge2$ and vanishes for $k=0,1$. The enriched weak Hessian uses both
face fields to commute with projection onto $P_{k+2}(T)$ even at these
two lowest degrees (Lemma~\ref{lem:commute}).

\begin{remark}[A smaller element for the natural weights]\label{rem:cheap}
Let $k\ge2$ and take value traces in $P_k(e)$, gradient traces in
$[P_{k-1}(e)]^d$ and the weak Hessian in $P_{k-2}(T)^{d\times d}$, with
the corresponding face projections in $Q_h$. This is the element of
\cite[Sections~4 and~5]{WangZhang} with the Hessian degree used in its
analysis. The numerical tests in that paper use a $P_k(T)$ weak Hessian.
For $\varphi\in P_{k-2}(T)$ the three tests in \eqref{2.4} lie
in $P_k(T)$, $P_k(e)$ and $P_{k-1}(e)$, so Lemma~\ref{lem:commute} holds
with $\Pi_T$ the $L^2(T)$ projection onto $P_{k-2}(T)$. In particular,
$f-L_hQ_hu=A:(I-\Pi_T)D^2u$ on $T$.
Since $D^2(P_k(T))\subset P_{k-2}(T)^{d\times d}$ and $\nabla(P_k(T))\subset
[P_{k-1}(T)]^d$, the kernel argument of Theorem~\ref{thm:solvable}, the
bound $\|\Hw v-D^2z\|_T\le Cj_T(v)$, the estimate \eqref{eq:localapprox},
the bound $j_T(Q_hu)\le Ca_T(u)$ and the inequality
$\|(I-\Pi_T)D^2u\|_T\le a_T(u)$ carry over without change. Hence
\eqref{eq:natural} also holds for this element, with fewer face unknowns.
The enriched degrees in Section~\ref{sec:method} give the
degree-$(k+2)$ commuting identity used for the residual order $k+3$,
including $k=0,1$, and for the identification of the full
degree-$(k+2)$ scalar range under the cellwise constant tensor and
strong-solvability assumptions of Proposition~\ref{prop:range}.
Section~\ref{sec:factorwork} compares both natural-weight elements,
the enriched element with $m=2$, primal-dual WG, and scalar DG least squares.
\end{remark}

Estimate \eqref{eq:natural} also bounds the $L^2$ and broken $H^1$
cell errors by the same right-hand side. A duality argument for
higher orders in these norms would require an approximation estimate
for the adjoint problem. For $Lw=A:D^2w$ the formal adjoint is
$L^*\phi=\sum_{i,j}\partial_i\partial_j(a_{ij}\phi)$ in distributions.
For example, take $A=aI$ with $a$ taking two positive constant values
across a planar interface. For $w\in C_c^\infty(\Omega)$ nonzero on
part of the interface, $\phi=w/a$ satisfies $L^*\phi=\Delta w$ and
vanishes near the boundary. Its jump rules out $H^1(\Omega)$ regularity
even for this smooth adjoint load. The lower-norm rates in
Section~\ref{sec:numerics} are observed rates.

\subsection{Strong solutions of limited regularity with \texorpdfstring{$m=2$}{m=2}}
Write $R_h=\|L_hu_h-f\|_\Omega$ and $E_h=\En{Q_hu-u_h}$. For a finite
partition $\mathcal P$ of $\Omega$ into fixed Lipschitz subdomains, write
$\|w\|_{t,\mathcal P}^2=\sum_{P\in\mathcal P}\|w\|_{H^t(P)}^2$. A mesh
fits $\mathcal P$ if each cell lies in the closure of one subdomain.

\begin{corollary}[Residual convergence at and above $H^2$]\label{cor:limited}
Let $u\in H^2(\Omega)\cap H^1_0(\Omega)$ be a strong solution and
fix $k\ge0$. On the meshes of Section~\ref{sec:method}, as $h\to0$,
\[
 R_h\to0,\qquad E_h\to0,\qquad s(u_h,u_h)^{1/2}\to0 .
\]
If the meshes fit $\mathcal P$ and $u|_P\in H^{2+\sigma}(P)$ for each
$P\in\mathcal P$ with $\sigma>0$, then, for $h\le1$ and
$q=\min\{\sigma,k+3\}$,
\begin{equation}\label{eq:limited}
 \bigl(J_h(u_h)+E_h^2\bigr)^{1/2}\le C_{\mathcal P,k,q}(1+M_A)h^q\|u\|_{2+q,\mathcal P}.
\end{equation}
The constant is independent of $h$. No derivatives of $A$ enter the
bound.
\end{corollary}

\begin{proof}
The spaces of cellwise constants approximate every $L^2$ function as $h\to0$. For a
smooth function this follows from its oscillation on cells of diameter
at most $h$, and the general case follows by density and $L^2$
contractivity. Thus $\|(I-\Pi_h)D^2u\|_\Omega\to0$.

For $k=0$, \eqref{eq:stabk0} gives
$s(Q_hu,Q_hu)^{1/2}\le Ch^3\|u\|_{2,\Omega}$. For $k\ge1$,
an affine approximant on each covering simplex, followed by
projection and polynomial inverse estimates as in
Lemma~\ref{lem:approx}, gives
\[
 \sum_Th_T^{2j}|\zeta_h|_{j,T}^2\le Ch^4\|u\|_{2,\Omega}^2,\qquad j=0,1,2 .
\]
The degree-$k$ projection fixes each affine approximant. Factoring
$h_T^4$ in \eqref{eq:stabbound} now gives
$s(Q_hu,Q_hu)^{1/2}\le Ch^4\|u\|_{2,\Omega}$. In \eqref{eq:identity} the
contraction error is bounded by $M_A\|(I-\Pi_h)D^2u\|_\Omega$. This
proves the three limits.

For the rate, first fix a subdomain $P$. For $w\in H^2(P)$ form the
tuple of cell and face discrepancies on cells $T\subset P$,
\[
 \Bigl(A:(I-\Pi_T)D^2w,\ h_T^{5/2}(Q_0w-Q_bw),\
 h_T^{7/2}(\nabla Q_0w-Q_g\nabla w)\Bigr)_T .
\]
Equip this product with the sum-of-squares $L^2$ norm on the cells and
their boundaries, counting each boundary once per cell. Denote the
resulting Hilbert space by $Y_{h,P}$. The tuple defines one linear map
on $H^2(P)+H^{k+5}(P)=H^2(P)$ before the face traces are identified.
The preceding estimates
give operator norm at most $C_P(1+M_A)$ from $H^2(P)$. From $H^{k+5}(P)$
the norm is at most $C_P(1+M_A)h^{k+3}$ by the projection and trace
estimates in the proof of Theorem~\ref{thm:residual}. Both endpoint
arguments extend $w$ from $P$ before using the covering simplices. The
cells in $P$ inherit their bounded overlap. For $0<q<k+3$ let
$\theta_q=q/(k+3)$. Real interpolation identifies
$(H^2(P),H^{k+5}(P))_{\theta_q,2}$ with $H^{2+q}(P)$ up to norm
equivalence \cite{CHM}. The equivalence constants depend on the
fixed subdomain and the exponents. Both endpoint bounds use the
same range $Y_{h,P}$, so its interpolation factor depends only on
$\theta_q$. The resulting operator bound is $C_{P,k,q}(1+M_A)h^q$
uniformly in the mesh. For $q=k+3$ the upper endpoint applies directly.
Apply the local bounds to $u|_P$ and sum their squares, taking
$C_{\mathcal P,k,q}=\max_{P\in\mathcal P}C_{P,k,q}$. The global $H^2$
regularity gives shared value and gradient traces, so
\eqref{eq:identity} identifies the sum of the squared tuple norms with
the squared quantity on the left of \eqref{eq:limited}.
\end{proof}

\begin{corollary}[Every square-integrable load]\label{cor:everyload}
On a bounded convex polytope, let $A$ satisfy the ellipticity and
Cord\`es assumptions of Section~1. For every $f\in L^2(\Omega)$ and
every fixed $k\ge0$, the weights $h_T^5,h_T^7$ give $R_h\to0$,
$E_h\to0$, and $s(u_h,u_h)\to0$ along the mesh families of
Corollary~\ref{cor:limited}.
\end{corollary}

\begin{proof}
Apply the continuous $H^2$ strong-solution theorem
\cite[Theorem~3]{SmearsSuli} to $f$, then apply
Corollary~\ref{cor:limited} to that solution.
\end{proof}

\subsection{Cellwise constant tensors and coefficient averaging with \texorpdfstring{$m=2$}{m=2}}
For this class of coefficients the part of the load orthogonal to the
cell polynomial space can be removed before applying stability. For any
strong solution put $e_h=Q_hu-u_h$ and $r=k+2$. Then
$L_hQ_hu=\pi_{r,h}f$ and $L_hu_h\in Z_{r,h}$. Subtract
$\|(I-\pi_{r,h})f\|^2$ from both sides of \eqref{eq:orth} with $w_h=Q_hu$ to
obtain
\begin{equation}\label{eq:cancel}
 \|L_he_h\|^2+s(u_h,u_h)+\En{e_h}^2=s(Q_hu,Q_hu).
\end{equation}
This identity holds on every mesh and for all $k$. In particular
$R_h^2-\|(I-\pi_{r,h})f\|^2=\|L_he_h\|^2$. The size of the projected energy
error is controlled by the trace approximation alone.

\begin{theorem}[Cell quasi-optimality for cellwise constant tensors]\label{thm:cellconstant}
Let $k\ge2$ and let $\Omega$ be a convex polytope. Assume that $\Th$ is a
conforming, shape-regular simplicial mesh with $h\le1$ and
$h_{\min}\ge\theta h$ for some fixed $0<\theta\le1$. Let $A$ be
cellwise constant, uniformly elliptic and satisfy \eqref{eq:cordes}. For
a strong solution $u\in H^2(\Omega)\cap H^1_0(\Omega)$ use the local
best-approximation quantity $\Ak_{k,h}(u)$ of Theorem~\ref{thm:natural}.
With the weights $h_T^5,h_T^7$,
\[
 \|Q_hu-u_h\|_{2,h}+\|u-u_0\|_{H^2(\Th)}\le C\Ak_{k,h}(u),\qquad
 \En{Q_hu-u_h}\le Ch^4\Ak_{k,h}(u).
\]
Consequently the cell solution converges in broken $H^2$ for every such
$u$, and the first bound has order $h^{k-1}$ for $u\in H^{k+1}(\Omega)$.
The constants are uniform in $h$ with the displayed mesh, domain and
coefficient parameters fixed.
\end{theorem}

\begin{proof}
By \eqref{eq:localapprox} and the trace
bound, $j_T(Q_hu)\le Ca_T(u)$, hence $j_h(Q_hu)\le C\Ak_{k,h}(u)$. Since
$s(Q_hu,Q_hu)\le h^8j_h(Q_hu)^2$, \eqref{eq:cancel} gives the projected energy
bound. It follows that
\[
 \|L_he_h\|\le Ch^4\Ak_{k,h}(u),\qquad
 j_h(e_h)\le h_{\min}^{-4}\En{e_h}\le C\theta^{-4}\Ak_{k,h}(u).
\]
The first inequality of \eqref{eq:stability} now bounds $\|e_h\|_{2,h}$.
The discrete Poincar\'e--Friedrichs estimate used in
Corollary~\ref{cor:physical} controls $Q_0u-u_0$ in broken $H^2$. The
local estimate for $\zeta_h$ controls the other term.

The convergence and rate of $\Ak_{k,h}(u)$ follow as in
Theorem~\ref{thm:natural}.
\end{proof}

For $u\in H^{2+t}(\Omega)$, $0<t<k-1$, interpolation of the local
approximation estimates gives $\Ak_{k,h}(u)\le Ch^t\|u\|_{2+t,\Omega}$.
The norm-comparison constant in Theorem~\ref{thm:meshstability} remains
sharp for arbitrary triplets. Equation \eqref{eq:cancel} explains why a
solution error attains the approximation order under weaker regularity.
For a varying coefficient the corresponding identity with $P_{Y_h}$ has
the additional term $\|L_hQ_hu-P_{Y_h}f\|^2$ on its right and
$\|L_hu_h-P_{Y_h}f\|^2$ in place of $\|L_he_h\|^2$ on its left.

\begin{corollary}[Cell averages of a varying tensor]\label{cor:averaged}
Under the domain, degree and mesh hypotheses of
Theorem~\ref{thm:cellconstant}, let $A$ be essentially bounded,
uniformly elliptic and satisfy \eqref{eq:cordes}. On each cell use
$\bar A_h|_T=|T|^{-1}\int_TA$ in \eqref{fem}, retaining the original
load $f$ and the weights $h_T^5,h_T^7$. Denote the resulting cell value
by $\bar u_0$. For the strong solution $u$ for the original tensor $A$,
\[
 \|u-\bar u_0\|_{H^2(\Th)}\le C\bigl(\Ak_{k,h}(u)+\|(A-\bar A_h):D^2u\|_\Omega\bigr).
\]
Both terms tend to zero as $h\to0$. Suppose in addition that $A$ is
Lipschitz on each part $P$ of a fixed partition $\mathcal P$ and that
every mesh cell lies in the closure of one such $P$. Then the second
term is bounded by $Ch\max_{P\in\mathcal P}|A|_{\mathrm{Lip}(P)}
\|D^2u\|_\Omega$.
\end{corollary}

\begin{proof}
Averaging preserves the ellipticity bounds. The triangle inequality and
linearity of the trace preserve the Cord\`es inequality in the form
$\sqrt{d-1+\varepsilon}\,|\bar A_h|_F\le\operatorname{tr}\bar A_h$. Let
$w$ solve the continuous problem with tensor $\bar A_h$ and load $f$.
Its difference from $u$ satisfies
$\bar A_h:D^2(w-u)=(A-\bar A_h):D^2u$ with zero trace. The
strong-solution bound \cite[Theorem~3]{SmearsSuli} applies uniformly in
$h$. Use Theorem~\ref{thm:cellconstant} for $w$ and the inequality
$\Ak_{k,h}(w)\le\Ak_{k,h}(u)+\|D^2(w-u)\|_\Omega$. For convergence, the
Lebesgue differentiation theorem gives $\bar A_h(x)\to A(x)$ at almost
every point, since each $T\ni x$ is contained in $B(x,h_T)$ and shape
regularity bounds $|B(x,h_T)|/|T|$. Dominated convergence applies with
the $L^2$ majorant $2M_A|D^2u|_F$. For $T\subset\overline P$, the
essential oscillation of $A$ on $T$ is at most $h_T|A|_{\mathrm{Lip}(P)}$.
\end{proof}

For quadratic cells and a piecewise $H^3$ strong solution on a fitted
partition with Lipschitz coefficient pieces, both terms are $O(h)$. The
statement concerns the scheme assembled with the exact cell averages.
Its right-hand side measures the perturbation of the original
differential operator at the original solution.

\subsection{Polytopal cells with a compatible simplicial subdivision}
\begin{corollary}[Cell estimates on polytopal meshes]\label{cor:polytopal}
Let $\Omega$, $A$, $u$ and $k\ge2$ satisfy the hypotheses of
Theorem~\ref{thm:natural}. Replace its simplicial mesh assumption by the
polytopal mesh hypotheses of Section~\ref{sec:method} and the following
subdivision condition. There is a conforming, uniformly shape-regular
simplicial mesh $\widehat{\mathcal T}$ partitioning each $T\in\Th$,
with matching subdivisions on every common face and
\[
 \eta h_T\le h_K\le h_T\qquad (K\in\widehat{\mathcal T},\ K\subset T)
\]
for a fixed $\eta>0$. Then \eqref{eq:natural} holds for both natural-weight
WG elements, with $a_T(u)$ computed on the original cells. Its constant
may also depend on $\eta$ and the shape regularity of the subdivision,
and is independent of $h/h_{\min}$. For the enriched element with $m=2$,
\eqref{eq:actualinterior} and the estimates of
Theorem~\ref{thm:cellconstant} extend under their respective solution
and coefficient assumptions and the same parent-mesh quasi-uniformity
$h_{\min}\ge\theta h$, $h\le1$.
\end{corollary}

\begin{proof}
Restrict the parent polynomial $z=v_0$ to each child simplex.
Its value and gradient jumps vanish within a parent. A child face $F$
on a parent interface has $h_F\asymp h_K\asymp h_T$ on either side.
Inserting the shared $v_b$ and $\bv_g$ into the two jumps and summing
over the subfaces gives $d_{\widehat{\mathcal T}}(z)\le C j_h(v)$,
with $v_b=0$ for the boundary value term. The broken Hessian and
Laplacian norms of $z$ are identical on the two partitions.
Lemma~\ref{lem:dmt} on $\widehat{\mathcal T}$ therefore retains the
coefficient one on the Laplacian norm. On each parent the polynomial
inverse trace estimate in \eqref{eq:ibp} gives
$\|\Hw v-D^2z\|_T\le C j_T(v)$ for both choices of Hessian degree.
The Cord\`es absorption from Theorem~\ref{thm:meshstability}(b) and
the discrete Poincar\'e--Friedrichs inequality on the subdivision now give
\[
 \|v\|_{2,h}+\|v_0\|_{H^2(\Th)}
 \le C\bigl(\|L_hv\|_\Omega+j_h(v)\bigr)\qquad (v\in W_h^0).
\]

For the parent approximation estimate, each child has volume at least
$c h_T^d$, so a parent contains a uniformly bounded number of children.
For $w\in H^1(T)$ let $\bar w_K$ denote its mean on $K$.
On two children $K,K'$ sharing a face, the simplex trace and
Poincar\'e inequalities, applied after subtracting the two means, give
$|\bar w_K-\bar w_{K'}|\le C h_T^{1-d/2}\|\nabla w\|_{K\cup K'}$.
The children form a face-connected patch. Summing along face chains
and applying Poincar\'e on each child gives
$\|w-\bar w_T\|_T\le C h_T\|\nabla w\|_T$.
Applying this bound to a remainder with zero mean and zero mean gradient
proves \eqref{eq:localapprox} on the parent, as in
Theorem~\ref{thm:natural}. More generally, subtracting a degree-$k$
polynomial that matches the means of all derivatives through order $k$
and iterating the same inequality gives
$a_T(u)\le C h_T^{k-1}|u|_{k+1,T}$ when $u|_T\in H^{k+1}(T)$.
The parent trace projections, commuting
identity and least-squares minimality then give \eqref{eq:natural}.
For $m=2$ use $j_h(v)\le h_{\min}^{-4}\En v$ in the stability bound
above. Theorem~\ref{thm:residual} and Lemma~\ref{lem:approx} give
\eqref{eq:actualinterior} under quasi-uniformity. For a cellwise
constant $A$, the cancellation in \eqref{eq:cancel} instead gives
$\En{Q_hu-u_h}\le C h^4\Ak_{k,h}(u)$, yielding both estimates of
Theorem~\ref{thm:cellconstant}. The subdivision enters only the proof.
\end{proof}

The same subdivision argument applies to the scalar DG comparison:
on a subdivided parent face $e$, $h_F\asymp h_e$, so the jump seminorms
on the two partitions are equivalent for each parent polynomial.

\raggedbottom
\section{Numerical experiments}\label{sec:numerics}

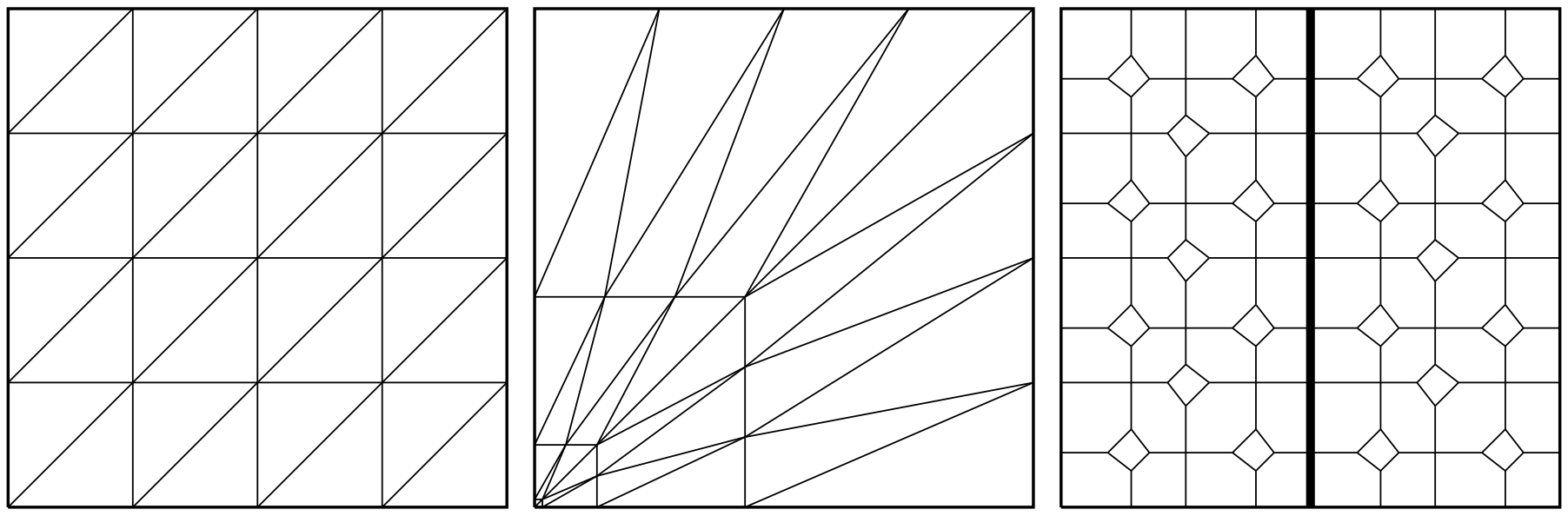
\begin{figure}[!htbp]
\centering
\setlength{\unitlength}{1pt}
\begin{tabular}{@{}c@{\hspace{6pt}}c@{\hspace{6pt}}c@{}}
\begin{picture}(108,108)
\linethickness{0.34pt}
\Line(0,0)(0,27)
\Line(0,0)(27,0)
\Line(0,0)(27,27)
\Line(0,27)(0,54)
\Line(0,27)(27,27)
\Line(0,27)(27,54)
\Line(0,54)(0,81)
\Line(0,54)(27,54)
\Line(0,54)(27,81)
\Line(0,81)(0,108)
\Line(0,81)(27,81)
\Line(0,81)(27,108)
\Line(0,108)(27,108)
\Line(27,0)(27,27)
\Line(27,0)(54,0)
\Line(27,0)(54,27)
\Line(27,27)(27,54)
\Line(27,27)(54,27)
\Line(27,27)(54,54)
\Line(27,54)(27,81)
\Line(27,54)(54,54)
\Line(27,54)(54,81)
\Line(27,81)(27,108)
\Line(27,81)(54,81)
\Line(27,81)(54,108)
\Line(27,108)(54,108)
\Line(54,0)(54,27)
\Line(54,0)(81,0)
\Line(54,0)(81,27)
\Line(54,27)(54,54)
\Line(54,27)(81,27)
\Line(54,27)(81,54)
\Line(54,54)(54,81)
\Line(54,54)(81,54)
\Line(54,54)(81,81)
\Line(54,81)(54,108)
\Line(54,81)(81,81)
\Line(54,81)(81,108)
\Line(54,108)(81,108)
\Line(81,0)(81,27)
\Line(81,0)(108,0)
\Line(81,0)(108,27)
\Line(81,27)(81,54)
\Line(81,27)(108,27)
\Line(81,27)(108,54)
\Line(81,54)(81,81)
\Line(81,54)(108,54)
\Line(81,54)(108,81)
\Line(81,81)(81,108)
\Line(81,81)(108,81)
\Line(81,81)(108,108)
\Line(81,108)(108,108)
\Line(108,0)(108,27)
\Line(108,27)(108,54)
\Line(108,54)(108,81)
\Line(108,81)(108,108)
\linethickness{0.65pt}
\polyline(0,0)(108,0)(108,108)(0,108)(0,0)
\end{picture} &
\begin{picture}(108,108)
\linethickness{0.34pt}
\Line(0,0)(0,1.6875)
\Line(0,0)(1.6875,0)
\Line(0,0)(1.6875,1.6875)
\Line(0,1.6875)(0,13.5)
\Line(0,1.6875)(1.6875,1.6875)
\Line(0,1.6875)(6.75,13.5)
\Line(0,13.5)(0,45.5625)
\Line(0,13.5)(6.75,13.5)
\Line(0,13.5)(15.1875,45.5625)
\Line(0,45.5625)(0,108)
\Line(0,45.5625)(15.1875,45.5625)
\Line(0,45.5625)(27,108)
\Line(0,108)(27,108)
\Line(1.6875,0)(1.6875,1.6875)
\Line(1.6875,0)(13.5,0)
\Line(1.6875,0)(13.5,6.75)
\Line(1.6875,1.6875)(6.75,13.5)
\Line(1.6875,1.6875)(13.5,6.75)
\Line(1.6875,1.6875)(13.5,13.5)
\Line(6.75,13.5)(13.5,13.5)
\Line(6.75,13.5)(15.1875,45.5625)
\Line(6.75,13.5)(30.375,45.5625)
\Line(13.5,0)(13.5,6.75)
\Line(13.5,0)(45.5625,0)
\Line(13.5,0)(45.5625,15.1875)
\Line(13.5,6.75)(13.5,13.5)
\Line(13.5,6.75)(45.5625,15.1875)
\Line(13.5,6.75)(45.5625,30.375)
\Line(13.5,13.5)(30.375,45.5625)
\Line(13.5,13.5)(45.5625,30.375)
\Line(13.5,13.5)(45.5625,45.5625)
\Line(15.1875,45.5625)(27,108)
\Line(15.1875,45.5625)(30.375,45.5625)
\Line(15.1875,45.5625)(54,108)
\Line(27,108)(54,108)
\Line(30.375,45.5625)(45.5625,45.5625)
\Line(30.375,45.5625)(54,108)
\Line(30.375,45.5625)(81,108)
\Line(45.5625,0)(45.5625,15.1875)
\Line(45.5625,0)(108,0)
\Line(45.5625,0)(108,27)
\Line(45.5625,15.1875)(45.5625,30.375)
\Line(45.5625,15.1875)(108,27)
\Line(45.5625,15.1875)(108,54)
\Line(45.5625,30.375)(45.5625,45.5625)
\Line(45.5625,30.375)(108,54)
\Line(45.5625,30.375)(108,81)
\Line(45.5625,45.5625)(81,108)
\Line(45.5625,45.5625)(108,81)
\Line(45.5625,45.5625)(108,108)
\Line(54,108)(81,108)
\Line(81,108)(108,108)
\Line(108,0)(108,27)
\Line(108,27)(108,54)
\Line(108,54)(108,81)
\Line(108,81)(108,108)
\linethickness{0.65pt}
\polyline(0,0)(108,0)(108,108)(0,108)(0,0)
\end{picture} &
\begin{picture}(108,108)
\linethickness{0.34pt}
\Line(0,0)(0,11.8125)
\Line(0,0)(15.1875,0)
\Line(0,11.8125)(0,27)
\Line(0,11.8125)(10.125,11.8125)
\Line(0,27)(0,38.8125)
\Line(0,27)(15.1875,27)
\Line(0,38.8125)(0,54)
\Line(0,38.8125)(10.125,38.8125)
\Line(0,54)(0,65.8125)
\Line(0,54)(15.1875,54)
\Line(0,65.8125)(0,81)
\Line(0,65.8125)(10.125,65.8125)
\Line(0,81)(0,92.8125)
\Line(0,81)(15.1875,81)
\Line(0,92.8125)(0,108)
\Line(0,92.8125)(10.125,92.8125)
\Line(0,108)(15.1875,108)
\Line(10.125,11.8125)(15.1875,7.875)
\Line(10.125,11.8125)(15.1875,16.875)
\Line(10.125,38.8125)(15.1875,34.875)
\Line(10.125,38.8125)(15.1875,43.875)
\Line(10.125,65.8125)(15.1875,61.875)
\Line(10.125,65.8125)(15.1875,70.875)
\Line(10.125,92.8125)(15.1875,88.875)
\Line(10.125,92.8125)(15.1875,97.875)
\Line(15.1875,0)(15.1875,7.875)
\Line(15.1875,0)(27,0)
\Line(15.1875,7.875)(19.125,11.8125)
\Line(15.1875,16.875)(15.1875,27)
\Line(15.1875,16.875)(19.125,11.8125)
\Line(15.1875,27)(15.1875,34.875)
\Line(15.1875,27)(23.0625,27)
\Line(15.1875,34.875)(19.125,38.8125)
\Line(15.1875,43.875)(15.1875,54)
\Line(15.1875,43.875)(19.125,38.8125)
\Line(15.1875,54)(15.1875,61.875)
\Line(15.1875,54)(23.0625,54)
\Line(15.1875,61.875)(19.125,65.8125)
\Line(15.1875,70.875)(15.1875,81)
\Line(15.1875,70.875)(19.125,65.8125)
\Line(15.1875,81)(15.1875,88.875)
\Line(15.1875,81)(23.0625,81)
\Line(15.1875,88.875)(19.125,92.8125)
\Line(15.1875,97.875)(15.1875,108)
\Line(15.1875,97.875)(19.125,92.8125)
\Line(15.1875,108)(27,108)
\Line(19.125,11.8125)(27,11.8125)
\Line(19.125,38.8125)(27,38.8125)
\Line(19.125,65.8125)(27,65.8125)
\Line(19.125,92.8125)(27,92.8125)
\Line(23.0625,27)(27,21.9375)
\Line(23.0625,27)(27,30.9375)
\Line(23.0625,54)(27,48.9375)
\Line(23.0625,54)(27,57.9375)
\Line(23.0625,81)(27,75.9375)
\Line(23.0625,81)(27,84.9375)
\Line(27,0)(27,11.8125)
\Line(27,0)(42.1875,0)
\Line(27,11.8125)(27,21.9375)
\Line(27,11.8125)(37.125,11.8125)
\Line(27,21.9375)(32.0625,27)
\Line(27,30.9375)(27,38.8125)
\Line(27,30.9375)(32.0625,27)
\Line(27,38.8125)(27,48.9375)
\Line(27,38.8125)(37.125,38.8125)
\Line(27,48.9375)(32.0625,54)
\Line(27,57.9375)(27,65.8125)
\Line(27,57.9375)(32.0625,54)
\Line(27,65.8125)(27,75.9375)
\Line(27,65.8125)(37.125,65.8125)
\Line(27,75.9375)(32.0625,81)
\Line(27,84.9375)(27,92.8125)
\Line(27,84.9375)(32.0625,81)
\Line(27,92.8125)(27,108)
\Line(27,92.8125)(37.125,92.8125)
\Line(27,108)(42.1875,108)
\Line(32.0625,27)(42.1875,27)
\Line(32.0625,54)(42.1875,54)
\Line(32.0625,81)(42.1875,81)
\Line(37.125,11.8125)(42.1875,7.875)
\Line(37.125,11.8125)(42.1875,16.875)
\Line(37.125,38.8125)(42.1875,34.875)
\Line(37.125,38.8125)(42.1875,43.875)
\Line(37.125,65.8125)(42.1875,61.875)
\Line(37.125,65.8125)(42.1875,70.875)
\Line(37.125,92.8125)(42.1875,88.875)
\Line(37.125,92.8125)(42.1875,97.875)
\Line(42.1875,0)(42.1875,7.875)
\Line(42.1875,0)(54,0)
\Line(42.1875,7.875)(46.125,11.8125)
\Line(42.1875,16.875)(42.1875,27)
\Line(42.1875,16.875)(46.125,11.8125)
\Line(42.1875,27)(42.1875,34.875)
\Line(42.1875,27)(54,27)
\Line(42.1875,34.875)(46.125,38.8125)
\Line(42.1875,43.875)(42.1875,54)
\Line(42.1875,43.875)(46.125,38.8125)
\Line(42.1875,54)(42.1875,61.875)
\Line(42.1875,54)(54,54)
\Line(42.1875,61.875)(46.125,65.8125)
\Line(42.1875,70.875)(42.1875,81)
\Line(42.1875,70.875)(46.125,65.8125)
\Line(42.1875,81)(42.1875,88.875)
\Line(42.1875,81)(54,81)
\Line(42.1875,88.875)(46.125,92.8125)
\Line(42.1875,97.875)(42.1875,108)
\Line(42.1875,97.875)(46.125,92.8125)
\Line(42.1875,108)(54,108)
\Line(46.125,11.8125)(54,11.8125)
\Line(46.125,38.8125)(54,38.8125)
\Line(46.125,65.8125)(54,65.8125)
\Line(46.125,92.8125)(54,92.8125)
\Line(54,0)(54,11.8125)
\Line(54,0)(69.1875,0)
\Line(54,11.8125)(54,27)
\Line(54,11.8125)(64.125,11.8125)
\Line(54,27)(54,38.8125)
\Line(54,27)(69.1875,27)
\Line(54,38.8125)(54,54)
\Line(54,38.8125)(64.125,38.8125)
\Line(54,54)(54,65.8125)
\Line(54,54)(69.1875,54)
\Line(54,65.8125)(54,81)
\Line(54,65.8125)(64.125,65.8125)
\Line(54,81)(54,92.8125)
\Line(54,81)(69.1875,81)
\Line(54,92.8125)(54,108)
\Line(54,92.8125)(64.125,92.8125)
\Line(54,108)(69.1875,108)
\Line(64.125,11.8125)(69.1875,7.875)
\Line(64.125,11.8125)(69.1875,16.875)
\Line(64.125,38.8125)(69.1875,34.875)
\Line(64.125,38.8125)(69.1875,43.875)
\Line(64.125,65.8125)(69.1875,61.875)
\Line(64.125,65.8125)(69.1875,70.875)
\Line(64.125,92.8125)(69.1875,88.875)
\Line(64.125,92.8125)(69.1875,97.875)
\Line(69.1875,0)(69.1875,7.875)
\Line(69.1875,0)(81,0)
\Line(69.1875,7.875)(73.125,11.8125)
\Line(69.1875,16.875)(69.1875,27)
\Line(69.1875,16.875)(73.125,11.8125)
\Line(69.1875,27)(69.1875,34.875)
\Line(69.1875,27)(77.0625,27)
\Line(69.1875,34.875)(73.125,38.8125)
\Line(69.1875,43.875)(69.1875,54)
\Line(69.1875,43.875)(73.125,38.8125)
\Line(69.1875,54)(69.1875,61.875)
\Line(69.1875,54)(77.0625,54)
\Line(69.1875,61.875)(73.125,65.8125)
\Line(69.1875,70.875)(69.1875,81)
\Line(69.1875,70.875)(73.125,65.8125)
\Line(69.1875,81)(69.1875,88.875)
\Line(69.1875,81)(77.0625,81)
\Line(69.1875,88.875)(73.125,92.8125)
\Line(69.1875,97.875)(69.1875,108)
\Line(69.1875,97.875)(73.125,92.8125)
\Line(69.1875,108)(81,108)
\Line(73.125,11.8125)(81,11.8125)
\Line(73.125,38.8125)(81,38.8125)
\Line(73.125,65.8125)(81,65.8125)
\Line(73.125,92.8125)(81,92.8125)
\Line(77.0625,27)(81,21.9375)
\Line(77.0625,27)(81,30.9375)
\Line(77.0625,54)(81,48.9375)
\Line(77.0625,54)(81,57.9375)
\Line(77.0625,81)(81,75.9375)
\Line(77.0625,81)(81,84.9375)
\Line(81,0)(81,11.8125)
\Line(81,0)(96.1875,0)
\Line(81,11.8125)(81,21.9375)
\Line(81,11.8125)(91.125,11.8125)
\Line(81,21.9375)(86.0625,27)
\Line(81,30.9375)(81,38.8125)
\Line(81,30.9375)(86.0625,27)
\Line(81,38.8125)(81,48.9375)
\Line(81,38.8125)(91.125,38.8125)
\Line(81,48.9375)(86.0625,54)
\Line(81,57.9375)(81,65.8125)
\Line(81,57.9375)(86.0625,54)
\Line(81,65.8125)(81,75.9375)
\Line(81,65.8125)(91.125,65.8125)
\Line(81,75.9375)(86.0625,81)
\Line(81,84.9375)(81,92.8125)
\Line(81,84.9375)(86.0625,81)
\Line(81,92.8125)(81,108)
\Line(81,92.8125)(91.125,92.8125)
\Line(81,108)(96.1875,108)
\Line(86.0625,27)(96.1875,27)
\Line(86.0625,54)(96.1875,54)
\Line(86.0625,81)(96.1875,81)
\Line(91.125,11.8125)(96.1875,7.875)
\Line(91.125,11.8125)(96.1875,16.875)
\Line(91.125,38.8125)(96.1875,34.875)
\Line(91.125,38.8125)(96.1875,43.875)
\Line(91.125,65.8125)(96.1875,61.875)
\Line(91.125,65.8125)(96.1875,70.875)
\Line(91.125,92.8125)(96.1875,88.875)
\Line(91.125,92.8125)(96.1875,97.875)
\Line(96.1875,0)(96.1875,7.875)
\Line(96.1875,0)(108,0)
\Line(96.1875,7.875)(100.125,11.8125)
\Line(96.1875,16.875)(96.1875,27)
\Line(96.1875,16.875)(100.125,11.8125)
\Line(96.1875,27)(96.1875,34.875)
\Line(96.1875,27)(108,27)
\Line(96.1875,34.875)(100.125,38.8125)
\Line(96.1875,43.875)(96.1875,54)
\Line(96.1875,43.875)(100.125,38.8125)
\Line(96.1875,54)(96.1875,61.875)
\Line(96.1875,54)(108,54)
\Line(96.1875,61.875)(100.125,65.8125)
\Line(96.1875,70.875)(96.1875,81)
\Line(96.1875,70.875)(100.125,65.8125)
\Line(96.1875,81)(96.1875,88.875)
\Line(96.1875,81)(108,81)
\Line(96.1875,88.875)(100.125,92.8125)
\Line(96.1875,97.875)(96.1875,108)
\Line(96.1875,97.875)(100.125,92.8125)
\Line(96.1875,108)(108,108)
\Line(100.125,11.8125)(108,11.8125)
\Line(100.125,38.8125)(108,38.8125)
\Line(100.125,65.8125)(108,65.8125)
\Line(100.125,92.8125)(108,92.8125)
\Line(108,0)(108,11.8125)
\Line(108,11.8125)(108,27)
\Line(108,27)(108,38.8125)
\Line(108,38.8125)(108,54)
\Line(108,54)(108,65.8125)
\Line(108,65.8125)(108,81)
\Line(108,81)(108,92.8125)
\Line(108,92.8125)(108,108)
\linethickness{0.65pt}
\polyline(0,0)(108,0)(108,108)(0,108)(0,0)
\linethickness{1.9pt}
\Line(54,0)(54,108)
\end{picture}\\[2pt]
\small (a) Uniform, $N=4$ & \small (b) Graded, $N=4$ & \small (c) Polygons, $N=8$
\end{tabular}
\caption{The radial map in Section~\ref{sec:quadratic} takes (a) to (b) with $\gamma=3$. The bold line in (c) marks the fitted interface $x=1/2$.}
\label{fig:numMeshes}
\end{figure}

On $\Omega=(0,1)^2$ we prescribe $u=\sin(\pi x)\sin(2\pi y)$ and set
$f=A:D^2u$. For symmetric $A$, the load for this solution is
\[
 f=-\pi^2(a_{11}+4a_{22})u+
       4\pi^2a_{12}\cos(\pi x)\cos(2\pi y).
\]
Tables~\ref{tab:numTriangle} and~\ref{tab:numPolygon} report \eqref{fem}
with $m=2$ for $k=0,1$ on meshes with
$N=4,8,16,32$, with a further refinement to $N=64$ for $k=0$. Here $N$ is the number of intervals on each axis of
the underlying grid. For the computed solution
$u_h=\{u_0,u_b,\mathbf u_g\}$, we report the errors
\[
 R_h=\|L_hu_h-f\|_\Omega,\qquad
 E_h=\En{Q_hu-u_h},\qquad U_h=\|u-u_0\|_\Omega .
\]
When a table compares penalty exponents, the errors refer to the minimizer
$u_{h,m}$ in each row. In particular, the projected-energy rate $p_E$
uses $B_{h,m}(Q_hu-u_{h,m},Q_hu-u_{h,m})^{1/2}$ at both mesh levels.
We denote the broken cell-Hessian error by $U_{2,h}=\|D_h^2(u-u_0)\|_\Omega$.
For $k=0,1$, Theorem~\ref{thm:residual} bounds $R_h$ and $E_h$ for
smooth solutions. At these degrees $U_h$ serves as a diagnostic of
cell accuracy. The cell estimate of Theorem~\ref{thm:natural} starts
at $k=2$ and uses the natural weights. When
$L_hv$ belongs to $P_r(T)$ on every cell, the elementwise $L^2$
projection $P_T^{(r)}$ gives the computable lower bound
\[
 F_{r,h}=\left(\sum_{T\in\Th}
      \|f-P_T^{(r)}f\|_T^2\right)^{1/2}\le R_h.
\]
Tables~\ref{tab:numTriangle} and \ref{tab:numPolygon} give
$\rho_h=R_h/F_{r,h}$ to five decimal places, using the unrounded errors.
Orthogonality gives the additional identity
\[
 R_h^2-F_{r,h}^2=\sum_T\|L_hu_h-P_T^{(r)}f\|_T^2 .
\]
Thus $\rho_h$ close to one measures how closely the computed scalar
operator fits the best piecewise polynomial approximation of the load
in the global $L^2$ norm. The separate error $U_h$ measures the
accuracy of the cell values.
The observed rate $p_X$ for an error $X$ is the logarithm of the
successive error ratio divided by the logarithm of the corresponding
ratio of maximum cell diameters, except that Table~\ref{tab:corner}(a)
uses successive values of $1/N$ for the radial meshes. Figure~\ref{fig:numMeshes} shows examples
of the uniform and radially graded triangulations and the fitted polygonal mesh.
Table~\ref{tab:cubequadratic}
reports the quadratic cell errors on tetrahedra. Appendices~\ref{app:assembly}--\ref{app:tetra} give implementation details,
solver diagnostics and independent checks.

\subsection{Constant coefficients on triangles}\label{sec:unittri}
Take $A=I$ and $m=2$. Divide each square in a uniform $N$-by-$N$ grid along
its southwest--northeast diagonal. Here $h=\sqrt{2}/N$ and
$L_hv=\operatorname{tr}(\Hw v)$ belongs to $P_{k+2}(T)$.
Table~\ref{tab:numTriangle} gives the residual and energy rates
predicted by \eqref{est1}. The largest relative excess over the
projection lower bound occurs at $k=1$, $N=4$, and is about
0.07\%. For the identity tensor on these triangles, the observed final
cell-value rates are close to one and two for $k=0$ and $1$,
respectively.

\begin{table}[!htbp]
\centering
\caption{Constant coefficients on uniform triangles with $m=2$.}
\label{tab:numTriangle}
\footnotesize\setlength{\tabcolsep}{2pt}
\begin{tabular}{@{}r rr rr rr rr@{}}
\hline
$N$ & $R_h$ & $p_R$ & $E_h$ & $p_E$ & $U_h$ & $p_U$ & $F_{k+2,h}$ & $\rho_h$\\
\hline
\multicolumn{9}{l}{$k=0$}\\
4 & $3.764\!\times\!10^{-1}$ & -- & $3.471\!\times\!10^{-1}$ & -- & $1.985\!\times\!10^{-1}$ & -- & $3.763\!\times\!10^{-1}$ & 1.00010\\
8 & $4.869\!\times\!10^{-2}$ & 2.950 & $4.298\!\times\!10^{-2}$ & 3.014 & $1.024\!\times\!10^{-1}$ & 0.955 & $4.869\!\times\!10^{-2}$ & 1.00000\\
16 & $6.139\!\times\!10^{-3}$ & 2.988 & $5.364\!\times\!10^{-3}$ & 3.002 & $5.162\!\times\!10^{-2}$ & 0.988 & $6.139\!\times\!10^{-3}$ & 1.00000\\
32 & $7.690\!\times\!10^{-4}$ & 2.997 & $6.705\!\times\!10^{-4}$ & 3.000 & $2.586\!\times\!10^{-2}$ & 0.997 & $7.690\!\times\!10^{-4}$ & 1.00000\\
64 & $9.618\!\times\!10^{-5}$ & 2.999 & $8.381\!\times\!10^{-5}$ & 3.000 & $1.293\!\times\!10^{-2}$ & 0.999 & $9.618\!\times\!10^{-5}$ & 1.00000\\
\hline
\multicolumn{9}{l}{$k=1$}\\
4 & $4.936\!\times\!10^{-2}$ & -- & $1.874\!\times\!10^{-1}$ & -- & $4.969\!\times\!10^{-2}$ & -- & $4.932\!\times\!10^{-2}$ & 1.00066\\
8 & $3.182\!\times\!10^{-3}$ & 3.955 & $1.227\!\times\!10^{-2}$ & 3.934 & $1.303\!\times\!10^{-2}$ & 1.932 & $3.182\!\times\!10^{-3}$ & 1.00000\\
16 & $2.004\!\times\!10^{-4}$ & 3.989 & $7.718\!\times\!10^{-4}$ & 3.990 & $3.280\!\times\!10^{-3}$ & 1.989 & $2.004\!\times\!10^{-4}$ & 1.00000\\
32 & $1.255\!\times\!10^{-5}$ & 3.997 & $4.824\!\times\!10^{-5}$ & 4.000 & $8.210\!\times\!10^{-4}$ & 1.998 & $1.255\!\times\!10^{-5}$ & 1.00000\\
\hline
\end{tabular}
\end{table}

\subsection{Discontinuous coefficients on polygons}\label{sec:fittedpoly}
We use the symmetric coefficient tensor
\[
 A_{\rm aff}(x,y)=
 \begin{pmatrix}
  2+x+\mathbf 1_{\{x>1/2\}} & 1/2\\[2pt]
  1/2 & 1+y
 \end{pmatrix}.
\]
The jump at $x=1/2$ follows mesh edges. Write $A_{\rm sm}$ for the
same tensor with the jump term removed. For either tensor with diagonal
entries $a,b$, the Cord\`es quotient is
$(a^2+b^2+1/2)/(a+b)^2$. Since $a\ge b$, it decreases with $b$.
At $b=1$ it increases with $a\ge2$. The essential supremum is therefore
$21/32$ for $A_{\rm sm}$ and $7/10$ for $A_{\rm aff}$, approached
at $(1,0)$ in both cases. Thus \eqref{eq:cordes} holds with
$\varepsilon=11/21$ and $3/7$, respectively.

For the mesh construction, take $4\mid N$. Let $\eta_i=1$ for odd $i$
and $\eta_i=0$ for even $i$. Start
from the rectangles with grid lines
$x_i=(i+\eta_i/8)/N$ and $y_j=(j-\eta_j/8)/N$.
Since $N/2$ is even, $\eta_{N/2}=0$ and $x_{N/2}=1/2$.
At each interior grid vertex with $i+j$ even and $i\ne N/2$, mark
points one third of the way along its four incident edges. Join the
four points in cyclic order to make a quadrilateral, cutting that
corner off each neighboring rectangle. The resulting meshes contain
quadrilaterals, pentagons, and, from $N=8$ onward, hexagons.
Their maximum diameter is $h=9\sqrt{2}/(8N)$. Joining the vertex
barycenter of each convex polygon to its vertices leaves the common
edges intact. After scaling by $N$ and translation, the construction
uses a fixed finite set of nondegenerate polygon and triangle shapes.
The parent mesh is quasi-uniform and its subdivision satisfies
Corollary~\ref{cor:polytopal}.
The triangle rows in Table~\ref{tab:numPolygon}(b) use the uniform
triangulation of Section~\ref{sec:unittri}.

\begin{table}[!htbp]
\centering
\caption{Both panels use $m=2$. (a) Fitted polygons with the discontinuous affine tensor. (b) Cell-error diagnostic. We report $\|Q_0u-u_0\|_\Omega$ for $k=0$ on both meshes. Here $\chi=\mathbf 1_{x>1/2}$, $A_0$ has diagonal $(2,1)$ and off-diagonal entries $1/2$, and $A_{\rm sm}=A_0+\operatorname{diag}(x,y)$. The last column includes two negative rates for $A_{\rm aff}$. The cell estimates in Corollaries~\ref{cor:physical} and~\ref{cor:polytopal} assume $k\ge2$.}
\label{tab:numPolygon}
\footnotesize\setlength{\tabcolsep}{2pt}
\begin{tabular}{@{}r rr rr rr rr@{}}
\hline
\multicolumn{9}{l}{(a) Fitted polygons with $A_{\rm aff}$}\\
$N$ & $R_h$ & $p_R$ & $E_h$ & $p_E$ & $U_h$ & $p_U$ & $F_{k+3,h}$ & $\rho_h$\\
\hline
\multicolumn{9}{l}{$k=0$}\\
4 & $1.914\!\times\!10^{-1}$ & -- & $1.139$ & -- & $2.353\!\times\!10^{-1}$ & -- & $1.633\!\times\!10^{-1}$ & 1.17176\\
8 & $1.081\!\times\!10^{-2}$ & 4.146 & $1.458\!\times\!10^{-1}$ & 2.966 & $1.205\!\times\!10^{-1}$ & 0.966 & $1.079\!\times\!10^{-2}$ & 1.00172\\
16 & $6.611\!\times\!10^{-4}$ & 4.032 & $1.801\!\times\!10^{-2}$ & 3.017 & $6.049\!\times\!10^{-2}$ & 0.994 & $6.610\!\times\!10^{-4}$ & 1.00009\\
32 & $4.066\!\times\!10^{-5}$ & 4.023 & $2.227\!\times\!10^{-3}$ & 3.016 & $3.125\!\times\!10^{-2}$ & 0.953 & $4.066\!\times\!10^{-5}$ & 1.00001\\
64 & $2.517\!\times\!10^{-6}$ & 4.014 & $2.765\!\times\!10^{-4}$ & 3.009 & $1.827\!\times\!10^{-2}$ & 0.774 & $2.517\!\times\!10^{-6}$ & 1.00000\\
\hline
\multicolumn{9}{l}{$k=1$}\\
4 & $2.533\!\times\!10^{-2}$ & -- & $2.334\!\times\!10^{-1}$ & -- & $6.535\!\times\!10^{-2}$ & -- & $2.204\!\times\!10^{-2}$ & 1.14897\\
8 & $6.700\!\times\!10^{-4}$ & 5.240 & $1.449\!\times\!10^{-2}$ & 4.010 & $1.628\!\times\!10^{-2}$ & 2.005 & $6.603\!\times\!10^{-4}$ & 1.01462\\
16 & $2.031\!\times\!10^{-5}$ & 5.044 & $8.928\!\times\!10^{-4}$ & 4.020 & $4.001\!\times\!10^{-3}$ & 2.025 & $2.029\!\times\!10^{-5}$ & 1.00094\\
32 & $6.259\!\times\!10^{-7}$ & 5.020 & $5.537\!\times\!10^{-5}$ & 4.011 & $9.904\!\times\!10^{-4}$ & 2.014 & $6.258\!\times\!10^{-7}$ & 1.00005\\
\hline
\end{tabular}
\par\medskip
\begin{tabular}{@{}ll rrr r@{}}
\hline
\multicolumn{6}{l}{(b) Projected cell error for $k=0$, $m=2$}\\
Mesh & Tensor & $N=16$ & $N=32$ & $N=64$ & $p_{\rm proj}(32,64)$\\
\hline
Triangles & $I$ & $1.423\!\times\!10^{-3}$ & $4.908\!\times\!10^{-4}$ & $1.721\!\times\!10^{-4}$ & 1.512\\
Triangles & $\operatorname{diag}(2,1)$ & $1.872\!\times\!10^{-3}$ & $7.919\!\times\!10^{-4}$ & $3.633\!\times\!10^{-4}$ & 1.124\\
Triangles & $A_0$ & $1.155\!\times\!10^{-3}$ & $5.271\!\times\!10^{-4}$ & $2.582\!\times\!10^{-4}$ & 1.029\\
Triangles & $A_{\rm sm}$ & $2.333\!\times\!10^{-3}$ & $1.255\!\times\!10^{-3}$ & $6.404\!\times\!10^{-4}$ & 0.970\\
Triangles & $A_{\rm aff}$ & $8.374\!\times\!10^{-3}$ & $9.401\!\times\!10^{-3}$ & $1.311\!\times\!10^{-2}$ & -0.480\\
Triangles & $(1+\chi)I$ & $1.423\!\times\!10^{-3}$ & $4.908\!\times\!10^{-4}$ & $1.721\!\times\!10^{-4}$ & 1.512\\
Triangles & $\operatorname{diag}(2+\chi,1)$ & $2.549\!\times\!10^{-3}$ & $1.153\!\times\!10^{-3}$ & $5.535\!\times\!10^{-4}$ & 1.059\\
Polygons & $I$ & $3.027\!\times\!10^{-3}$ & $1.172\!\times\!10^{-3}$ & $5.180\!\times\!10^{-4}$ & 1.178\\
Polygons & $A_{\rm aff}$ & $1.079\!\times\!10^{-2}$ & $1.015\!\times\!10^{-2}$ & $1.084\!\times\!10^{-2}$ & -0.095\\
\hline
\end{tabular}
\par\smallskip\begin{minipage}{0.94\linewidth}\footnotesize
\textit{Note to (b).} On triangles the projected errors for $I$ and $(1+\chi)I$ agree to four significant figures. The fitted scalar factor cancels from the fixed-mesh limiting constraint (Proposition~\ref{prop:range}).
\end{minipage}
\end{table}

On these fitted polygons $A$ is affine on each cell, so $A:\Hw v$
belongs to $P_{k+3}(T)$ and $F_{k+3,h}$ is a lower bound.
The measured residual approaches this bound. Table~\ref{tab:numPolygon}(a)
shows faster decay of the residual than of the projected energy error
for both degrees on the last common refinement from $N=16$ to $32$.
The bound in \eqref{est1} is of order $h^{k+3}$ for both quantities.

\smallskip\noindent\textit{Cell-error diagnostic for $k=0$.}
For $A_{\rm aff}$ and $m=2$, the negative rates $-0.480$ and
$-0.095$ in Table~\ref{tab:numPolygon}(b) concern the projected
cell error $\|Q_0u-u_0\|_\Omega$. The total $L^2$ error decreases on both
meshes because the two squared errors satisfy
$U_h^2=\|u-Q_0u\|_\Omega^2+\|Q_0u-u_0\|_\Omega^2$ and the first term
decreases more than the second grows. On the $N=64$ triangles the
projected exact solution gives an equation residual of $2.088\!\times\!10^{-4}$, while
the computed solution attains $1.756\!\times\!10^{-6}$, or 1.000002 times the
polynomial lower bound. Since the classical Hessian of a constant cell
vanishes, the weak Hessian fits the load through the two trace
discrepancies in \eqref{eq:ibp}.
Removing the coefficient jump restores decay of the projected cell
error on the three triangle meshes tested. For the fitted scalar jump
$A=c_T I$, $c_T=1+\chi|_T$, the manufactured load is $c_T\Delta u$.
The fixed-mesh constraint of Proposition~\ref{prop:range} reduces on
each cell to $\operatorname{tr}(\Hw v)=\pi_{k+2,h}\Delta u$, the same
constraint as for $A=I$. Thus the limiting penalty minimizer is the
same for the two tensors. Appendix~\ref{app:assembly} gives the reassembly and
coefficient controls.

To test Corollary~\ref{cor:limited} at limited global regularity, we
use the fitted polygons with $A=A_{\rm aff}$ and $m=2$. Take
\[
 u(x,y)=(x-\tfrac12)_+^2(1-x)\sin(\pi y),\qquad t_+=\max\{t,0\}.
\]
Here $u$ and $\nabla u$ are continuous across $x=1/2$ and the two
traces of $\partial_{xx}u$ differ by $\sin(\pi y)$ there. Thus
$u\in H^2(\Omega)\cap H^1_0(\Omega)$, with smooth restrictions to
the two half squares and a jump in its Hessian. We set $f=A:D^2u$
on each half. With $k=1$ and $N=32$, the residual, projected energy error, and cell-value
error are $3.107\!\times\!10^{-9}$, $7.582\!\times\!10^{-7}$, and $2.089\!\times\!10^{-5}$, respectively.
Their rates on the last refinement are 5.027, 3.984,
and 1.923, respectively. The fitted-partition estimate gives
an upper bound of order four for $R_h$ and $E_h$. The cell-value rate
is empirical.

\subsection{Implementation}\label{sec:implementation}
The edge basis consists of Legendre polynomials in a common edge
coordinate, and the cell tests for \eqref{2.4} use an $L^2$-orthonormal
polynomial basis. Integrals over triangles use a tensor-product Gauss
rule under a Duffy map, applied on a fan of triangles for polygons, with
ten points per coordinate and per edge for assembly and a separate
fourteen-point rule for the errors. In cell coordinates scaled by
$\ell=1/N$, the objective $\ell^2J_h$ becomes
$\|D\mathbf v-\mathbf b\|_2^2+\tau\mathbf v^\top K\mathbf v$ plus a
constant, with $\tau=\ell^{2m+4}$ and $K=G_m^\top G_m$, where $G_m$ represents the two scaled trace discrepancies. We solve the equivalent augmented
system with blocks $K$, $D^\top$, $D$ and $-\tau I$ after a symmetric
diagonal scaling, by sparse pivoted LU with iterative refinement.
Forming the normal matrix $D^\top D+\tau K$ is avoided because of the
conditioning shown in Section~\ref{sec:conditioning}.
Appendix~\ref{app:assembly} gives the scaling, the
pivoted QR comparisons on the coarsest grids, and reassembly with
higher-order rules, which changes the reported errors for $k=0,1$ at
$N=32$ by less than $10^{-7}$ in relative terms.

\smallskip\noindent\textit{Integration with rough coefficients.}
The method in \eqref{fem} uses exact integrals. For arbitrary
$A\in L^\infty$ the required entries are moments of
$a_{ij}a_{pq}$ against products of Hessian polynomials and of
$f a_{ij}$ against individual Hessian polynomials. Values at finitely
many points do not determine these moments for an $L^\infty$
equivalence class. For a specified coefficient representation one
must evaluate the moments or control their approximation.
For example, write $b_f(v)=(f,L_hv)_\Omega$. Suppose assembly gives
a symmetric form $\widetilde B_h$ and a load $\widetilde b_f$ with
\[
 \begin{aligned}
 |(\widetilde B_h-B_h)(w,v)|&\le\delta_B\En{w}\En{v},\\
 |(\widetilde b_f-b_f)(v)|&\le\delta_f\En{v},\qquad 0\le\delta_B<1 .
 \end{aligned}
\]
The assembled form is then coercive in the exact energy. Testing the
difference of the two equations with $\widetilde u_h-u_h$ gives
$\|\widetilde u_h-u_h\|_{E,h}\le
(\delta_f+\delta_B\|u_h\|_{E,h})/(1-\delta_B)$.
Here $\widetilde u_h$ is the assembled solution. A quadrature error
estimate requires bounds on these two defects for the chosen data
and integration rule.

\subsection{Quadratic cells and graded meshes}\label{sec:quadratic}
On the uniform triangles with $A=I$ we take $k=2$ and $m=2$. For
$e_0=u-u_0$ we evaluate the cell polynomial and its derivatives
against the exact value, gradient, and Hessian.
Table~\ref{tab:physical} gives their $L^2$ norms along with
the two quantities in Theorem~\ref{thm:residual}.
The Hessian norm counts both off-diagonal entries.

\begin{table}[!htbp]
\centering
\caption{Residual, projected energy error, and physical cell errors for
$k=2$ and $m=2$ on uniform triangles. The last row gives the rate on the final refinement.}
\label{tab:physical}
\footnotesize\setlength{\tabcolsep}{3pt}
\begin{tabular}{@{}r rrrrr@{}}
\hline
$N$ & $R_h$ & $E_h$ & $\|e_0\|$ & $\|\nabla_h e_0\|$ & $\|D_h^2e_0\|$\\
\hline
4 & $5.319\!\times\!10^{-3}$ & $6.672\!\times\!10^{-2}$ & $9.048\!\times\!10^{-3}$ & $3.622\!\times\!10^{-1}$ & $1.019\!\times\!10^{1}$\\
8 & $1.708\!\times\!10^{-4}$ & $2.191\!\times\!10^{-3}$ & $1.178\!\times\!10^{-3}$ & $9.384\!\times\!10^{-2}$ & $5.236$\\
16 & $5.375\!\times\!10^{-6}$ & $6.922\!\times\!10^{-5}$ & $1.491\!\times\!10^{-4}$ & $2.367\!\times\!10^{-2}$ & $2.636$\\
32 & $1.683\!\times\!10^{-7}$ & $2.167\!\times\!10^{-6}$ & $1.870\!\times\!10^{-5}$ & $5.929\!\times\!10^{-3}$ & $1.320$\\
\hline
$p_{16\to32}$ & 4.997 & 4.997 & 2.995 & 1.997 & 0.998\\
\hline
\end{tabular}
\end{table}
The final residual and energy rates are 4.997 and 4.997,
and the cell Hessian rate is 0.998, as predicted by
\eqref{est1} and \eqref{eq:actualinterior}. At $N=32$ there are
$55\,680$ primal coefficients.

We test Theorem~\ref{thm:natural} on graded triangles with
$k=2$, $m=-2$ and $A=A_{\rm aff}$. On the grid of spacing $\ell=1/N$,
divide the square $[0,\ell]^2$ along its northwest--southeast diagonal
and all other squares along their southwest--northeast diagonals.
In the triangle with vertices $(0,0),(\ell,0),(0,\ell)$, repeatedly
halve both boundary legs and triangulate each intervening strip.
All triangle shapes belong to a fixed finite family, while
$h/h_{\min}=N$. For $N=4,8,16,32$ the ratios
$U_{2,h}/\mathcal A_{2,h}(u)$ are 1.037, 1.031, 1.029, 1.028, respectively.
Every constant symmetric matrix is the Hessian of a quadratic, so
we evaluate $\mathcal A_{2,h}(u)$ by integrating the error from the
cell mean of the analytic Hessian. The last Hessian-error rate is
0.998.

\smallskip\noindent\textit{A corner singularity on radially graded
meshes.} The smooth solution above does not benefit from grading. To
test whether the grading-independent constant in
Theorem~\ref{thm:natural} transfers the gain of a graded mesh to the
computed solution, take $k=2$, $m=-2$ and the smooth tensor $A_{\rm sm}$
from Section~\ref{sec:fittedpoly} ($\varepsilon=11/21$). Set
\[
 u(x,y)=r^{-1/2}\,xy\,(1-x)(1-y),\qquad r=(x^2+y^2)^{1/2},\qquad f=A:D^2u .
\]
Near the origin $u$ behaves like $r^{3/2}$, so $|D^2u|\sim r^{-1/2}$,
$u\in H^2(\Omega)\cap H^1_0(\Omega)$, and $u\in H^{2+t}(\Omega)$ only
for $t<1/2$. On uniform meshes $\mathcal A_{2,h}(u)\asymp h^{1/2}$.
We map the vertices of the uniform $N$-by-$N$ triangulation of
Section~\ref{sec:unittri} by the max-norm radial map
$x\mapsto x\,\|x\|_\infty^{\gamma-1}$,
and retain the original connectivity. These meshes are shape regular
for fixed $\gamma\ge1$. For instance, in the sector $x_1\ge x_2$ the
map sends column $i$ to $x_1=(i/N)^\gamma$. In strip $i\ge1$ the
column width and the length of a mapped vertical edge are comparable
to $N^{-\gamma}(i+1)^{\gamma-1}$. Each triangle there has such a vertical
edge, its altitude is the strip width, and its other edges have at most a
constant multiple of that length. The other sector follows by symmetry
and the corner triangles are isosceles. For $\gamma=3$ the cell diameters are of order
$N^{-3}$ in the first layer and $O(N^{-1}r^{2/3})$ at
distance $r$ outside that layer. The first layer contributes
$O(N^{-3})$ to $\mathcal A_{2,h}(u)^2$ since $|D^2u|=O(r^{-1/2})$.
On the other layers $|D^3u|=O(r^{-3/2})$, so local constant
approximation of the Hessian bounds their total squared contribution by
$C N^{-2}\int_{N^{-3}}^{\sqrt2}r^{-2/3}\,dr$. Thus
$\mathcal A_{2,h}(u)=O(N^{-1})$ with the same number of unknowns
as the uniform mesh. Table~\ref{tab:corner}(a) compares $\gamma=1$
(uniform) with $\gamma=3$. For the enriched element the ratio
$U_{2,h}/\mathcal A_{2,h}(u)$ stays between 1.02 and
1.14 on both families, although $h/h_{\min}$ grows like
$N^2$ on the graded meshes, whose shape-regularity constant stays
fixed. The Hessian error therefore inherits the rate of the best
approximation: 0.517 on the uniform meshes and
0.981 on the graded meshes on the last refinement. At
$N=32$ the graded mesh reduces $U_{2,h}$ by a factor
2.16 for the same $55\,680$ primal coefficients. On the
same graded meshes the smaller element of Remark~\ref{rem:cheap} gives
a ratio of 4.092 at $N=4$ and 1.256 at
$N=32$, with $33\,856$ primal coefficients on the finest
grid. For this element, grading first improves the Hessian error over
the corresponding uniform mesh at $N=16$. Both elements use the same
quadratic cell space and the same best Hessian approximation.

\smallskip\noindent\textit{Two penalties on the same mesh.}
Table~\ref{tab:corner}(b) fixes $A=I$, $k=2$ and the smooth solution
$u=\sin(\pi x)\sin(2\pi y)$, with $f=-5\pi^2u$. Each row compares
$m=-2$ and $m=2$ using the same mesh, load and best-approximation
denominator. On uniform grids the two Hessian errors are close. On the
graded grids the natural-weight error stays within $15\%$ of the best
approximation, reaching 1.107 times the optimum at $N=32$.
For $m=2$ the ratio decreases on all three refinements. The precision
of the last two entries merits separate checks. At $N=16$ the eleven
solver and assembly settings agree to two significant digits. At $N=32$
the largest and smallest multipliers $h_T^8$ differ by the factor
$(h/h_{\min})^8=2977^8$. The starred ratio, 1.115, uses
extended-precision assembly with rational reference moments. Appendix~\ref{app:singular}
compares the three moment calculations with the binary64 assemblies and
reports the stronger-grading test ($\gamma=4$). These four mesh levels
do not determine the asymptotic dependence of the $m=2$ cell error on
grading.

\begin{table}[!htbp]
\centering
\caption{Hessian accuracy for $k=2$ on uniform ($\gamma=1$) and radially graded
($\gamma=3$) triangles, with $\rho_2=U_{2,h}/\mathcal A_{2,h}(u)$.
Panel (a) compares both natural-weight elements. The rate $p$ is
measured with respect to $N$. Panel (b) uses the enriched element.
The starred ratio uses the moment calculation in Appendix~\ref{app:singular}.
Both this panel and Table~\ref{tab:weights} use 10-point assembly for
the scaled augmented condition estimate $\widehat\kappa_1$ (Appendix~\ref{app:conditioning}).}
\label{tab:corner}
\footnotesize\setlength{\tabcolsep}{2.5pt}
\begin{tabular}{@{}rrrr rrr rrr@{}}
\hline
\multicolumn{10}{l}{(a) Corner singularity, $A=A_{\rm sm}$ and $m=-2$}\\
 & & & &\multicolumn{3}{c}{Enriched element}&\multicolumn{3}{c}{Smaller element}\\
\cline{5-7}\cline{8-10}
$\gamma$ & $N$ & $h_{\min}$ & $\mathcal A_{2,h}(u)$ &
$U_{2,h}$ & $\rho_2$ & $p$ & $U_{2,h}$ & $\rho_2$ & $p$\\
\hline
1 & 4 & $3.536\!\times\!10^{-1}$ & 0.3371 & 0.3472 & 1.030 & -- & 0.4016 & 1.191 & --\\
1 & 8 & $1.768\!\times\!10^{-1}$ & 0.2274 & 0.2332 & 1.025 & 0.575 & 0.2587 & 1.138 & 0.634\\
1 & 16 & $8.839\!\times\!10^{-2}$ & 0.1571 & 0.1607 & 1.023 & 0.537 & 0.1783 & 1.134 & 0.538\\
1 & 32 & $4.419\!\times\!10^{-2}$ & 0.1100 & 0.1123 & 1.021 & 0.517 & 0.1248 & 1.134 & 0.515\\
\hline
3 & 4 & $2.210\!\times\!10^{-2}$ & 0.3234 & 0.3673 & 1.136 & -- & 1.3231 & 4.092 & --\\
3 & 8 & $2.762\!\times\!10^{-3}$ & 0.1786 & 0.1989 & 1.114 & 0.885 & 0.4088 & 2.289 & 1.695\\
3 & 16 & $3.453\!\times\!10^{-4}$ & 0.0923 & 0.1026 & 1.112 & 0.955 & 0.1323 & 1.434 & 1.627\\
3 & 32 & $4.316\!\times\!10^{-5}$ & 0.0467 & 0.0520 & 1.113 & 0.981 & 0.0586 & 1.256 & 1.174\\
\hline
\end{tabular}
\par\medskip
\begin{tabular}{@{}rr r r rr rr@{}}
\hline
\multicolumn{8}{l}{(b) Smooth sine solution, $A=I$}\\
 & & & & \multicolumn{2}{c}{$\rho_2$} & \multicolumn{2}{c}{$\widehat\kappa_1$}\\
$\gamma$ & $N$ & $h/h_{\min}$ & $\mathcal A_{2,h}(u)$
 & $m=-2$ & $m=2$ & $m=-2$ & $m=2$\\
\hline
1 & 4 & 1 & 9.7729 & 1.041 & 1.043 & $2.19\!\times\!10^{4}$ & $2.71\!\times\!10^{4}$\\
1 & 8 & 1 & 5.0502 & 1.039 & 1.037 & $2.19\!\times\!10^{4}$ & $2.72\!\times\!10^{4}$\\
1 & 16 & 1 & 2.5463 & 1.038 & 1.035 & $4.13\!\times\!10^{4}$ & $2.41\!\times\!10^{4}$\\
1 & 32 & 1 & 1.2758 & 1.038 & 1.035 & $5.01\!\times\!10^{5}$ & $3.04\!\times\!10^{4}$\\
3 & 4 & 37 & 14.4500 & 1.146 & 292.1 & $7.84\!\times\!10^{5}$ & $1.50\!\times\!10^{7}$\\
3 & 8 & 169 & 9.1065 & 1.137 & 73.82 & $8.06\!\times\!10^{5}$ & $1.54\!\times\!10^{7}$\\
3 & 16 & 721 & 4.8882 & 1.117 & 2.9 & $8.33\!\times\!10^{5}$ & $1.56\!\times\!10^{7}$\\
3 & 32 & 2977 & 2.4745 & 1.107 & $1.115^{*}$ & $8.44\!\times\!10^{5}$ & $1.61\!\times\!10^{7}$\\
\hline
\end{tabular}
\end{table}

\subsection{Conditioning of the primal normal matrix}\label{sec:conditioning}
For $A=I$ and penalty exponent $m$, let $H_m=D^\top D+\tau G_m^\top G_m$
in the coefficient basis of Section~\ref{sec:implementation}. Compare the
tangential face mode from the proof of Theorem~\ref{thm:meshstability}
with the unit normal gradient on the same face $e$. In both modes all
other fields vanish. Their
coefficient vectors have equal Euclidean length because the Cartesian
components use the same constant basis function and scaling. Both
have penalty $|e|\sum_{T\in\mathcal T(e)}h_T^{2m+3}$, where
$\mathcal T(e)$ denotes the adjacent cells. The tangential vector has
zero weak Laplacian. For the normal vector, the test $\varphi=1$ gives
$|\int_T L_hv|=|e|$ on each adjacent cell. Cauchy--Schwarz and the
ratio of the two Rayleigh quotients give
\[
 \kappa_2(H_m)\ge 1+
 \frac{|e|\sum_{T\in\mathcal T(e)}|T|^{-1}}
      {\sum_{T\in\mathcal T(e)}h_T^{2m+3}} .
\]
The scalar factor $\ell^2$ in the matrix energy cancels. On shape-regular
simplices a face of a smallest cell thus yields the lower bound
$1+c h_{\min}^{-(2m+4)}$, with $c$ depending on the geometry and $m$.
On the radial grids of Section~\ref{sec:quadratic}, the corner diagonal
has length $h_c=\sqrt2 N^{-\gamma}$ and both adjacent triangles
have area $h_c^2/4$. It realizes $h_{\min}$ since both coordinate increments
of every mapped southwest--northeast diagonal are at least $N^{-\gamma}$
for $\gamma\ge1$. The bound on this family is consequently
$1+4h_{\min}^{-(2m+4)}$. For $m=2$ on the uniform triangles,
$h=\sqrt{2}/N$ gives, for every cell degree $k$,
\begin{equation}\label{eq:condition}
 \kappa_2(H)\ \ge\ 1+4h^{-8}=1+N^8/4,\qquad H=H_2=D^\top D+\ell^8K .
\end{equation}
For $m=2$ and $\gamma=3$ the bound is $1+N^{24}/4$. For $m=-2$ this
face gives the lower bound $5$ for every $N$.

\begin{table}[!htbp]
\centering
\caption{Spectral condition numbers of the primal normal matrices on uniform triangles.
The last column is the analytic lower bound for $m=2$.}
\label{tab:conditioning}
\footnotesize\setlength{\tabcolsep}{3pt}
\begin{tabular}{@{}rr rrr r@{}}
\hline
$k$ & $N$ & $m=-2$ & $m=0$ & $m=2$ & $1+N^8/4$\\
\hline
0 & 2 & $4.106\!\times\!10^{4}$ & $1.642\!\times\!10^{5}$ & $6.568\!\times\!10^{5}$ & $65$\\
0 & 4 & $4.177\!\times\!10^{4}$ & $2.672\!\times\!10^{6}$ & $1.710\!\times\!10^{8}$ & $16\,385$\\
0 & 8 & $4.196\!\times\!10^{4}$ & $4.295\!\times\!10^{7}$ & $4.398\!\times\!10^{10}$ & $4\,194\,305$\\
\hline
1 & 2 & $2.649\!\times\!10^{5}$ & $1.060\!\times\!10^{6}$ & $4.239\!\times\!10^{6}$ & $65$\\
1 & 4 & $2.663\!\times\!10^{5}$ & $1.704\!\times\!10^{7}$ & $1.091\!\times\!10^{9}$ & $16\,385$\\
1 & 8 & $1.455\!\times\!10^{6}$ & $2.731\!\times\!10^{8}$ & $2.796\!\times\!10^{11}$ & $4\,194\,305$\\
\hline
\end{tabular}
\end{table}
Table~\ref{tab:conditioning} gives the squared ratio of the extreme
singular values of $D$ stacked over $\sqrt\tau\,G_m$. On these levels
the $m=2$ values grow approximately as $N^8$ and the $m=0$ values as
$N^4$, the powers of $h^{-1}$ in the bound $1+4h^{-(2m+4)}$.

For $m=2$ at $N=32$,
\eqref{eq:condition} itself gives $1+2^{38}$.
Sharper lower bounds from two Rayleigh quotients (Appendix~\ref{app:conditioning}) exceed the reciprocal of the binary64 unit roundoff for
$k=1$ and $k=2$. Direct formation of the normal matrix can therefore
obscure its smallest eigenvalues. We use the rectangular stack for the
spectra in Table~\ref{tab:conditioning}. In Table~\ref{tab:corner}(b)
we compare rectangular QR and augmented solves. On the graded $m=2$
meshes, Appendix~\ref{app:singular} gives the eleven checks at $N=16$ and the separate
moment calculation at $N=32$.

\subsection{Penalty comparison}
Table~\ref{tab:weights} uses the same sine solution, loads, spaces,
and meshes for $m=-2,0,2$.
The last column is a one-norm condition estimate of the scaled
augmented matrix used for the solve. Appendix~\ref{app:conditioning}
describes the estimator and the effect of residual-basis signs.
For $k=m=2$ on the fitted polygons, the two assemblies agree to
two significant figures in $R_h$, as reported here and in
Table~\ref{tab:cut}(a).

\begin{table}[!htbp]
\centering
\caption{Effect of the penalty exponent at $N=32$. The columns give
the scalar residual, cell-value error, broken cell-Hessian error,
projected-energy rate from $N=16$ to $32$, and estimated condition
number of the scaled augmented system. The triangles use $A=I$ and the polygons use $A_{\rm aff}$.}
\label{tab:weights}
\footnotesize\setlength{\tabcolsep}{4pt}
\begin{tabular}{@{}lrr rrrrr@{}}
\hline
Mesh & $k$ & $m$ & $R_h$ & $U_h$ & $U_{2,h}$ & $p_E$ & $\widehat\kappa_1$\\
\hline
Triangles & 0 & -2 & $24.2$ & $0.4901$ & $24.7$ & -1.019 & $2.28\!\times\!10^{3}$\\
 &  & 0 & $5.27\!\times\!10^{-3}$ & $2.586\!\times\!10^{-2}$ & $24.7$ & 1.001 & $1.42\!\times\!10^{4}$\\
 &  & 2 & $7.69\!\times\!10^{-4}$ & $2.586\!\times\!10^{-2}$ & $24.7$ & 3.000 & $1.42\!\times\!10^{4}$\\
 & 1 & -2 & $6.07$ & $0.1203$ & $24.7$ & -0.003 & $2.79\!\times\!10^{5}$\\
 &  & 0 & $3.37\!\times\!10^{-5}$ & $8.210\!\times\!10^{-4}$ & $24.7$ & 2.000 & $1.06\!\times\!10^{4}$\\
 &  & 2 & $1.26\!\times\!10^{-5}$ & $8.210\!\times\!10^{-4}$ & $24.7$ & 4.000 & $1.06\!\times\!10^{4}$\\
 & 2 & -2 & $0.133$ & $2.413\!\times\!10^{-4}$ & $1.32$ & 0.998 & $5.01\!\times\!10^{5}$\\
 &  & 0 & $5.96\!\times\!10^{-7}$ & $1.870\!\times\!10^{-5}$ & $1.32$ & 2.997 & $3.04\!\times\!10^{4}$\\
 &  & 2 & $1.68\!\times\!10^{-7}$ & $1.870\!\times\!10^{-5}$ & $1.32$ & 4.997 & $3.04\!\times\!10^{4}$\\
\hline
Polygons & 0 & -2 & $40.6$ & $0.4559$ & $24.7$ & -1.079 & $6.56\!\times\!10^{5}$\\
 &  & 0 & $2.31\!\times\!10^{-2}$ & $3.136\!\times\!10^{-2}$ & $24.7$ & 0.991 & $4.81\!\times\!10^{5}$\\
 &  & 2 & $4.07\!\times\!10^{-5}$ & $3.125\!\times\!10^{-2}$ & $24.7$ & 3.016 & $8.81\!\times\!10^{6}$\\
 & 1 & -2 & $4.68$ & $5.795\!\times\!10^{-2}$ & $24.7$ & 0.035 & $5.10\!\times\!10^{6}$\\
 &  & 0 & $1.20\!\times\!10^{-3}$ & $9.815\!\times\!10^{-4}$ & $24.7$ & 2.026 & $1.14\!\times\!10^{6}$\\
 &  & 2 & $6.26\!\times\!10^{-7}$ & $9.904\!\times\!10^{-4}$ & $24.7$ & 4.011 & $4.51\!\times\!10^{6}$\\
 & 2 & -2 & $9.80\!\times\!10^{-2}$ & $1.036\!\times\!10^{-4}$ & $1.46$ & 1.030 & $1.48\!\times\!10^{6}$\\
 &  & 0 & $3.19\!\times\!10^{-5}$ & $2.719\!\times\!10^{-5}$ & $1.46$ & 2.996 & $6.42\!\times\!10^{6}$\\
 &  & 2 & $8.2\!\times\!10^{-9}$ & $2.811\!\times\!10^{-5}$ & $1.47$ & 4.991 & $5.32\!\times\!10^{7}$\\
\hline
\end{tabular}
\end{table}

On the $16$-to-$32$ refinement, all 18 observed projected-energy
rates are within 0.08 of $\min\{k+3,k+m+1\}$
from Remark~\ref{rem:scaling}. For $m=-2$ the projected energy error
grows for $k=0$, as Proposition~\ref{prop:growth} predicts, and changes
little for $k=1$. With $m=0$ the rates are close to $k+1$ for all three
degrees. These finite-grid rates show how strongly the energy depends
on the penalty exponent.

With the natural weights and $k=0$, the final triangle cell error is
0.490, close to $\|u\|_\Omega=1/2$, while $R_h$ reaches
24.20, close to $\|f\|_\Omega=5\pi^2/2$. The following
estimate explains the cell behaviour. Appendix~\ref{app:assembly} gives the polygon
and triangle sequences.

\begin{remark}[Limit of the constant cell field with natural weights]\label{rem:constantcell}
For $k=0$ and $m=-2$, let $z$ and $b$ denote the cell value and
value trace of $u_{h,-2}$ on a conforming shape-regular simplicial
mesh of a convex polytope. Since $\nabla_h z=0$, the first-order
broken Poincar\'e inequality used in the proof of
\cite[Theorem~3.1]{KaweckiSmears} bounds its norm by its jumps. Thus
\[
 \begin{aligned}
 \|z\|_\Omega^2
 &\le C\sum_{e\in\Fh} h_e^{-1}\|\jump z\|_e^2\\
 &\le Ch^2\sum_{T\in\Th} h_T^{-3}\|z-b\|_{\partial T}^2
 \le Ch^2\|f\|_\Omega^2 .
 \end{aligned}
\]
For the second bound, $b$ is single-valued on interior faces and
vanishes on boundary faces, and each face diameter is comparable to
its adjacent cell diameters. The last bound uses
$J_{h,-2}(u_{h,-2})\le J_{h,-2}(0)=\|f\|_\Omega^2$.
Thus $z\to0$ in $L^2$ and $U_h\to\|u\|_\Omega$ for fixed data as
$h\to0$. In the triangle test of Table~\ref{tab:weights}, the
computed value is $\|z\|_\Omega\approx0.0100$ at $N=32$.
\end{remark}

For $k=1$ the two finest natural-weight cell errors also change little
on either mesh. At $N=32$, $m=2$ gives
smaller residuals $R_h$ and cell-value errors $U_h$ than $m=-2$ in all
six mesh/degree pairs. For quadratic cells on polygons, the Hessian
error $U_{2,h}$ increases from $1.46$ to $1.47$ over the same change
of weights. The cell-value errors for $m=0$ and $m=2$ are very close on
triangles. On polygons with $k=1,2$, $m=0$ gives the smaller cell-value error and
$m=2$ the smaller scalar residual. For $k=0,1$ the classical cell
Hessian vanishes, so $U_{2,h}=\|D^2u\|_\Omega=5\pi^2/2$ for
all three weights.

The range tests recover all predicted polynomial output moments on
the identity and fitted affine benchmarks. Appendix~\ref{app:assembly} gives the rank-deficient example and the constrained solves
used to check Proposition~\ref{prop:range}.

\subsection{Quadratic cells and coefficient jumps}\label{sec:jumps}
Table~\ref{tab:cut}(a) uses $k=2$ and $m=2$. The first group uses the
polygons and discontinuous affine coefficient of Section~\ref{sec:fittedpoly}.
For this smooth solution, Corollary~\ref{cor:polytopal} gives the
broken $H^2$ cell bound of order $h$ with $m=2$ on this polygon family.
Theorem~\ref{thm:residual} gives the residual and energy bounds. Here
$A:\Hw v\in P_5(T)$ and the smooth load on each side has a degree-five
projection error $F_{5,h}=O(h^6)$. From $N=16$ to $32$ the measured rate
of $F_{5,h}$ is 6.017. At $N=32$ this lower bound is $8.18\!\times\!10^{-9}$, and
both independently assembled residuals are within 0.5\% of this value.
The residual thus follows the polynomial approximation of this load
on the measured fine grids. The general residual bound is $O(h^5)$.

In the second group, the triangles and all WG unknowns are those of
Section~\ref{sec:unittri}. Set $A=I$ to the left of $x=1/3$ and
$A=\operatorname{diag}(2,1)$ to the right. The solution is the same
smooth sine function, and the source on each side is
$f=-\pi^2(a_{11}+4)u$. Exactly $2N$ triangles meet both open
subdomains. We split them solely for integration, represent the scalar
contraction on each piece in an orthonormal basis of $P_{k+2}$, and
apply a local singular value decomposition to the stacked moments.
All 30 directions of each $30\times48$ cut-cell block are retained
on the four uniform meshes of panel (a).
Appendix~\ref{app:cut} gives the rank tolerance, a
check against the uncompressed rectangular system, and the reassembly
results. This case tests a known interface cutting the mesh.
The square is convex, the triangles are quasi-uniform, and the
smooth exact solution meets the regularity requirements of
Corollary~\ref{cor:physical}. The two tensors satisfy
\eqref{eq:cordes} with $\varepsilon=4/5$. The corollary therefore
gives $U_{2,h}=O(h)$ even across the unfitted coefficient jump,
consistent with the final rate in Table~\ref{tab:cut}(a).

Panel (b) tests the grading-independent estimate of
Theorem~\ref{thm:natural} with the same coefficient jump, solution
and load. We use the enriched quadratic element with $m=-2$ and the
radial mesh map of Section~\ref{sec:quadratic}. The interface crosses
elements for both $\gamma=1$ and $\gamma=3$. The six Hessian errors are
within $14\%$ of their respective local best approximations. At each
$N$ the best-approximation error itself is larger on the graded mesh
for this smooth solution. Appendix~\ref{app:cut} reports a second integration and
rectangular QR solve on every mesh.

\begin{table}[!htbp]
\centering
\caption{Quadratic cells with coefficient jumps. Panel (a) gives the
final refinement rates for the enriched element with $m=2$.
Reassembly changes the finest polygon residual by 0.39\%.
Panel (b) gives the best and computed Hessian errors for an unfitted
jump at $x=1/3$ with $m=-2$. Here $n_{\rm cut}$ counts triangles
meeting both open subdomains and $\rho_2=U_{2,h}/\mathcal A_{2,h}(u)$.}
\label{tab:cut}
\footnotesize\setlength{\tabcolsep}{3pt}
\begin{tabular}{@{}lr rrrr@{}}
\hline
\multicolumn{6}{l}{(a) Fitted polygons and uniform cut triangles, $m=2$}\\
Mesh & $N$ & $R_h$ & $E_h$ & $U_h$ & $U_{2,h}$\\
\hline
Fitted polygons & 4 & $3.95\!\times\!10^{-3}$ & $6.39\!\times\!10^{-2}$ & $1.23\!\times\!10^{-2}$ & $11.6$\\
 & 8 & $3.72\!\times\!10^{-5}$ & $2.00\!\times\!10^{-3}$ & $1.57\!\times\!10^{-3}$ & $5.95$\\
 & 16 & $5.32\!\times\!10^{-7}$ & $6.30\!\times\!10^{-5}$ & $2.04\!\times\!10^{-4}$ & $2.96$\\
 & 32 & $8.2\!\times\!10^{-9}$ & $1.98\!\times\!10^{-6}$ & $2.81\!\times\!10^{-5}$ & $1.47$\\
 & $p_{16\to32}$ & 6.0 & 4.991 & 2.861 & 1.010\\
\hline
Cut triangles & 4 & $9.53\!\times\!10^{-3}$ & $6.01\!\times\!10^{-2}$ & $8.57\!\times\!10^{-3}$ & $10.3$\\
 & 8 & $2.42\!\times\!10^{-4}$ & $2.07\!\times\!10^{-3}$ & $1.12\!\times\!10^{-3}$ & $5.26$\\
 & 16 & $6.05\!\times\!10^{-6}$ & $6.73\!\times\!10^{-5}$ & $1.44\!\times\!10^{-4}$ & $2.64$\\
 & 32 & $1.90\!\times\!10^{-7}$ & $2.15\!\times\!10^{-6}$ & $1.82\!\times\!10^{-5}$ & $1.31$\\
 & $p_{16\to32}$ & 4.992 & 4.971 & 2.985 & 1.005\\
\hline
\end{tabular}
\par\medskip
\begin{tabular}{@{}rrrrrrr@{}}
\hline
\multicolumn{7}{l}{(b) Uniform and graded cut triangles, $m=-2$}\\
$\gamma$ & $N$ & $h/h_{\min}$ & $n_{\rm cut}$ & $\mathcal A_{2,h}(u)$ & $U_{2,h}$ & $\rho_2$\\
\hline
1 & 4 & 1 & 8 & 9.7729 & 10.1492 & 1.039\\
1 & 8 & 1 & 16 & 5.0502 & 5.2090 & 1.031\\
1 & 16 & 1 & 32 & 2.5463 & 2.6230 & 1.030\\
\hline
3 & 4 & 37 & 10 & 14.4500 & 16.4079 & 1.135\\
3 & 8 & 169 & 22 & 9.1065 & 10.2299 & 1.123\\
3 & 16 & 721 & 44 & 4.8882 & 5.3891 & 1.102\\
\hline
\end{tabular}
\end{table}

For a separate test of Corollary~\ref{cor:averaged}, take $k=2$ and
$m=2$ on fitted triangles with the affine jump $A_{\rm aff}$. Replace
the tensor by its exact cell mean and retain $f=A_{\rm aff}:D^2u$. The
cell Hessian errors are 5.199, 2.616, 1.310 for $N=8,16,32$, consistent with
first-order approximation. Appendix~\ref{app:assembly} reports the
constant-cell comparison for the same averaged coefficient.

\subsection{A strong solution with a boundary singularity}\label{sec:roughexp}
On the unit square take $A=I$, $k=2$, $m=2$, and
\[
 u(x,y)=(x^{13/8}-x)y(1-y),\qquad f=\Delta u .
\]
Its second $x$-derivative contains $x^{-3/8}$, so
$u\in H^{2+t}$ for $0\le t<1/8$ and $u\notin H^{2+1/8}$.
Corollary~\ref{cor:limited} gives $R_h=O(h^q)$ for each $0<q<1/8$.
For this load on uniform triangles, the quartic projection error gives
the endpoint order $R_h\asymp h^{1/8}$, as shown in Appendix~\ref{app:singular}. The finest-grid rate in Table~\ref{tab:rough}
is $0.125$.

The best quadratic Hessian approximation error is
$\mathcal A_{2,h}(u)\asymp h^{1/8}$ on these meshes. Hence
Theorem~\ref{thm:cellconstant} gives $E_h=O(h^{33/8})$. The observed
energy rates are $4.850$, $4.574$, and $4.286$. Two independent
quadratures resolve the singular boundary column (Appendix~\ref{app:singular}).
\begin{table}[!htbp]
\centering
\caption{Boundary power singularity on uniform triangles with $k=2$ and $m=2$.
The last row gives rates on the finest two meshes.}
\label{tab:rough}
\footnotesize
\begin{tabular}{@{}r rrrr@{}}\hline
$N$ & $R_h$ & $E_h$ & $U_h$ & $U_{2,h}$\\ \hline
4 & $1.237\!\times\!10^{-1}$ & $8.599\!\times\!10^{-4}$ & $1.169\!\times\!10^{-4}$ & $2.317\!\times\!10^{-1}$\\
8 & $1.134\!\times\!10^{-1}$ & $2.981\!\times\!10^{-5}$ & $1.617\!\times\!10^{-5}$ & $1.853\!\times\!10^{-1}$\\
16 & $1.040\!\times\!10^{-1}$ & $1.252\!\times\!10^{-6}$ & $2.596\!\times\!10^{-6}$ & $1.608\!\times\!10^{-1}$\\
32 & $9.534\!\times\!10^{-2}$ & $6.417\!\times\!10^{-8}$ & $5.082\!\times\!10^{-7}$ & $1.447\!\times\!10^{-1}$\\
$p_{16\to32}$ & 0.125 & 4.286 & 2.353 & 0.153\\
\hline\end{tabular}
\end{table}

\subsection{Cell accuracy and sparse factor storage}\label{sec:factorwork}
We compare five quadratic discretizations of the smooth sine problem
on triangulated $N_x\times N_y$ rectangular grids. Two use the enriched
space of Section~\ref{sec:method}, with $m=-2$ or $m=2$. The third uses
the smaller natural-weight element of Remark~\ref{rem:cheap} with
quadratic value traces, linear gradient traces and a constant weak
Hessian. The fourth is the full primal-dual weak Galerkin method
(PD-WG) of Wang and Wang~\cite{pdwg} with independent cell and face
values, quadratic value traces, linear gradient traces, a $P_1$ weak
Hessian and $P_1$ multipliers. For PD-WG the natural trace penalty is
minimized subject to three equation moments per triangle. With the
fitted affine tensor we contract its $P_1$ Hessian with $A(x)$ before
testing against the three multipliers. The fifth method is the scalar
DG least-squares functional following Theorem~\ref{thm:natural}. It
uses discontinuous quadratic cells, their classical Hessians, and the
face penalties $d_h^2$ of Lemma~\ref{lem:dmt}.

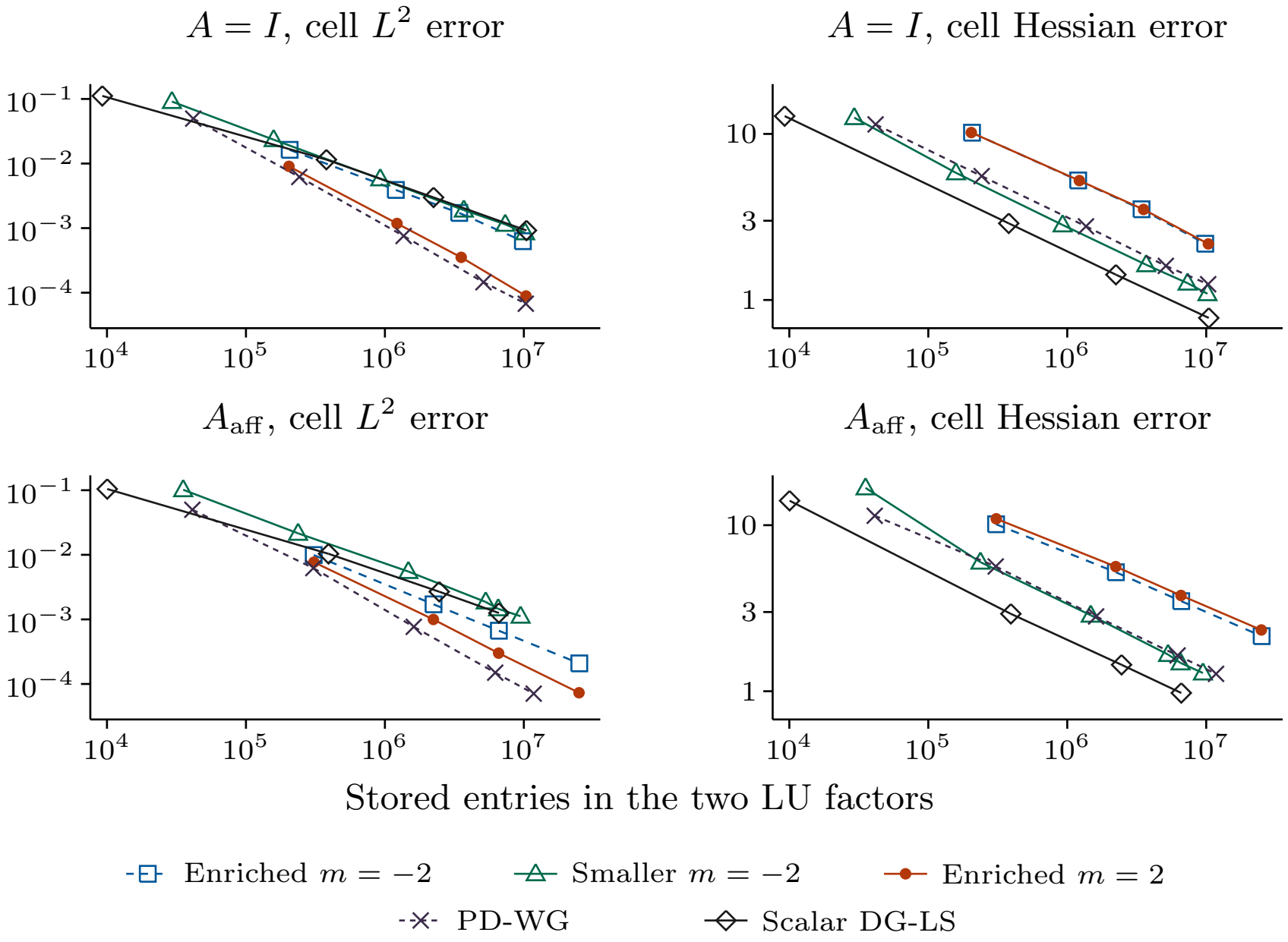
\begin{figure}[!htbp]\centering
\setlength{\unitlength}{0.89pt}
\begin{picture}(377,265)(0,-15)%
\linethickness{0.5pt}%
\put(103.00,236.00){\makebox(0,0)[b]{\small $A=I$, cell $L^2$ error}}%
\Line(32.00,157.00)(174.00,157.00)%
\Line(32.00,157.00)(32.00,225.00)%
\Line(36.64,157.00)(36.64,154.40)%
\put(36.64,153.00){\makebox(0,0)[t]{\scriptsize $10^{4}$}}%
\Line(75.34,157.00)(75.34,154.40)%
\put(75.34,153.00){\makebox(0,0)[t]{\scriptsize $10^{5}$}}%
\Line(114.03,157.00)(114.03,154.40)%
\put(114.03,153.00){\makebox(0,0)[t]{\scriptsize $10^{6}$}}%
\Line(152.72,157.00)(152.72,154.40)%
\put(152.72,153.00){\makebox(0,0)[t]{\scriptsize $10^{7}$}}%
\Line(32.00,166.89)(29.40,166.89)%
\put(27.70,166.89){\makebox(0,0)[r]{\scriptsize $10^{-4}$}}%
\Line(32.00,184.88)(29.40,184.88)%
\put(27.70,184.88){\makebox(0,0)[r]{\scriptsize $10^{-3}$}}%
\Line(32.00,202.87)(29.40,202.87)%
\put(27.70,202.87){\makebox(0,0)[r]{\scriptsize $10^{-2}$}}%
\Line(32.00,220.86)(29.40,220.86)%
\put(27.70,220.86){\makebox(0,0)[r]{\scriptsize $10^{-1}$}}%
{\color[rgb]{0.00,0.34,0.60}%
\Line(87.51,206.68)(89.70,205.85)%
\Line(91.73,205.09)(93.93,204.26)%
\Line(95.95,203.49)(98.15,202.66)%
\Line(100.18,201.89)(102.38,201.06)%
\Line(104.40,200.30)(106.60,199.47)%
\Line(108.63,198.70)(110.82,197.87)%
\Line(112.85,197.10)(115.05,196.27)%
\Line(117.07,195.51)(119.37,194.68)%
\Line(121.49,193.91)(123.78,193.08)%
\Line(125.90,192.31)(128.19,191.48)%
\Line(130.31,190.71)(132.61,189.88)%
\Line(134.72,189.11)(137.03,188.09)%
\Line(139.16,187.15)(141.46,186.12)%
\Line(143.59,185.18)(145.89,184.15)%
\Line(148.02,183.21)(150.33,182.18)%
\polyline(85.31,204.48)(89.71,204.48)(89.71,208.88)(85.31,208.88)(85.31,204.48)%
\polyline(114.87,193.31)(119.27,193.31)(119.27,197.71)(114.87,197.71)(114.87,193.31)%
\polyline(132.52,186.91)(136.92,186.91)(136.92,191.31)(132.52,191.31)(132.52,186.91)%
\polyline(150.25,179.04)(154.65,179.04)(154.65,183.44)(150.25,183.44)(150.25,179.04)%
}%
{\color[rgb]{0.00,0.42,0.30}%
\Line(54.72,220.14)(83.04,209.52)%
\Line(83.04,209.52)(112.73,198.60)%
\Line(112.73,198.60)(136.01,189.90)%
\Line(136.01,189.90)(147.53,185.93)%
\Line(147.53,185.93)(153.07,183.57)%
\polyline(54.72,222.84)(52.22,218.34)(57.22,218.34)(54.72,222.84)%
\polyline(83.04,212.22)(80.54,207.72)(85.54,207.72)(83.04,212.22)%
\polyline(112.73,201.30)(110.23,196.80)(115.23,196.80)(112.73,201.30)%
\polyline(136.01,192.60)(133.51,188.10)(138.51,188.10)(136.01,192.60)%
\polyline(147.53,188.63)(145.03,184.13)(150.03,184.13)(147.53,188.63)%
\polyline(153.07,186.27)(150.57,181.77)(155.57,181.77)(153.07,186.27)%
}%
{\color[rgb]{0.70,0.22,0.04}%
\Line(87.31,202.09)(117.40,186.17)%
\Line(117.40,186.17)(135.28,176.73)%
\Line(135.28,176.73)(153.32,165.97)%
\put(87.31,202.09){\circle*{3.2}}%
\put(117.40,186.17){\circle*{3.2}}%
\put(135.28,176.73){\circle*{3.2}}%
\put(153.32,165.97){\circle*{3.2}}%
}%
{\color[rgb]{0.23,0.17,0.29}%
\Line(60.66,215.38)(62.06,214.62)%
\Line(63.35,213.91)(64.74,213.14)%
\Line(66.03,212.43)(67.43,211.66)%
\Line(68.72,210.95)(70.11,210.18)%
\Line(71.40,209.47)(72.80,208.71)%
\Line(74.09,208.00)(75.48,207.23)%
\Line(76.77,206.52)(78.17,205.75)%
\Line(79.46,205.04)(80.85,204.27)%
\Line(82.14,203.57)(83.54,202.80)%
\Line(84.83,202.09)(86.22,201.32)%
\Line(87.51,200.61)(88.91,199.84)%
\Line(90.20,199.13)(91.57,198.36)%
\Line(92.84,197.64)(94.21,196.86)%
\Line(95.48,196.14)(96.85,195.37)%
\Line(98.12,194.65)(99.49,193.87)%
\Line(100.76,193.15)(102.13,192.38)%
\Line(103.40,191.66)(104.77,190.88)%
\Line(106.04,190.16)(107.41,189.39)%
\Line(108.68,188.67)(110.05,187.89)%
\Line(111.32,187.17)(112.70,186.40)%
\Line(113.96,185.68)(115.34,184.90)%
\Line(116.60,184.18)(117.98,183.41)%
\Line(119.24,182.69)(120.69,181.85)%
\Line(122.02,181.08)(123.47,180.24)%
\Line(124.80,179.47)(126.25,178.63)%
\Line(127.58,177.86)(129.03,177.02)%
\Line(130.36,176.25)(131.81,175.41)%
\Line(133.14,174.64)(134.59,173.80)%
\Line(135.92,173.02)(137.37,172.19)%
\Line(138.70,171.41)(140.15,170.58)%
\Line(141.48,169.80)(142.71,169.18)%
\Line(143.84,168.61)(145.06,167.98)%
\Line(146.19,167.41)(147.42,166.79)%
\Line(148.55,166.21)(149.77,165.59)%
\Line(150.90,165.01)(152.13,164.39)%
\Line(58.46,213.18)(62.86,217.58)%
\Line(58.46,217.58)(62.86,213.18)%
\Line(88.00,196.93)(92.40,201.33)%
\Line(88.00,201.33)(92.40,196.93)%
\Line(117.04,180.49)(121.44,184.89)%
\Line(117.04,184.89)(121.44,180.49)%
\Line(139.28,167.60)(143.68,172.00)%
\Line(139.28,172.00)(143.68,167.60)%
\Line(151.06,161.62)(155.46,166.02)%
\Line(151.06,166.02)(155.46,161.62)%
}%
{\color[rgb]{0.10,0.10,0.10}%
\Line(35.34,221.71)(97.74,203.96)%
\Line(97.74,203.96)(127.58,193.43)%
\Line(127.58,193.43)(153.44,184.23)%
\polyline(35.34,224.41)(38.04,221.71)(35.34,219.01)(32.64,221.71)(35.34,224.41)%
\polyline(97.74,206.66)(100.44,203.96)(97.74,201.26)(95.04,203.96)(97.74,206.66)%
\polyline(127.58,196.13)(130.28,193.43)(127.58,190.73)(124.88,193.43)(127.58,196.13)%
\polyline(153.44,186.93)(156.14,184.23)(153.44,181.53)(150.74,184.23)(153.44,186.93)%
}%
\put(293.00,236.00){\makebox(0,0)[b]{\small $A=I$, cell Hessian error}}%
\Line(222.00,157.00)(364.00,157.00)%
\Line(222.00,157.00)(222.00,225.00)%
\Line(226.64,157.00)(226.64,154.40)%
\put(226.64,153.00){\makebox(0,0)[t]{\scriptsize $10^{4}$}}%
\Line(265.34,157.00)(265.34,154.40)%
\put(265.34,153.00){\makebox(0,0)[t]{\scriptsize $10^{5}$}}%
\Line(304.03,157.00)(304.03,154.40)%
\put(304.03,153.00){\makebox(0,0)[t]{\scriptsize $10^{6}$}}%
\Line(342.72,157.00)(342.72,154.40)%
\put(342.72,153.00){\makebox(0,0)[t]{\scriptsize $10^{7}$}}%
\Line(222.00,164.86)(219.40,164.86)%
\put(217.70,164.86){\makebox(0,0)[r]{\scriptsize 1}}%
\Line(222.00,186.93)(219.40,186.93)%
\put(217.70,186.93){\makebox(0,0)[r]{\scriptsize 3}}%
\Line(222.00,211.12)(219.40,211.12)%
\put(217.70,211.12){\makebox(0,0)[r]{\scriptsize 10}}%
{\color[rgb]{0.00,0.34,0.60}%
\Line(277.51,211.46)(279.70,210.48)%
\Line(281.73,209.56)(283.93,208.57)%
\Line(285.95,207.66)(288.15,206.67)%
\Line(290.18,205.76)(292.38,204.77)%
\Line(294.40,203.86)(296.60,202.87)%
\Line(298.63,201.96)(300.82,200.97)%
\Line(302.85,200.06)(305.05,199.07)%
\Line(307.07,198.16)(309.37,197.12)%
\Line(311.49,196.15)(313.78,195.11)%
\Line(315.90,194.15)(318.19,193.10)%
\Line(320.31,192.14)(322.61,191.10)%
\Line(324.72,190.13)(326.57,189.13)%
\Line(328.27,188.21)(330.11,187.21)%
\Line(331.82,186.29)(333.66,185.29)%
\Line(335.36,184.37)(337.21,183.37)%
\Line(338.91,182.45)(340.75,181.45)%
\polyline(275.31,209.26)(279.71,209.26)(279.71,213.66)(275.31,213.66)(275.31,209.26)%
\polyline(304.87,195.96)(309.27,195.96)(309.27,200.36)(304.87,200.36)(304.87,195.96)%
\polyline(322.52,187.93)(326.92,187.93)(326.92,192.33)(322.52,192.33)(322.52,187.93)%
\polyline(340.25,178.33)(344.65,178.33)(344.65,182.73)(340.25,182.73)(340.25,178.33)%
}%
{\color[rgb]{0.00,0.42,0.30}%
\Line(244.72,215.65)(273.04,200.28)%
\Line(273.04,200.28)(302.73,185.77)%
\Line(302.73,185.77)(326.01,174.67)%
\Line(326.01,174.67)(337.53,169.55)%
\Line(337.53,169.55)(343.07,166.60)%
\polyline(244.72,218.35)(242.22,213.85)(247.22,213.85)(244.72,218.35)%
\polyline(273.04,202.98)(270.54,198.48)(275.54,198.48)(273.04,202.98)%
\polyline(302.73,188.47)(300.23,183.97)(305.23,183.97)(302.73,188.47)%
\polyline(326.01,177.37)(323.51,172.87)(328.51,172.87)(326.01,177.37)%
\polyline(337.53,172.25)(335.03,167.75)(340.03,167.75)(337.53,172.25)%
\polyline(343.07,169.30)(340.57,164.80)(345.57,164.80)(343.07,169.30)%
}%
{\color[rgb]{0.70,0.22,0.04}%
\Line(277.31,211.50)(307.40,198.12)%
\Line(307.40,198.12)(325.28,190.08)%
\Line(325.28,190.08)(343.32,180.48)%
\put(277.31,211.50){\circle*{3.2}}%
\put(307.40,198.12){\circle*{3.2}}%
\put(325.28,190.08){\circle*{3.2}}%
\put(343.32,180.48){\circle*{3.2}}%
}%
{\color[rgb]{0.23,0.17,0.29}%
\Line(250.66,213.77)(252.20,213.02)%
\Line(253.62,212.33)(255.15,211.58)%
\Line(256.57,210.89)(258.11,210.14)%
\Line(259.52,209.45)(261.06,208.70)%
\Line(262.48,208.01)(264.01,207.26)%
\Line(265.43,206.57)(266.97,205.82)%
\Line(268.38,205.13)(269.92,204.38)%
\Line(271.34,203.69)(272.87,202.94)%
\Line(274.29,202.25)(275.83,201.50)%
\Line(277.24,200.81)(278.78,200.06)%
\Line(280.20,199.37)(281.71,198.64)%
\Line(283.10,197.97)(284.61,197.24)%
\Line(286.01,196.57)(287.52,195.84)%
\Line(288.91,195.17)(290.42,194.44)%
\Line(291.82,193.77)(293.33,193.04)%
\Line(294.72,192.37)(296.23,191.64)%
\Line(297.63,190.97)(299.14,190.24)%
\Line(300.53,189.57)(302.04,188.84)%
\Line(303.43,188.17)(304.95,187.44)%
\Line(306.34,186.77)(307.85,186.05)%
\Line(309.24,185.37)(310.69,184.66)%
\Line(312.02,184.00)(313.47,183.28)%
\Line(314.80,182.62)(316.25,181.90)%
\Line(317.58,181.24)(319.03,180.53)%
\Line(320.36,179.87)(321.81,179.15)%
\Line(323.14,178.49)(324.59,177.77)%
\Line(325.92,177.11)(327.37,176.40)%
\Line(328.70,175.74)(330.15,175.02)%
\Line(331.48,174.36)(333.01,173.69)%
\Line(334.43,173.08)(335.96,172.42)%
\Line(337.37,171.80)(338.90,171.14)%
\Line(340.31,170.53)(341.84,169.86)%
\Line(248.46,211.57)(252.86,215.97)%
\Line(248.46,215.97)(252.86,211.57)%
\Line(278.00,197.17)(282.40,201.57)%
\Line(278.00,201.57)(282.40,197.17)%
\Line(307.04,183.17)(311.44,187.57)%
\Line(307.04,187.57)(311.44,183.17)%
\Line(329.28,172.16)(333.68,176.56)%
\Line(329.28,176.56)(333.68,172.16)%
\Line(341.06,167.05)(345.46,171.45)%
\Line(341.06,171.45)(345.46,167.05)%
}%
{\color[rgb]{0.10,0.10,0.10}%
\Line(225.34,216.09)(287.74,186.21)%
\Line(287.74,186.21)(317.58,171.91)%
\Line(317.58,171.91)(343.44,159.86)%
\polyline(225.34,218.79)(228.04,216.09)(225.34,213.39)(222.64,216.09)(225.34,218.79)%
\polyline(287.74,188.91)(290.44,186.21)(287.74,183.51)(285.04,186.21)(287.74,188.91)%
\polyline(317.58,174.61)(320.28,171.91)(317.58,169.21)(314.88,171.91)(317.58,174.61)%
\polyline(343.44,162.56)(346.14,159.86)(343.44,157.16)(340.74,159.86)(343.44,162.56)%
}%
\put(103.00,127.00){\makebox(0,0)[b]{\small $A_{\rm aff}$, cell $L^2$ error}}%
\Line(32.00,48.00)(174.00,48.00)%
\Line(32.00,48.00)(32.00,116.00)%
\Line(36.64,48.00)(36.64,45.40)%
\put(36.64,44.00){\makebox(0,0)[t]{\scriptsize $10^{4}$}}%
\Line(75.34,48.00)(75.34,45.40)%
\put(75.34,44.00){\makebox(0,0)[t]{\scriptsize $10^{5}$}}%
\Line(114.03,48.00)(114.03,45.40)%
\put(114.03,44.00){\makebox(0,0)[t]{\scriptsize $10^{6}$}}%
\Line(152.72,48.00)(152.72,45.40)%
\put(152.72,44.00){\makebox(0,0)[t]{\scriptsize $10^{7}$}}%
\Line(32.00,57.89)(29.40,57.89)%
\put(27.70,57.89){\makebox(0,0)[r]{\scriptsize $10^{-4}$}}%
\Line(32.00,75.88)(29.40,75.88)%
\put(27.70,75.88){\makebox(0,0)[r]{\scriptsize $10^{-3}$}}%
\Line(32.00,93.87)(29.40,93.87)%
\put(27.70,93.87){\makebox(0,0)[r]{\scriptsize $10^{-2}$}}%
\Line(32.00,111.86)(29.40,111.86)%
\put(27.70,111.86){\makebox(0,0)[r]{\scriptsize $10^{-1}$}}%
{\color[rgb]{0.00,0.34,0.60}%
\Line(94.21,93.80)(96.37,92.91)%
\Line(98.38,92.08)(100.55,91.19)%
\Line(102.55,90.37)(104.72,89.48)%
\Line(106.72,88.65)(108.89,87.76)%
\Line(110.89,86.94)(113.06,86.04)%
\Line(115.06,85.22)(117.23,84.33)%
\Line(119.23,83.51)(121.40,82.61)%
\Line(123.40,81.79)(125.57,80.90)%
\Line(127.57,80.07)(129.94,79.12)%
\Line(132.12,78.24)(134.48,77.28)%
\Line(136.67,76.40)(139.03,75.44)%
\Line(141.21,74.56)(143.58,73.60)%
\Line(145.76,72.72)(148.09,71.77)%
\Line(150.24,70.90)(152.57,69.95)%
\Line(154.72,69.08)(157.05,68.13)%
\Line(159.20,67.26)(161.53,66.31)%
\Line(163.68,65.44)(166.01,64.49)%
\polyline(92.01,91.60)(96.41,91.60)(96.41,96.00)(92.01,96.00)(92.01,91.60)%
\polyline(125.37,77.87)(129.77,77.87)(129.77,82.27)(125.37,82.27)(125.37,77.87)%
\polyline(143.56,70.52)(147.96,70.52)(147.96,74.92)(143.56,74.92)(143.56,70.52)%
\polyline(165.96,61.42)(170.36,61.42)(170.36,65.82)(165.96,65.82)(165.96,61.42)%
}%
{\color[rgb]{0.00,0.42,0.30}%
\Line(57.86,111.99)(89.85,99.85)%
\Line(89.85,99.85)(120.56,89.21)%
\Line(120.56,89.21)(142.10,80.73)%
\Line(142.10,80.73)(145.58,78.82)%
\Line(145.58,78.82)(151.81,76.76)%
\polyline(57.86,114.69)(55.36,110.19)(60.36,110.19)(57.86,114.69)%
\polyline(89.85,102.55)(87.35,98.05)(92.35,98.05)(89.85,102.55)%
\polyline(120.56,91.91)(118.06,87.41)(123.06,87.41)(120.56,91.91)%
\polyline(142.10,83.43)(139.60,78.93)(144.60,78.93)(142.10,83.43)%
\polyline(145.58,81.52)(143.08,77.02)(148.08,77.02)(145.58,81.52)%
\polyline(151.81,79.46)(149.31,74.96)(154.31,74.96)(151.81,79.46)%
}%
{\color[rgb]{0.70,0.22,0.04}%
\Line(94.26,91.81)(127.53,75.86)%
\Line(127.53,75.86)(145.70,66.47)%
\Line(145.70,66.47)(168.08,55.44)%
\put(94.26,91.81){\circle*{3.2}}%
\put(127.53,75.86){\circle*{3.2}}%
\put(145.70,66.47){\circle*{3.2}}%
\put(168.08,55.44){\circle*{3.2}}%
}%
{\color[rgb]{0.23,0.17,0.29}%
\Line(60.42,106.42)(61.88,105.72)%
\Line(63.22,105.07)(64.68,104.36)%
\Line(66.03,103.71)(67.49,103.01)%
\Line(68.84,102.36)(70.30,101.66)%
\Line(71.65,101.01)(73.11,100.30)%
\Line(74.45,99.65)(75.91,98.95)%
\Line(77.26,98.30)(78.72,97.59)%
\Line(80.07,96.94)(81.53,96.24)%
\Line(82.88,95.59)(84.34,94.89)%
\Line(85.68,94.24)(87.14,93.53)%
\Line(88.49,92.88)(89.95,92.18)%
\Line(91.30,91.53)(92.76,90.82)%
\Line(94.11,90.17)(95.56,89.32)%
\Line(96.90,88.54)(98.36,87.69)%
\Line(99.70,86.90)(101.15,86.05)%
\Line(102.49,85.26)(103.95,84.41)%
\Line(105.29,83.63)(106.74,82.78)%
\Line(108.09,81.99)(109.54,81.14)%
\Line(110.88,80.36)(112.34,79.51)%
\Line(113.68,78.72)(115.13,77.87)%
\Line(116.47,77.08)(117.93,76.23)%
\Line(119.27,75.45)(120.72,74.60)%
\Line(122.07,73.81)(123.54,72.98)%
\Line(124.90,72.21)(126.38,71.38)%
\Line(127.74,70.62)(129.21,69.79)%
\Line(130.57,69.02)(132.05,68.19)%
\Line(133.41,67.42)(134.88,66.59)%
\Line(136.25,65.82)(137.72,64.99)%
\Line(139.08,64.23)(140.56,63.40)%
\Line(141.92,62.63)(143.39,61.80)%
\Line(144.75,61.03)(146.15,60.27)%
\Line(147.43,59.57)(148.82,58.81)%
\Line(150.11,58.11)(151.50,57.35)%
\Line(152.79,56.65)(154.18,55.89)%
\Line(58.22,104.22)(62.62,108.62)%
\Line(58.22,108.62)(62.62,104.22)%
\Line(91.91,87.97)(96.31,92.37)%
\Line(91.91,92.37)(96.31,87.97)%
\Line(119.87,71.61)(124.27,76.01)%
\Line(119.87,76.01)(124.27,71.61)%
\Line(142.55,58.83)(146.95,63.23)%
\Line(142.55,63.23)(146.95,58.83)%
\Line(153.26,52.99)(157.66,57.39)%
\Line(153.26,57.39)(157.66,52.99)%
}%
{\color[rgb]{0.10,0.10,0.10}%
\Line(36.71,112.20)(98.33,94.15)%
\Line(98.33,94.15)(129.15,83.59)%
\Line(129.15,83.59)(145.78,77.65)%
\polyline(36.71,114.90)(39.41,112.20)(36.71,109.50)(34.01,112.20)(36.71,114.90)%
\polyline(98.33,96.85)(101.03,94.15)(98.33,91.45)(95.63,94.15)(98.33,96.85)%
\polyline(129.15,86.29)(131.85,83.59)(129.15,80.89)(126.45,83.59)(129.15,86.29)%
\polyline(145.78,80.35)(148.48,77.65)(145.78,74.95)(143.08,77.65)(145.78,80.35)%
}%
\put(293.00,127.00){\makebox(0,0)[b]{\small $A_{\rm aff}$, cell Hessian error}}%
\Line(222.00,48.00)(364.00,48.00)%
\Line(222.00,48.00)(222.00,116.00)%
\Line(226.64,48.00)(226.64,45.40)%
\put(226.64,44.00){\makebox(0,0)[t]{\scriptsize $10^{4}$}}%
\Line(265.34,48.00)(265.34,45.40)%
\put(265.34,44.00){\makebox(0,0)[t]{\scriptsize $10^{5}$}}%
\Line(304.03,48.00)(304.03,45.40)%
\put(304.03,44.00){\makebox(0,0)[t]{\scriptsize $10^{6}$}}%
\Line(342.72,48.00)(342.72,45.40)%
\put(342.72,44.00){\makebox(0,0)[t]{\scriptsize $10^{7}$}}%
\Line(222.00,55.86)(219.40,55.86)%
\put(217.70,55.86){\makebox(0,0)[r]{\scriptsize 1}}%
\Line(222.00,77.93)(219.40,77.93)%
\put(217.70,77.93){\makebox(0,0)[r]{\scriptsize 3}}%
\Line(222.00,102.12)(219.40,102.12)%
\put(217.70,102.12){\makebox(0,0)[r]{\scriptsize 10}}%
{\color[rgb]{0.00,0.34,0.60}%
\Line(284.21,102.38)(286.37,101.51)%
\Line(288.38,100.70)(290.55,99.84)%
\Line(292.55,99.03)(294.72,98.17)%
\Line(296.72,97.36)(298.89,96.50)%
\Line(300.89,95.69)(303.06,94.82)%
\Line(305.06,94.02)(307.23,93.15)%
\Line(309.23,92.35)(311.40,91.48)%
\Line(313.40,90.68)(315.57,89.81)%
\Line(317.57,89.01)(319.94,87.96)%
\Line(322.12,87.00)(324.48,85.95)%
\Line(326.67,84.99)(329.03,83.94)%
\Line(331.21,82.97)(333.58,81.93)%
\Line(335.76,80.96)(338.09,79.95)%
\Line(340.24,79.01)(342.57,78.00)%
\Line(344.72,77.06)(347.05,76.05)%
\Line(349.20,75.11)(351.53,74.10)%
\Line(353.68,73.16)(356.01,72.15)%
\polyline(282.01,100.18)(286.41,100.18)(286.41,104.58)(282.01,104.58)(282.01,100.18)%
\polyline(315.37,86.81)(319.77,86.81)(319.77,91.21)(315.37,91.21)(315.37,86.81)%
\polyline(333.56,78.76)(337.96,78.76)(337.96,83.16)(333.56,83.16)(333.56,78.76)%
\polyline(355.96,69.01)(360.36,69.01)(360.36,73.41)(355.96,73.41)(355.96,69.01)%
}%
{\color[rgb]{0.00,0.42,0.30}%
\Line(247.86,112.51)(279.85,91.82)%
\Line(279.85,91.82)(310.56,77.04)%
\Line(310.56,77.04)(332.10,66.09)%
\Line(332.10,66.09)(335.58,63.75)%
\Line(335.58,63.75)(341.81,60.94)%
\polyline(247.86,115.21)(245.36,110.71)(250.36,110.71)(247.86,115.21)%
\polyline(279.85,94.52)(277.35,90.02)(282.35,90.02)(279.85,94.52)%
\polyline(310.56,79.74)(308.06,75.24)(313.06,75.24)(310.56,79.74)%
\polyline(332.10,68.79)(329.60,64.29)(334.60,64.29)(332.10,68.79)%
\polyline(335.58,66.45)(333.08,61.95)(338.08,61.95)(335.58,66.45)%
\polyline(341.81,63.64)(339.31,59.14)(344.31,59.14)(341.81,63.64)%
}%
{\color[rgb]{0.70,0.22,0.04}%
\Line(284.26,103.90)(317.53,90.58)%
\Line(317.53,90.58)(335.70,82.54)%
\Line(335.70,82.54)(358.08,72.93)%
\put(284.26,103.90){\circle*{3.2}}%
\put(317.53,90.58){\circle*{3.2}}%
\put(335.70,82.54){\circle*{3.2}}%
\put(358.08,72.93){\circle*{3.2}}%
}%
{\color[rgb]{0.23,0.17,0.29}%
\Line(250.42,104.74)(251.88,104.13)%
\Line(253.22,103.56)(254.68,102.95)%
\Line(256.03,102.39)(257.49,101.77)%
\Line(258.84,101.21)(260.30,100.60)%
\Line(261.65,100.03)(263.11,99.42)%
\Line(264.45,98.86)(265.91,98.24)%
\Line(267.26,97.68)(268.72,97.07)%
\Line(270.07,96.50)(271.53,95.89)%
\Line(272.88,95.33)(274.34,94.71)%
\Line(275.68,94.15)(277.14,93.54)%
\Line(278.49,92.97)(279.95,92.36)%
\Line(281.30,91.80)(282.76,91.18)%
\Line(284.11,90.62)(285.56,89.90)%
\Line(286.90,89.23)(288.36,88.50)%
\Line(289.70,87.84)(291.15,87.11)%
\Line(292.49,86.45)(293.95,85.72)%
\Line(295.29,85.05)(296.74,84.33)%
\Line(298.09,83.66)(299.54,82.94)%
\Line(300.88,82.27)(302.34,81.55)%
\Line(303.68,80.88)(305.13,80.16)%
\Line(306.47,79.49)(307.93,78.76)%
\Line(309.27,78.10)(310.72,77.37)%
\Line(312.07,76.70)(313.54,76.00)%
\Line(314.90,75.35)(316.38,74.64)%
\Line(317.74,73.99)(319.21,73.28)%
\Line(320.57,72.63)(322.05,71.92)%
\Line(323.41,71.27)(324.88,70.56)%
\Line(326.25,69.91)(327.72,69.20)%
\Line(329.08,68.55)(330.56,67.85)%
\Line(331.92,67.19)(333.39,66.49)%
\Line(334.75,65.83)(336.15,65.17)%
\Line(337.43,64.55)(338.82,63.88)%
\Line(340.11,63.27)(341.50,62.60)%
\Line(342.79,61.98)(344.18,61.31)%
\Line(248.22,102.54)(252.62,106.94)%
\Line(248.22,106.94)(252.62,102.54)%
\Line(281.91,88.42)(286.31,92.82)%
\Line(281.91,92.82)(286.31,88.42)%
\Line(309.87,74.50)(314.27,78.90)%
\Line(309.87,78.90)(314.27,74.50)%
\Line(332.55,63.63)(336.95,68.03)%
\Line(332.55,68.03)(336.95,63.63)%
\Line(343.26,58.50)(347.66,62.90)%
\Line(343.26,62.90)(347.66,58.50)%
}%
{\color[rgb]{0.10,0.10,0.10}%
\Line(226.71,108.94)(288.33,77.42)%
\Line(288.33,77.42)(319.15,63.23)%
\Line(319.15,63.23)(335.78,55.38)%
\polyline(226.71,111.64)(229.41,108.94)(226.71,106.24)(224.01,108.94)(226.71,111.64)%
\polyline(288.33,80.12)(291.03,77.42)(288.33,74.72)(285.63,77.42)(288.33,80.12)%
\polyline(319.15,65.93)(321.85,63.23)(319.15,60.53)(316.45,63.23)(319.15,65.93)%
\polyline(335.78,58.08)(338.48,55.38)(335.78,52.68)(333.08,55.38)(335.78,58.08)%
}%
\put(185.00,23.00){\makebox(0,0)[b]{\small Stored entries in the two LU factors}}%
{\color[rgb]{0.00,0.34,0.60}%
\Line(42.00,5.00)(44.08,5.00)%
\Line(46.00,5.00)(48.08,5.00)%
\Line(50.00,5.00)(52.08,5.00)%
\polyline(45.80,2.80)(50.20,2.80)(50.20,7.20)(45.80,7.20)(45.80,2.80)%
}%
\put(58.00,5.00){\makebox(0,0)[l]{\scriptsize Enriched $m=-2$}}%
{\color[rgb]{0.00,0.42,0.30}%
\Line(150.00,5.00)(162.00,5.00)%
\polyline(156.00,7.70)(153.50,3.20)(158.50,3.20)(156.00,7.70)%
}%
\put(166.00,5.00){\makebox(0,0)[l]{\scriptsize Smaller $m=-2$}}%
{\color[rgb]{0.70,0.22,0.04}%
\Line(253.00,5.00)(265.00,5.00)%
\put(259.00,5.00){\circle*{3.2}}%
}%
\put(269.00,5.00){\makebox(0,0)[l]{\scriptsize Enriched $m=2$}}%
{\color[rgb]{0.23,0.17,0.29}%
\Line(118.00,-8.00)(119.56,-8.00)%
\Line(121.00,-8.00)(122.56,-8.00)%
\Line(124.00,-8.00)(125.56,-8.00)%
\Line(127.00,-8.00)(128.56,-8.00)%
\Line(121.80,-10.20)(126.20,-5.80)%
\Line(121.80,-5.80)(126.20,-10.20)%
}%
\put(134.00,-8.00){\makebox(0,0)[l]{\scriptsize PD-WG}}%
{\color[rgb]{0.10,0.10,0.10}%
\Line(203.00,-8.00)(215.00,-8.00)%
\polyline(209.00,-5.30)(211.70,-8.00)(209.00,-10.70)(206.30,-8.00)(209.00,-5.30)%
}%
\put(219.00,-8.00){\makebox(0,0)[l]{\scriptsize Scalar DG-LS}}%
\end{picture}
\caption{Quadratic cell and Hessian errors against sparse LU storage for the two enriched weight choices, the smaller natural-weight element of Remark~\ref{rem:cheap}, PD-WG, and scalar DG-LS. Symbols denote individual solves on the refinement sequences and the grids selected for Table~\ref{tab:matchedwork}. Both axes are logarithmic.}
\label{fig:factorwork}\end{figure}

All five methods use the same scaled augmented solver, column ordering
and physical error norms. The DG residual multipliers span constants
for $I$ and affine functions for $A_{\rm aff}$, which suffices to
represent its contracted Hessian on every triangle. Figure~\ref{fig:factorwork}
plots the $L^2$ and Hessian errors against the total number of stored
entries in the two sparse LU factors, counting both diagonals.
For example, with $A=I$, enriched $m=2$ on $16\times21$ and PD-WG
on $26\times28$ both give factored systems of dimension $28\,446$.
The former has $18\,366$ primal coefficients and $10\,080$
residual multipliers. Their factors store 10.36 and 5.12
million entries, respectively, despite the equal system dimensions.

Table~\ref{tab:matchedwork} uses the enriched $m=2$ factors on
$16\times21$ for $A=I$ and on $12\times12$ for $A_{\rm aff}$ as
reference budgets. For each other method we select the measured grid
closest in factor count for that tensor. Every count is within
5.5\% of its reference. Tables~\ref{app:budgetI} and~\ref{app:budgetA} give the grid, factor count
and errors for each of the 71 candidate solves.

\begin{table}[!htbp]
\centering
\caption{Five quadratic methods at comparable sparse-factor storage.
$F$ counts stored LU entries in millions. $R_h$ uses the weak Hessian
for the four WG methods and the classical cell Hessian for scalar DG-LS.
$U_h$ and $U_{2,h}$ measure the same physical cell errors for all methods.}
\label{tab:matchedwork}
\footnotesize\setlength{\tabcolsep}{3pt}
\begin{tabular}{@{}llrrrrr@{}}
\hline
Tensor & Method & Grid & $F$ & $R_h$ & $U_h$ & $U_{2,h}$\\
\hline
$I$ & Enriched $m=-2$ & $16\times21$ & 9.843 & $1.993\!\times\!10^{-1}$ & $6.271\!\times\!10^{-4}$ & 2.181\\
 & Smaller $m=-2$ & $38\times42$ & 10.209 & $9.939\!\times\!10^{-1}$ & $8.457\!\times\!10^{-4}$ & 1.090\\
 & Enriched $m=2$ & $16\times21$ & 10.365 & $2.179\!\times\!10^{-6}$ & $8.885\!\times\!10^{-5}$ & 2.175\\
 & PD-WG & $34\times36$ & 10.324 & $3.004\!\times\!10^{-2}$ & $6.745\!\times\!10^{-5}$ & 1.244\\
 & Scalar DG-LS & $58\times58$ & 10.437 & $7.079\!\times\!10^{-1}$ & $9.201\!\times\!10^{-4}$ & 0.779\\
\hline
$A_{\rm aff}$ & Enriched $m=-2$ & $12\times12$ & 6.608 & $2.651\!\times\!10^{-1}$ & $6.667\!\times\!10^{-4}$ & 3.488\\
 & Smaller $m=-2$ & $28\times32$ & 6.540 & $2.662$ & $1.456\!\times\!10^{-3}$ & 1.481\\
 & Enriched $m=2$ & $12\times12$ & 6.584 & $1.967\!\times\!10^{-6}$ & $2.998\!\times\!10^{-4}$ & 3.773\\
 & PD-WG & $26\times28$ & 6.225 & $1.061\!\times\!10^{-1}$ & $1.494\!\times\!10^{-4}$ & 1.643\\
 & Scalar DG-LS & $48\times47$ & 6.619 & $1.742$ & $1.254\!\times\!10^{-3}$ & 0.976\\
\hline
\end{tabular}
\end{table}

At each storage budget, scalar DG-LS fits a finer grid and gives the
smallest physical Hessian error. The smaller natural-weight element
has the smallest Hessian error among the WG methods. PD-WG has the
smallest cell $L^2$ error, and enriched $m=2$ gives the smallest
equation residual. Its weak Hessian has degree four. The smaller WG
element and scalar DG-LS use constant Hessians, and PD-WG uses degree one.

\subsection{Quadratic cells on tetrahedral meshes}\label{sec:cubequadratic}
On the unit cube take $u(x)=\prod_{i=1}^3 x_i(1-x_i)$, $f=A:D^2u$,
$k=2$ and $m=-2$. The best Hessian on each tetrahedron is the cell
mean of $D^2u$, since every constant symmetric matrix is the Hessian
of a quadratic. Table~\ref{tab:cubequadratic} compares two tests of
Theorem~\ref{thm:natural}.

Panel (a) uses $A=I$ and six tetrahedra per Cartesian cube. In panel (b)
we add $N-1$ nested layers at the origin and use the fitted tensor
\[
 A=\begin{cases}
 \operatorname{diag}(3,1,1), & x_1<x_2,\\
 I+(e_2+e_3)(e_2+e_3)^\top, & x_1>x_2,
 \end{cases}
\]
where $e_j$ is the $j$th coordinate vector. Both matrices have eigenvalues
$1,1,3$, so $|A|_F^2/(\operatorname{tr}A)^2=11/25$ and the
three-dimensional Cord\`es condition holds with $\varepsilon=3/11$.
The graded meshes have $h=\sqrt{3}/N$ and $h/h_{\min}=2^{N-1}$.
The finest mesh contains $2\,166$ tetrahedra and has $h/h_{\min}=64$. Across the six levels the ratio $U_{2,h}/\mathcal A_{2,h}(u)$
ranges from 1.057 to 1.068.
Appendix~\ref{app:tetra}
describes the mesh construction, the independent projection checks
and the higher-order reassembly. It also compares uniform and locally
refined tetrahedra for the corner-singular strong solution
$|x|^{-9/4}\prod_{i=1}^3 x_i(1-x_i)$ with the same anisotropic jump.
At $N=7$, adding the corner layers reduces its Hessian
error from $1.0190$ to $0.7966$.

\begin{table}[!htbp]
\centering
\caption{Quadratic natural-weight element ($m=-2$) on tetrahedra.
The order $p_2$ is measured against the maximum cell diameter.
Here $N$ counts Cartesian subdivisions before local refinement.}
\label{tab:cubequadratic}
\footnotesize\setlength{\tabcolsep}{3.1pt}
\begin{tabular}{@{}rrr rrr rr@{}}
\hline
$N$ & Tetrahedra & $h/h_{\min}$ & $U_h$ & $U_{2,h}$ & $p_2$
& $\mathcal A_{2,h}(u)$ & $U_{2,h}/\mathcal A_{2,h}(u)$\\
\hline
\multicolumn{8}{l}{(a) Uniform mesh, $A=I$}\\
2 & 48 & 1 & $3.865\!\times\!10^{-4}$ & 0.09897 & -- & 0.09415 & 1.051\\
3 & 162 & 1 & $1.482\!\times\!10^{-4}$ & 0.06902 & 0.889 & 0.06607 & 1.045\\
4 & 384 & 1 & $7.653\!\times\!10^{-5}$ & 0.05259 & 0.945 & 0.05044 & 1.043\\
5 & 750 & 1 & $4.673\!\times\!10^{-5}$ & 0.04238 & 0.967 & 0.04068 & 1.042\\
\hline
\multicolumn{8}{l}{(b) Corner-graded mesh, anisotropic jump at $x_1=x_2$}\\
2 & 66 & 2 & $3.866\!\times\!10^{-4}$ & 0.09942 & -- & 0.09309 & 1.068\\
3 & 198 & 4 & $1.475\!\times\!10^{-4}$ & 0.06988 & 0.869 & 0.06577 & 1.063\\
4 & 438 & 8 & $7.349\!\times\!10^{-5}$ & 0.05332 & 0.940 & 0.05029 & 1.060\\
5 & 822 & 16 & $4.329\!\times\!10^{-5}$ & 0.04298 & 0.966 & 0.04060 & 1.059\\
6 & 1386 & 32 & $2.836\!\times\!10^{-5}$ & 0.03597 & 0.978 & 0.03400 & 1.058\\
7 & 2166 & 64 & $1.997\!\times\!10^{-5}$ & 0.03090 & 0.985 & 0.02923 & 1.057\\
\hline
\end{tabular}
\end{table}
\FloatBarrier

\section{Conclusions}

For $k\ge2$, the natural weights $h_T^{-3},h_T^{-1}$ give the broken
$H^2$ best-approximation bound for the enriched and smaller WG elements
on graded meshes (Theorem~\ref{thm:natural} and Remark~\ref{rem:cheap}).
Scalar DG least squares shares this cell estimate, including on the
polytopal meshes of Corollary~\ref{cor:polytopal}. There the WG
discretization uses one polynomial per original cell and shared traces
on its faces. The polygons in our experiments use a triangle fan for
quadrature, with no unknowns on the fan triangles.
Tables~\ref{tab:corner}, \ref{tab:cut} and \ref{tab:cubequadratic} test
corner singularities and fitted and unfitted coefficient jumps.

Scaling both penalties by $h_T^8$ gives the enriched element a residual
of order $k+3$ for smooth solutions. Even for $k=0,1$, where the cell
Hessian vanishes, the face fields recover the $P_{k+2}(T)$ projection
of $D^2u$ in $\Hw(Q_hu)$ (Lemma~\ref{lem:commute}).
For $A=I$ the sharp
$h_{\min}^{-4}$ stability loss concerns the full triplet. The extremal
face mode has zero cell value. On the uniform triangles of
Section~\ref{sec:conditioning}, the primal normal matrix in the stated
basis satisfies $\kappa_2(H)\ge1+N^8/4$. At $N=32$ the computed
Rayleigh quotients give stronger bounds exceeding $2^{53}$ for $k=1,2$.
Rectangular least squares and scaled augmented solves avoid forming $H$.
With $m=2$, cell quasi-optimality holds for cellwise constant tensors
on quasi-uniform meshes. Its optimal dependence on grading remains open.

In Table~\ref{tab:matchedwork} all five methods are within $5.5\%$ of the
reference LU storage for each benchmark. Scalar DG least squares fits a
finer grid and gives the smallest cell Hessian error in both tests.
Among the four WG methods the smaller natural-weight
element gives the smallest Hessian error. PD-WG gives the smallest cell
$L^2$ error of all five methods. The enriched $m=2$ element gives the
smallest equation residual through its degree-four weak Hessian.
A small residual computed with a method's discrete Hessian alone cannot
certify either physical cell error. Whether block preconditioning gives
mesh-independent iteration counts for the augmented WG equations remains open.

\section*{Data availability}
The numerical results supporting the findings of this study are presented
in the article and its appendices. The numerical methods, experimental
configurations, and relevant computational details are documented therein.

\appendix
\numberwithin{table}{section}
\renewcommand{\theHtable}{app.\Alph{section}.\arabic{table}}
\section{Assembly, scaling and solver verification}\label{app:assembly}

\textit{Bases and quadrature.} Edge Legendre polynomials use a coordinate
oriented from the lexicographically smaller endpoint to the larger.
The cell tests in \eqref{2.4} are $L^2$-orthonormal. Triangles use
Duffy-mapped tensor Gauss rules. Polygons use the same rules on a fan
from the vertex mean. Baseline assembly and error evaluation use ten
and fourteen Gauss points, respectively, per coordinate and per edge.

\textit{Scaled variables.} For the linear solve let $\ell=1/N$. We use
cell coordinates $(x-x_T)/\ell$, with $x_T$ the mean of the cell
vertices, and scale the Cartesian gradient unknowns by $\ell$. In these
variables the scaled objective $\ell^2J_h$ is
$\|D\mathbf v-\mathbf b\|_2^2+\tau\mathbf v^\top K\mathbf v+c_{\rm load}$,
where, for the polynomial coefficient pieces used here, $D$ maps the
discrete coefficients to the moments of $\ell^2 L_hv$ on the scaled
cells, $\mathbf b$ holds the corresponding moments of $\ell^2 f$, $K$
is the Gram matrix of the two scaled face discrepancies, and
$c_{\rm load}$ is independent of $\mathbf v$. If $G$ is the reference
face matrix for $m=2$, multiply its rows on $T$ by $(h_T/\ell)^{m-2}$ to
obtain $G_m$. Then $K=G_m^\top G_m$ and $\tau=\ell^{2m+4}$ for all three
choices of $m$.

\textit{Augmented system.} We solve the equivalent sparse system
\[
 B\begin{pmatrix}\mathbf v\\\boldsymbol\lambda\end{pmatrix}
 =\begin{pmatrix}0\\\mathbf b\end{pmatrix},\qquad
 B=\begin{pmatrix}K&D^\top\\D&-\tau I\end{pmatrix}.
\]
We factor the symmetric diagonal scaling $\widetilde B=\Lambda B\Lambda$
by sparse pivoted LU using SuperLU through SciPy's \texttt{splu}, with
the COLAMD column ordering. The primal block of $\Lambda$ has entries
$(\Lambda_v)_{ii}=K_{ii}^{-1/2}$. Each entry of the multiplier block
$\Lambda_\lambda$ is the reciprocal Euclidean row norm of $D\Lambda_v$,
with a value of one for a zero row. Residual refinement uses the same
factors, with residuals accumulated in extended precision.

\textit{Verification for $k=0,1$.} On the four coarsest baseline grids,
pivoted rectangular QR and augmented LU agree to $1.5\times10^{-13}$ in relative
coefficient norm. All sixteen baseline runs satisfy
$J_h(Q_hu)=J_h(u_h)+E_h^2$ to relative defect $6.4\times10^{-10}$. At $N=32$
reassembly with twelve Gauss points and error evaluation with sixteen
change $R_h$, $E_h$ and $U_h$ by less than $2.0\times10^{-8}$ in relative terms.
At $N=64$ the polygon residual ratio changes in its eighth decimal, and
$\|Q_0u-u_0\|_\Omega$ changes by less than $7.3\times10^{-13}$.

For the fitted $A_{\rm aff}$ tests of Table~\ref{tab:numPolygon}(b)
on both meshes at $N=32,64$, twelve-point assembly and eighteen-point
error integration change the projected and total cell errors by less than
$10^{-13}$ in relative terms. All four scaled augmented backward
errors are below $10^{-16}$.

On the polygons, from $N=32$ to $64$ the projection error
$\|u-Q_0u\|_\Omega$ falls from 0.02955 to 0.01471,
while $\|Q_0u-u_0\|_\Omega$ rises from 0.01015 to 0.01084
and accounts for 35.22\% of $U_h^2$ at $N=64$. At this level
$\|u_0\|_\Omega$ is 0.4893 on triangles and 0.4948 on
polygons, compared with $\|u\|_\Omega=1/2$. On the triangles 29.2\%
of the squared projected error lies outside $|x-1/2|<1/8$. For the
cellwise scalar tensor $(1+\chi)I$ the factor cancels in the constrained
equation with this manufactured load. Its finite-penalty errors agree
with the identity-tensor errors to four significant digits. On triangles
at $N=16,32,64$, the projected errors are 0.00962, 0.01031, 0.01382 with $m=0$, and
0.00602, 0.01041, 0.01913 with $m=2$ using the exact means of $A_{\rm aff}$ and the original load.

For the natural weights and $k=0$, $U_h$ on triangles increases from
0.278 to 0.490 between $N=4$ and $32$. The polygon
values are $0.2347, 0.2270, 0.3646, 0.4559$. On triangles $R_h$ increases from
11.19 to 24.20. On polygons it increases from
6.51 to 40.6, with $\|f\|_\Omega\approx45.91$.

\textit{Quadratic cells.} For $k=2$ on the uniform triangles, a
separate pivoted QR solve on the coarsest grid agreed with the
augmented solution to within $6.2\times10^{-15}$ in relative coefficient norm.
Reassembling at $N=32$ with twelve Gauss points per coordinate and
evaluating errors with eighteen points per coordinate changed $R_h$ by
less than $2.1\times10^{-5}$, $E_h$ by less than $9.5\times10^{-9}$, and each of the
three physical errors in Table~\ref{tab:physical} by less than
$7.5\times10^{-13}$ in relative terms.

\textit{Independent coarse-grid assembly.} For $N=4$ we also rebuilt the
triangle and polygon meshes, cell and face bases, weak Hessians,
physical trace penalties and loads in a separate implementation.
Pivoted rectangular QR gave $R_h$, $E_h$, the cell $L^2$ error and the
cell Hessian error for every combination $k=0,1,2$ and $m=-2,0,2$.
Across the 72 comparisons, the largest relative difference from
the reference penalty sweep was below $1.3\times10^{-11}$.

\textit{Natural-weight cost controls.} For the $k=2$ smaller element,
testing the weak Hessian by a constant gives
$(\Hw v)_{ij}=|T|^{-1}\int_{\partial T}v_{g,i}n_j$.
We assembled this face-flux formula directly as a check on the
projected Hessian used in Table~\ref{tab:matchedwork}. Rectangular
Householder QR used pointwise volume rows, fourteen-point integration,
and the natural trace penalty. For both natural-weight elements, both
tensors and $N=4,8$, the largest relative difference from the
augmented solves across the 24 cell $L^2$, gradient and Hessian errors
was below $2.3\times10^{-13}$.

\textit{Scalar DG storage comparison.} The scalar DG-LS rows of
Table~\ref{tab:matchedwork} use the same SuperLU ordering and
diagonal scaling as the WG rows. A three-point Gauss rule integrates
the face Gram matrices exactly. Only value jumps enter on the boundary.
As a check on both face weights, for $p=(x-1/2)_+$ on these fitted
grids the measured $d_h(p)^2$ agrees with
$N_y+N_y^3/4+N_x^3/12$. At $N_x=N_y=4$ we solve the uncompressed
quadrature system independently by pivoted QR, using a higher volume
integration order. The relative coefficient differences for both
tensors are below $10^{-10}$. On each mesh selected for Table~\ref{tab:matchedwork},
we also reassemble at order fourteen and solve the diagonally scaled
primal equations directly. The equation residual and the cell $L^2$,
gradient and Hessian errors agree with the augmented solve to within
$10^{-11}$ in relative terms. Tables~\ref{app:budgetI} and~\ref{app:budgetA} give the grid sizes, LU counts, and errors for all five methods.

\textit{Platform dependence.} The reference runs used Python 3.12,
NumPy 2.3.5 and SciPy 1.17.0. An earlier comparison with Python 3.13,
NumPy 2.5.3 and SciPy 1.18.1 recorded agreement in the original error
tables to the printed precision. One digit in the eighth
decimal of the reference $\rho_h$ changed. The separate checks for Table~\ref{tab:corner}(b),
Table~\ref{tab:cut}(b) and the new natural-weight cost runs are
reported in Appendix~\ref{app:singular}, Appendix~\ref{app:cut} and above, respectively. The
roundoff-level diagnostics in these experiments, such as QR differences
and reassembly changes, changed by up to a factor of about two, and the
original sparse factor counts changed slightly.

\textit{Range and constrained solves.}
The rectangular matrices $D$ for $k=0,1,2$ and $N=4,8$ on identity
triangles and on fitted triangles and polygons with $A_{\rm aff}$ all
have full numerical row rank, with all $P_{k+2}$ output moments for
$I$ and all $P_{k+3}$ moments for $A_{\rm aff}$. For
$A=(1+x_1)I$, the $k=0$, $N=4$ triangle matrix
has rank 192 with 320 rows, exactly as
predicted after Proposition~\ref{prop:range}.
We also solved the system with its multiplier block set to zero,
retaining the same $K$ and $D$. For the three
uniform triangle tests ($k=0$, $N=32$ with both tensors, and $k=2$,
$N=16$ with $I$), the relative coefficient differences between $m=2$
and its constrained limit ranged from $7.812\!\times\!10^{-12}$ to $1.031\!\times\!10^{-7}$.
On fitted polygons ($k=1$, $N=16$), changing $m=2$ to $m=6$ changed
the projected cell error of the constrained solution from $7.386\!\times\!10^{-4}$
to $1.128\!\times\!10^{-3}$, because the relative cell weights change even at zero
multiplier regularization. For $A=I$, $k=0,1,2$ and $N=4,8,16$, the measured
ratios $[s(u_h,u_h)/s(Q_hu,Q_hu)]^{1/2}$ range from 0.694 to
0.740, consistent with \eqref{eq:cancel}.

\FloatBarrier

Tables~\ref{app:budgetI} and~\ref{app:budgetA} give every grid used in the sparse-factor comparison. $F$ counts entries in both LU factors, including both diagonals. The residual $R_h$ uses the Hessian of the corresponding method. The other columns give the cell errors $U_h=\|u-u_0\|_\Omega$, $U_{1,h}=\|\nabla_h(u-u_0)\|_\Omega$ and $U_{2,h}=\|D_h^2(u-u_0)\|_\Omega$. Enriched and smaller denote the two least-squares WG elements. The PD-WG and DG-LS formulations are described in Section~\ref{sec:factorwork}.

\begingroup\footnotesize\setlength{\tabcolsep}{3pt}
\begin{longtable}{@{}lrrrrrr@{}}
\caption{Candidate grids and measured factor counts for $A=I$.}\label{app:budgetI}\\
\hline
Method & $N_x\!\times\!N_y$ & $F$ & $R_h$ & $U_h$ & $U_{1,h}$ & $U_{2,h}$\\ \hline
\endfirsthead
\multicolumn{7}{l}{\itshape Table~\thetable\ (continued)}\\
\hline
Method & $N_x\!\times\!N_y$ & $F$ & $R_h$ & $U_h$ & $U_{1,h}$ & $U_{2,h}$\\ \hline
\endhead
\hline\endfoot
Enriched, $m=2$ & $4\!\times\!4$ & 203898 & $0.005319$ & $0.009048$ & $0.3622$ & $10.19$\\
Enriched, $m=2$ & $8\!\times\!8$ & 1222129 & $1.708\!\times\!10^{-4}$ & $0.001178$ & $0.09384$ & $5.236$\\
Enriched, $m=2$ & $12\!\times\!12$ & 3542763 & $2.261\!\times\!10^{-5}$ & $3.522\!\times\!10^{-4}$ & $0.04198$ & $3.509$\\
Enriched, $m=2$ & $16\!\times\!21$ & 10364683 & $2.179\!\times\!10^{-6}$ & $8.885\!\times\!10^{-5}$ & $0.01608$ & $2.175$\\
Smaller, $m=-2$ & $4\!\times\!4$ & 29328 & $9.775$ & $0.09117$ & $0.9029$ & $12.53$\\
Smaller, $m=-2$ & $8\!\times\!8$ & 158145 & $5.052$ & $0.02343$ & $0.2107$ & $5.829$\\
Smaller, $m=-2$ & $16\!\times\!16$ & 925637 & $2.547$ & $0.005789$ & $0.04825$ & $2.831$\\
Smaller, $m=-2$ & $26\!\times\!28$ & 3700587 & $1.481$ & $0.001901$ & $0.0158$ & $1.629$\\
Smaller, $m=-2$ & $34\!\times\!36$ & 7344255 & $1.148$ & $0.001143$ & $0.009494$ & $1.262$\\
Smaller, $m=-2$ & $36\!\times\!38$ & 8559875 & $1.087$ & $0.001025$ & $0.008512$ & $1.195$\\
Smaller, $m=-2$ & $38\!\times\!40$ & 8045341 & $1.032$ & $9.245\!\times\!10^{-4}$ & $0.007675$ & $1.135$\\
Smaller, $m=-2$ & $38\!\times\!42$ & 10209143 & $0.9939$ & $8.457\!\times\!10^{-4}$ & $0.007045$ & $1.09$\\
Smaller, $m=-2$ & $40\!\times\!40$ & 8570197 & $1.021$ & $9.164\!\times\!10^{-4}$ & $0.007586$ & $1.126$\\
Smaller, $m=-2$ & $40\!\times\!41$ & 10867868 & $1.001$ & $8.757\!\times\!10^{-4}$ & $0.007259$ & $1.103$\\
Smaller, $m=-2$ & $40\!\times\!42$ & 10994784 & $0.9825$ & $8.379\!\times\!10^{-4}$ & $0.006956$ & $1.08$\\
Smaller, $m=-2$ & $42\!\times\!40$ & 10740586 & $1.012$ & $9.092\!\times\!10^{-4}$ & $0.007509$ & $1.12$\\
Smaller, $m=-2$ & $42\!\times\!41$ & 9421313 & $0.9916$ & $8.686\!\times\!10^{-4}$ & $0.007182$ & $1.096$\\
Smaller, $m=-2$ & $42\!\times\!42$ & 9632477 & $0.9726$ & $8.309\!\times\!10^{-4}$ & $0.006879$ & $1.073$\\
Smaller, $m=-2$ & $42\!\times\!44$ & 11977909 & $0.9374$ & $7.629\!\times\!10^{-4}$ & $0.006333$ & $1.031$\\
Smaller, $m=-2$ & $44\!\times\!40$ & 11246093 & $1.003$ & $9.027\!\times\!10^{-4}$ & $0.007442$ & $1.116$\\
Smaller, $m=-2$ & $44\!\times\!44$ & 11065732 & $0.9284$ & $7.569\!\times\!10^{-4}$ & $0.006267$ & $1.024$\\
Enriched, $m=-2$ & $4\!\times\!4$ & 206332 & $1.163$ & $0.01629$ & $0.3519$ & $10.17$\\
Enriched, $m=-2$ & $8\!\times\!8$ & 1198848 & $0.5525$ & $0.003895$ & $0.09179$ & $5.246$\\
Enriched, $m=-2$ & $12\!\times\!12$ & 3427001 & $0.3612$ & $0.001719$ & $0.04114$ & $3.518$\\
Enriched, $m=-2$ & $16\!\times\!21$ & 9842532 & $0.1993$ & $6.271\!\times\!10^{-4}$ & $0.01592$ & $2.181$\\
PD-WG & $4\!\times\!4$ & 41766 & $2.254$ & $0.04959$ & $0.7267$ & $11.41$\\
PD-WG & $8\!\times\!8$ & 242145 & $0.5844$ & $0.006197$ & $0.1729$ & $5.571$\\
PD-WG & $16\!\times\!16$ & 1364079 & $0.1474$ & $7.552\!\times\!10^{-4}$ & $0.04238$ & $2.776$\\
PD-WG & $26\!\times\!28$ & 5124098 & $0.05008$ & $1.451\!\times\!10^{-4}$ & $0.01403$ & $1.604$\\
PD-WG & $34\!\times\!36$ & 10324320 & $0.03004$ & $6.745\!\times\!10^{-5}$ & $0.008437$ & $1.244$\\
DG-LS & $4\!\times\!4$ & 9256 & $9.791$ & $0.1115$ & $1.004$ & $12.8$\\
DG-LS & $16\!\times\!16$ & 379420 & $2.558$ & $0.0115$ & $0.08638$ & $2.894$\\
DG-LS & $32\!\times\!32$ & 2240372 & $1.282$ & $0.002988$ & $0.02239$ & $1.42$\\
DG-LS & $48\!\times\!48$ & 6555292 & $0.8552$ & $0.00134$ & $0.01005$ & $0.9428$\\
DG-LS & $54\!\times\!54$ & 8791304 & $0.7603$ & $0.00106$ & $0.007953$ & $0.8374$\\
DG-LS & $56\!\times\!56$ & 9389162 & $0.7331$ & $9.865\!\times\!10^{-4}$ & $0.007399$ & $0.8073$\\
DG-LS & $58\!\times\!58$ & 10436579 & $0.7079$ & $9.201\!\times\!10^{-4}$ & $0.0069$ & $0.7794$\\
DG-LS & $60\!\times\!60$ & 11188009 & $0.6843$ & $8.601\!\times\!10^{-4}$ & $0.006451$ & $0.7532$\\
\end{longtable}\endgroup

\begingroup\footnotesize\setlength{\tabcolsep}{3pt}
\begin{longtable}{@{}lrrrrrr@{}}
\caption{Candidate grids and measured factor counts for $A_{\rm aff}$.}\label{app:budgetA}\\
\hline
Method & $N_x\!\times\!N_y$ & $F$ & $R_h$ & $U_h$ & $U_{1,h}$ & $U_{2,h}$\\ \hline
\endfirsthead
\multicolumn{7}{l}{\itshape Table~\thetable\ (continued)}\\
\hline
Method & $N_x\!\times\!N_y$ & $F$ & $R_h$ & $U_h$ & $U_{1,h}$ & $U_{2,h}$\\ \hline
\endhead
\hline\endfoot
Enriched, $m=2$ & $4\!\times\!4$ & 308481 & $0.008401$ & $0.007674$ & $0.4038$ & $10.92$\\
Enriched, $m=2$ & $8\!\times\!8$ & 2233543 & $4.048\!\times\!10^{-5}$ & $9.969\!\times\!10^{-4}$ & $0.1046$ & $5.63$\\
Enriched, $m=2$ & $12\!\times\!12$ & 6583513 & $1.967\!\times\!10^{-6}$ & $2.998\!\times\!10^{-4}$ & $0.04678$ & $3.773$\\
Enriched, $m=2$ & $16\!\times\!21$ & 24949628 & $9.974\!\times\!10^{-8}$ & $7.309\!\times\!10^{-5}$ & $0.0181$ & $2.339$\\
Smaller, $m=-2$ & $4\!\times\!4$ & 35340 & $19.3$ & $0.1017$ & $1.461$ & $16.77$\\
Smaller, $m=-2$ & $8\!\times\!8$ & 237209 & $10.14$ & $0.02148$ & $0.2276$ & $5.988$\\
Smaller, $m=-2$ & $16\!\times\!16$ & 1474915 & $5.127$ & $0.005505$ & $0.04746$ & $2.87$\\
Smaller, $m=-2$ & $26\!\times\!28$ & 5316540 & $2.992$ & $0.001859$ & $0.01559$ & $1.663$\\
Smaller, $m=-2$ & $28\!\times\!28$ & 5778075 & $2.936$ & $0.001813$ & $0.01517$ & $1.634$\\
Smaller, $m=-2$ & $28\!\times\!30$ & 5835177 & $2.789$ & $0.001617$ & $0.01355$ & $1.55$\\
Smaller, $m=-2$ & $28\!\times\!32$ & 6539502 & $2.662$ & $0.001456$ & $0.01222$ & $1.481$\\
Smaller, $m=-2$ & $30\!\times\!30$ & 7118447 & $2.741$ & $0.00158$ & $0.0132$ & $1.525$\\
Smaller, $m=-2$ & $30\!\times\!32$ & 6942281 & $2.612$ & $0.00142$ & $0.01188$ & $1.451$\\
Smaller, $m=-2$ & $34\!\times\!36$ & 9475436 & $2.318$ & $0.001119$ & $0.009353$ & $1.287$\\
Enriched, $m=-2$ & $4\!\times\!4$ & 307393 & $1.263$ & $0.009904$ & $0.3523$ & $10.13$\\
Enriched, $m=-2$ & $8\!\times\!8$ & 2239256 & $0.4528$ & $0.00171$ & $0.09175$ & $5.207$\\
Enriched, $m=-2$ & $12\!\times\!12$ & 6608205 & $0.2651$ & $6.667\!\times\!10^{-4}$ & $0.04105$ & $3.488$\\
Enriched, $m=-2$ & $16\!\times\!21$ & 25062356 & $0.1274$ & $2.080\!\times\!10^{-4}$ & $0.0158$ & $2.147$\\
PD-WG & $4\!\times\!4$ & 41156 & $4.748$ & $0.04984$ & $0.7419$ & $11.39$\\
PD-WG & $8\!\times\!8$ & 305612 & $1.233$ & $0.006228$ & $0.1781$ & $5.641$\\
PD-WG & $16\!\times\!16$ & 1613452 & $0.3114$ & $7.670\!\times\!10^{-4}$ & $0.04384$ & $2.822$\\
PD-WG & $26\!\times\!28$ & 6224504 & $0.1061$ & $1.494\!\times\!10^{-4}$ & $0.01449$ & $1.643$\\
PD-WG & $34\!\times\!36$ & 11774281 & $0.06362$ & $7.076\!\times\!10^{-5}$ & $0.008714$ & $1.272$\\
DG-LS & $4\!\times\!4$ & 10039 & $19.41$ & $0.1045$ & $1.075$ & $14.04$\\
DG-LS & $16\!\times\!16$ & 392956 & $5.127$ & $0.01037$ & $0.079$ & $2.925$\\
DG-LS & $32\!\times\!32$ & 2459290 & $2.57$ & $0.002681$ & $0.02017$ & $1.443$\\
DG-LS & $44\!\times\!44$ & 5550028 & $1.87$ & $0.001426$ & $0.01071$ & $1.047$\\
DG-LS & $46\!\times\!46$ & 6014428 & $1.789$ & $0.001306$ & $0.009807$ & $1.001$\\
DG-LS & $46\!\times\!48$ & 6511512 & $1.733$ & $0.001196$ & $0.009002$ & $0.967$\\
DG-LS & $48\!\times\!46$ & 6321828 & $1.771$ & $0.001311$ & $0.00983$ & $0.9939$\\
DG-LS & $48\!\times\!47$ & 6618636 & $1.742$ & $0.001254$ & $0.009405$ & $0.976$\\
DG-LS & $48\!\times\!48$ & 6776052 & $1.714$ & $0.0012$ & $0.009011$ & $0.9591$\\
DG-LS & $50\!\times\!50$ & 7551160 & $1.646$ & $0.001106$ & $0.008307$ & $0.9206$\\
\end{longtable}\endgroup

\section{Conditioning and condition estimates}\label{app:conditioning}

\textit{Face modes and singular values.} The bound \eqref{eq:condition}
uses only the constant test and is one-sided. For the two face modes
themselves the quotient ratios are 385 and 641 for $k=0$ and $1$ at
$N=2$ and $m=2$, compared with the bound 65. The natural-weight increase
at $k=1$ from $N=4$ to $8$ in Table~\ref{tab:conditioning} comes
primarily from the smaller singular value of the stack, which falls
from 0.318 to 0.136. The largest singular value changes
only from 164.01 to 164.13.

\textit{Rayleigh bounds at $N=32$.} A unit coefficient in the
tangential gradient mode of Legendre degree $k+2$ on a single
horizontal boundary edge gives $D\mathbf v=0$. Its Rayleigh quotient for
$H=D^\top D+\ell^8K$ is $\ell^8(\sqrt2)^7/(2k+5)$, since that reference
edge has length one and only one incident cell. For any unit vector
$\mathbf z$, $\lambda_{\max}(H)\ge\|D\mathbf z\|_2^2$. We use 32 power
steps with $D^\top D$ to choose $\mathbf z$. Each trial vector gives a
lower bound in exact arithmetic. The numerically evaluated bounds,
rounded down to two significant figures, are $2.8\times10^{15}$, $1.8\times10^{16}$,
and $9.2\times10^{16}$ for $k=0,1,2$, respectively. Multiplying the unrounded
quotient ratios by the binary64 unit roundoff $2^{-53}$ gives
0.32, 2.02, and 10.32, respectively.

\textit{Condition estimates in Tables~\ref{tab:corner}(b) and~\ref{tab:weights}.}
Both tables use ten Gauss points per coordinate for assembly. Column
sums give $\|\widetilde B\|_1$, and a one-column estimator using LU
and transpose solves gives
$\widehat\kappa_1=\|\widetilde B\|_1\operatorname{est}_1(\widetilde B^{-1})$.
Across 12 dense-inverse checks, the estimates reached at least
79\% of the values computed directly in binary64.
All 72 penalty-sweep solves had relative backward error below $9.8\times10^{-17}$.

On uniform triangles with $N=32$, $k=m=2$, the 10- and 12-point assemblies
give $3.04\!\times\!10^{4}$ and $2.72\!\times\!10^{4}$ in their native QR coordinates.
QR can reverse signs of the orthonormal residual basis. If $S$ aligns these
signs, then $\|\widetilde B_{10}-S\widetilde B_{12}S\|_1<
10^{-14}\|\widetilde B_{10}\|_1$. This sign change preserves the exact
condition number. With the estimator's all-ones starting vector in common
coordinates, both assemblies give $3.04\!\times\!10^{4}$ (Table~\ref{app:cond}).

On uniform triangles $h_T/\ell=\sqrt2$. Diagonal scaling removes
$(h_T/\ell)^{m-2}$ from $\Lambda_vK\Lambda_v$ and $\Lambda_\lambda D\Lambda_v$.
The multiplier block retains $-\tau\Lambda_\lambda^2$. At $N=32$ its
entries have magnitude below $10^{-6}$ for $m=0,2$, and the two estimates
for each $k$ agree to three significant figures.

\textit{Rank tests.} A singular value of the rectangular matrix $D$
counts toward its rank when it exceeds
$\max(\#\mathrm{rows},\#\mathrm{columns})\,\epsilon_{\rm mach}\sigma_{\max}$,
where $\epsilon_{\rm mach}=2^{-52}$.

\FloatBarrier

Table~\ref{app:cond} compares one-norm condition estimates on the scaled augmented system. The last column uses the order-10 signs for both QR bases. The matrix discrepancy is the relative one-norm after sign alignment.

\begingroup\footnotesize\setlength{\tabcolsep}{3pt}
\begin{longtable}{@{}rrrrrrrr@{}}
\caption{Condition estimates under coordinate sign changes.}\label{app:cond}\\
\hline
$N$ & $\gamma$ & $m$ & Sign flips & Discrepancy & Order 10 & Order 12 & 12 aligned\\ \hline
\endfirsthead
\multicolumn{8}{l}{\itshape Table~\thetable\ (continued)}\\
\hline
$N$ & $\gamma$ & $m$ & Sign flips & Discrepancy & Order 10 & Order 12 & 12 aligned\\ \hline
\endhead
\hline\endfoot
4 & 1 & -2 & 112 & $1.0\!\times\!10^{-15}$ & $2.191\!\times\!10^{4}$ & $2.449\!\times\!10^{4}$ & $2.191\!\times\!10^{4}$\\
4 & 1 & 2 & 112 & $9.9\!\times\!10^{-16}$ & $2.711\!\times\!10^{4}$ & $2.711\!\times\!10^{4}$ & $2.711\!\times\!10^{4}$\\
8 & 1 & -2 & 448 & $1.0\!\times\!10^{-15}$ & $2.193\!\times\!10^{4}$ & $2.458\!\times\!10^{4}$ & $2.193\!\times\!10^{4}$\\
8 & 1 & 2 & 448 & $9.9\!\times\!10^{-16}$ & $2.719\!\times\!10^{4}$ & $2.719\!\times\!10^{4}$ & $2.719\!\times\!10^{4}$\\
16 & 1 & -2 & 1792 & $1.0\!\times\!10^{-15}$ & $4.135\!\times\!10^{4}$ & $4.135\!\times\!10^{4}$ & $4.135\!\times\!10^{4}$\\
16 & 1 & 2 & 1792 & $9.9\!\times\!10^{-16}$ & $2.411\!\times\!10^{4}$ & $2.719\!\times\!10^{4}$ & $2.411\!\times\!10^{4}$\\
32 & 1 & -2 & 7168 & $1.0\!\times\!10^{-15}$ & $5.007\!\times\!10^{5}$ & $5.007\!\times\!10^{5}$ & $5.007\!\times\!10^{5}$\\
32 & 1 & 2 & 7168 & $9.9\!\times\!10^{-16}$ & $3.036\!\times\!10^{4}$ & $2.719\!\times\!10^{4}$ & $3.036\!\times\!10^{4}$\\
4 & 3 & -2 & 117 & $1.5\!\times\!10^{-13}$ & $7.836\!\times\!10^{5}$ & $8.336\!\times\!10^{5}$ & $7.836\!\times\!10^{5}$\\
4 & 3 & 2 & 117 & $1.3\!\times\!10^{-13}$ & $1.500\!\times\!10^{7}$ & $1.500\!\times\!10^{7}$ & $1.500\!\times\!10^{7}$\\
8 & 3 & -2 & 462 & $1.5\!\times\!10^{-13}$ & $8.055\!\times\!10^{5}$ & $8.571\!\times\!10^{5}$ & $8.055\!\times\!10^{5}$\\
8 & 3 & 2 & 462 & $1.3\!\times\!10^{-13}$ & $1.537\!\times\!10^{7}$ & $1.537\!\times\!10^{7}$ & $1.537\!\times\!10^{7}$\\
16 & 3 & -2 & 1863 & $1.4\!\times\!10^{-13}$ & $8.332\!\times\!10^{5}$ & $8.865\!\times\!10^{5}$ & $8.332\!\times\!10^{5}$\\
16 & 3 & 2 & 1863 & $1.3\!\times\!10^{-13}$ & $1.564\!\times\!10^{7}$ & $1.564\!\times\!10^{7}$ & $1.564\!\times\!10^{7}$\\
32 & 3 & -2 & 7519 & $1.4\!\times\!10^{-13}$ & $8.440\!\times\!10^{5}$ & $8.981\!\times\!10^{5}$ & $8.440\!\times\!10^{5}$\\
32 & 3 & 2 & 7519 & $1.3\!\times\!10^{-13}$ & $1.614\!\times\!10^{7}$ & $1.614\!\times\!10^{7}$ & $1.614\!\times\!10^{7}$\\
\end{longtable}\endgroup

\section{Coefficient jumps: cut cells and reassembly}\label{app:cut}

\textit{Fitted polygons.} At $N=32$ both independently assembled
residuals of the quadratic polygon problem are within
0.5\% of the degree-five lower bound $F_{5,h}$, and
the finest residual changes by 0.39\% on reassembly.

\textit{Uniform cut triangles with $m=2$.} On each cut triangle we represent the scalar
contraction in an orthonormal basis of $P_{k+2}$ on each of the two
pieces, then stack the residual moments and load moments. We apply a local singular value decomposition with
threshold $48\epsilon_{\rm mach}\sigma_{\max}$ to the $30\times48$
stacked moment matrix. All 30 singular values exceed the threshold on
every cut-cell type at $N=4,8,16,32$ in both the ten- and twelve-point
assemblies. The left orthogonal transformation rotates all 30 load and
residual coordinates together and preserves their squared norm. Cell and face unknowns are never added at the cut.
A coarsest-grid pivoted QR solve using all rows and twelve Gauss points
per coordinate agreed with the augmented solution to within
$1.8\times10^{-13}$ in relative coefficient norm. On the finest grid,
reassembly with twelve Gauss points and error evaluation with eighteen
points per coordinate changed $R_h$ by 0.0036\%. The four
cut-mesh condition estimates vary nonmonotonically and reach
$3.04\!\times\!10^{11}$ at $N=32$. Some retained directions are weak: at $N=32$
the smallest retained-to-largest local singular-value ratio over cut
cells is $1.469\!\times\!10^{-7}$, compared with $6.283\!\times\!10^{-3}$ over uncut cells.
These local ratios and the global one-norm estimates concern different
matrices.

\textit{Uncompressed check.} We checked the forward solution on the
uncompressed rectangular least-squares system. Orthogonal elimination
on neighboring groups of cells uses all cut-piece and face rows and
twelve-point assembly. Relative coefficient differences from the
ten-point augmented solve were $1.520\!\times\!10^{-10}$ at $N=16$ and $3.058\!\times\!10^{-9}$ at
$N=32$. On the latter grid the relative changes in the physical Hessian
error and scalar residual were $5.155\!\times\!10^{-9}$ and $1.261\!\times\!10^{-5}$. The rectangular
check uses neither normal equations nor the local SVD.

\textit{Uniform and graded cut triangles with $m=-2$.} In
Table~\ref{tab:cut}(b), clipping each triangle at $x=1/3$ and
triangulating its two pieces gives piecewise quartic moment rows
with twelve-point Gauss integration. The integrated areas sum to $1/3$
and $2/3$ on the two sides. A second assembly splits the integration
intervals into vertical strips at triangle vertices and at $x=1/3$,
uses fourteen-point quadrature directly on each strip, and solves
the rectangular least-squares problem by Householder QR. All global
unknowns belong to the original mesh in both calculations. The
largest relative discrepancies over the six meshes were below
$1.1\times10^{-13}$ for the cell Hessian error and $7.8\times10^{-13}$
for the coefficient vector. The denominator is the $L^2$ error of
the elementwise mean exact Hessian, which is the best Hessian of a
quadratic on each triangle. We checked both this denominator and the
cell Hessian error using fourteen- and eighteen-point rules.

\FloatBarrier

\begingroup\footnotesize\setlength{\tabcolsep}{3pt}
\begin{longtable}{@{}rrrrrrr@{}}
\caption{Locally refined planar meshes for the fitted $A_{\rm aff}$ test with $k=2$ and $m=-2$.}\label{app:local}\\
\hline
$N$ & Cells & $h/h_{\min}$ & $U_h$ & $\mathcal A_{2,h}$ & $U_{2,h}$ & $\rho_2$\\ \hline
\endfirsthead
\multicolumn{7}{l}{\itshape Table~\thetable\ (continued)}\\
\hline
$N$ & Cells & $h/h_{\min}$ & $U_h$ & $\mathcal A_{2,h}$ & $U_{2,h}$ & $\rho_2$\\ \hline
\endhead
\hline\endfoot
4 & 36 & $4$ & $0.00942515$ & $9.58962$ & $9.94073$ & $1.03661$\\
8 & 134 & $8$ & $0.00168785$ & $5.04108$ & $5.19723$ & $1.03097$\\
16 & 520 & $16$ & $3.53344\!\times\!10^{-4}$ & $2.54596$ & $2.6198$ & $1.029$\\
32 & 2058 & $32$ & $8.35607\!\times\!10^{-5}$ & $1.2758$ & $1.312$ & $1.02838$\\
\end{longtable}\endgroup

\section{Singular solutions}\label{app:singular}

\textit{Boundary singularity.} The solution in Section~\ref{sec:roughexp}
satisfies $u_{xx}=b(y)x^{-3/8}$, where $b(y)=(65/64)y(1-y)$.
For $0<t<1$, substituting $x'=xz$ in the one-dimensional $H^t$
seminorm of $x^{-3/8}$ gives a finite positive factor times
$\int_0^1 x^{-3/4-2t}\,dx$. Multiplication by $b(y)$ preserves the
threshold, since averaging against an interior test function in $y$
recovers the singular power. The other second derivatives belong to
$H^1(\Omega)$. Thus $u\in H^{2+t}$ for $0\le t<1/8$ and
$u\notin H^{2+1/8}$.

Put $\ell=1/N$, so $h=\sqrt{2}\,\ell$. The best quadratic Hessian
approximation is the cellwise mean of $D^2u$. Its squared error on
$0<x<\ell$ is at most $C\int_0^\ell x^{-3/4}\,dx$. On the other
cells, $|D^3u|\le Cx^{-11/8}$ and the cell Poincar\'e inequality give
$C\ell^2\int_\ell^1 x^{-11/4}\,dx$. Both are $O(\ell^{1/4})$.
Taking matrix traces also gives $F_{4,h}\le\sqrt{2}\,\mathcal A_{2,h}(u)$.

For the lower bounds use triangles with an edge on $x=0$ in
$1/4\le y\le3/4$. Along the middle half of each edge the horizontal
slices contain $(0,a)$, $a=\ell/4$, over a total $y$-length of at
least $1/8$ for small $\ell$. Scaling $x=at$ gives
$\operatorname{dist}_{L^2(0,a)}(x^{-3/8},P_j)=a^{1/8}d_j$,
where $d_j=\operatorname{dist}_{L^2(0,1)}(t^{-3/8},P_j)>0$ for
$j=0,4$. For $u_{xx}$ take $j=0$ ($d_0^2=36/25$).
For $f=b(y)x^{-3/8}+2x-2x^{13/8}$ each cell quartic restricts to
$P_4$ on the slice, $2x$ is reproduced, and
$\|2x^{13/8}\|_{L^2(0,a)}=O(a^{17/8})$. Since $b$ is bounded
away from zero there, integrating the squared slice bounds in $y$
gives $\mathcal A_{2,h}(u)\asymp h^{1/8}$ and $F_{4,h}\asymp h^{1/8}$.
Finally \eqref{eq:cancel} gives $F_{4,h}\le R_h\le F_{4,h}+E_h$,
and Theorem~\ref{thm:cellconstant} gives $E_h=O(h^{33/8})$.
Hence $R_h\asymp h^{1/8}$ for this example.

In the first column of squares we integrate
using $x=N^{-1}t^8$, including on nonvertical edges for the trace
projections. Volume integration slices each triangle vertically.
Independent runs use 44 and 52 Gauss points in the transformed variable
and 12 and 16 in the other variable and away from the singular column.

\textit{Corner singularity.} The experiment in Table~\ref{tab:corner}(a)
was assembled in physical coordinates. The calculation uses monomial bases
scaled by $h_T$, cellwise QR compression of the rectangular least-squares
rows, and a sparse augmented solve of the compressed system with
extended-precision refinement. On triangles with a vertex at the
origin, a Duffy rule collapsed at the origin with the substitution
$s=\sigma^2$ removes the endpoint behaviour of $r^{-1/2}$ and $r^{-1}$;
edges ending at the origin use the same substitution. Assembly uses 10
points per coordinate (24 near the origin); errors are evaluated with
14 (32) and independently with 18 (40) points, which agree to a
relative difference below $7.9\times10^{-10}$. The normalized residual of
the normal equations is below $5\times10^{-14}$ on all eight reference
meshes ($\gamma=1,3$ and $N=4,8,16,32$). The ratio of
diameter to inscribed-ball diameter is at most 9.7 on all
graded meshes and does not change with $N$. For $\gamma=1$, $A=I$ and the sine solution, the physical-coordinate
assembly agrees with the natural-weight reference calculation on uniform
quadratic triangles to at least ten significant digits in the cell errors.

The smaller-element test sets the value-trace,
gradient-trace and weak-Hessian degrees to two, one and zero. The
cell errors for the uniform sine control agree with the separate
reference-coordinate solver at $N=4,8$ to a relative tolerance of
$10^{-9}$. On the graded corner mesh at $N=32$, reassembling with
14 points per coordinate (32 at the singular vertex) changes the
computed cell $L^2$ and Hessian errors by less than $1.5\times10^{-10}$
in relative terms.

\textit{Matched smooth-solution comparison.} In Table~\ref{tab:corner}(b),
rectangular Householder QR uses unit-norm columns, order-16 assembly
and order-18 error integration in the original coordinates. One check
uses order-12 augmented LU with refinement. A second assembles the mesh,
weak Hessian, penalties and $P_4(T)$ load projection independently in
physical coordinates, using diameter-scaled cell monomials and monomial
face bases. The best Hessian is the cellwise mean of $D^2u$. For the
eleven $N\le16$ cases reported to four significant digits, the relative
differences in $U_{2,h}$ from QR are below $2.9\times10^{-9}$ and
$9.2\times10^{-7}$, respectively (Table~\ref{app:threeassembly}).

At $N=16$, $\gamma=3$, $m=2$, unscaled QR reaches its local rank threshold
on a corner cell. Column scaling restores numerical rank. Holding the
solution fixed and increasing the error integration order from 14 to 18
changes $U_{2,h}$ and $\mathcal A_{2,h}(u)$ by at most $10^{-12}$
in relative terms. Four QR runs, two reference-coordinate augmented solves,
and five physical-coordinate augmented solves give ratios from
2.86313 to 2.88817. All round to
2.9 (Table~\ref{app:solvers}).

At $N=32$, QR and the two augmented assemblies agree to the precision
shown in both uniform cases and in the graded $m=-2$ case. For
$\gamma=3$, $m=2$ the two reference-coordinate augmented solves round
to 1.115. The five binary64 physical-coordinate assemblies
give ratios from 1.156 to 1.686. At orders 16 and 20 the binary64 rectangular QR reached its local rank threshold even after column scaling.
Table~\ref{app:solvers} records each run, including the two QR rank checks.

For the starred ratio we assemble the same discrete problem using exact
rational polynomial moments on the reference triangle and its edges.
We integrate Taylor polynomials for the two cosines in the sine-product
load. For $N=32$ the absolute truncation bound for either cosine is below
$10^{-28}$. Affine transformations, matrix entries and refinement
residuals use a 64-bit significand. Binary64 LU supplies the correction
solves. Three runs cycle the reference vertex, use Cartesian or
normal--tangential face components, and take Taylor degrees 26, 32 and 29.
Their ratios differ by less than $10^{-10}$ in absolute value.
The moment assembly also reproduces the displayed graded $m=2$ ratios
at $N=4,8,16$ (Table~\ref{app:moments}).

\smallskip\noindent\textit{Stronger grading for the smooth sine problem.}
We repeat the smooth sine test of Table~\ref{tab:corner}(b) with
$\gamma=4$. Three moment calculations vary the vertex ordering, face
basis and Taylor order. For the assemblies recorded in Table~\ref{app:moments}, the largest
relative spread at a fixed $(N,m)$ is below $4.9\times10^{-8}$. At
$N=16$, $m=2$, all three moment ratios round to 1517.21. An independent physical-coordinate assembly uses binary64
quadrature. Table~\ref{app:stronggrading} gives natural-weight ratios
near $1.16$. With $m=2$ both assemblies give ratios above $3\,000$
at $N=4$ and $30\,000$ at $N=8$. At $N=16$ their natural-weight ratios
agree at the displayed precision, while their $m=2$ ratios differ
substantially. Tables~\ref{app:moments} and~\ref{app:physical} give the individual results.
\begin{table}[!htbp]\centering
\caption{Cell Hessian error relative to best approximation on the sine problem
with grading exponent $\gamma=4$.}\label{app:stronggrading}
\begin{tabular}{rrrrr}
\hline
$N$ & $h/h_{\min}$ & $m=-2$, moments & $m=2$, moments & $m=2$, physical\\
\hline
4 & 175 & 1.156 & $3.83\times10^{3}$ & $3.83\times10^{3}$\\
8 & 1695 & 1.161 & $3.54\times10^{4}$ & $3.55\times10^{4}$\\
16 & 14911 & 1.153 & $1.52\times10^{3}$ & $1.70\times10^{5}$\\
\hline
\end{tabular}
\end{table}

Table~\ref{app:local} lists the meshes and errors for the locally refined
$A_{\rm aff}$ test in Section~\ref{sec:quadratic}.

\FloatBarrier

\begingroup\footnotesize\setlength{\tabcolsep}{3pt}
\begin{longtable}{@{}rrrrrrr@{}}
\caption{Cell Hessian ratios from three assemblies on the smooth sine problem. Each entry is the output of the indicated assembly. At $N=16$, $\gamma=3$, $m=2$, only two significant figures agree across the checks in Table~\ref{app:solvers}.}\label{app:threeassembly}\\
\hline
$N$ & $\gamma$ & $m$ & $\mathcal A_{2,h}$ & QR & Augmented & Physical\\ \hline
\endfirsthead
\multicolumn{7}{l}{\itshape Table~\thetable\ (continued)}\\
\hline
$N$ & $\gamma$ & $m$ & $\mathcal A_{2,h}$ & QR & Augmented & Physical\\ \hline
\endhead
\hline\endfoot
4 & 1 & -2 & $9.77286$ & $1.04076$ & $1.04076$ & $1.04076$\\
4 & 1 & 2 & $9.77286$ & $1.04262$ & $1.04262$ & $1.04262$\\
8 & 1 & -2 & $5.05021$ & $1.03869$ & $1.03869$ & $1.03869$\\
8 & 1 & 2 & $5.05021$ & $1.03683$ & $1.03683$ & $1.03683$\\
16 & 1 & -2 & $2.54628$ & $1.03824$ & $1.03824$ & $1.03824$\\
16 & 1 & 2 & $2.54628$ & $1.03533$ & $1.03533$ & $1.03533$\\
4 & 3 & -2 & $14.45$ & $1.14567$ & $1.14567$ & $1.14567$\\
4 & 3 & 2 & $14.45$ & $292.136$ & $292.136$ & $292.136$\\
8 & 3 & -2 & $9.10648$ & $1.13655$ & $1.13655$ & $1.13655$\\
8 & 3 & 2 & $9.10648$ & $73.8222$ & $73.8222$ & $73.8221$\\
16 & 3 & -2 & $4.88817$ & $1.1167$ & $1.1167$ & $1.1167$\\
16 & 3 & 2 & $4.88817$ & $2.8711$ & $2.87089$ & $2.87486$\\
\end{longtable}\endgroup

\begingroup\footnotesize\setlength{\tabcolsep}{3pt}
\begin{longtable}{@{}rrrlrrr@{}}
\caption{Rectangular QR and binary64 augmented assemblies. Physical denotes the independent physical-coordinate assembly. A dash in the corner-order column means that a separate corner order was not used. Where QR reached its rank threshold, the calculation returned no ratio.}\label{app:solvers}\\
\hline
$N$ & $\gamma$ & $m$ & Assembly & Order & Corner & $\rho_2$\\ \hline
\endfirsthead
\multicolumn{7}{l}{\itshape Table~\thetable\ (continued)}\\
\hline
$N$ & $\gamma$ & $m$ & Assembly & Order & Corner & $\rho_2$\\ \hline
\endhead
\hline\endfoot
16 & 3 & 2 & Rectangular QR & 16 & \textemdash & $2.8711039$\\
16 & 3 & 2 & Augmented & 12 & \textemdash & $2.8708943$\\
16 & 3 & 2 & Physical & 14 & 24 & $2.8748592$\\
16 & 3 & 2 & Rectangular QR & 12 & \textemdash & $2.8675861$\\
16 & 3 & 2 & Rectangular QR & 18 & \textemdash & $2.8689878$\\
16 & 3 & 2 & Rectangular QR & 22 & \textemdash & $2.8719505$\\
16 & 3 & 2 & Augmented & 16 & \textemdash & $2.8708941$\\
16 & 3 & 2 & Physical & 12 & 20 & $2.87512$\\
16 & 3 & 2 & Physical & 16 & 26 & $2.863134$\\
16 & 3 & 2 & Physical & 18 & 28 & $2.8881743$\\
16 & 3 & 2 & Physical & 20 & 30 & $2.8650291$\\
32 & 1 & -2 & Rectangular QR & 16 & \textemdash & $1.0380889$\\
32 & 1 & -2 & Augmented & 12 & \textemdash & $1.0380889$\\
32 & 1 & -2 & Physical & 14 & 24 & $1.0380889$\\
32 & 1 & 2 & Rectangular QR & 16 & \textemdash & $1.0349142$\\
32 & 1 & 2 & Augmented & 12 & \textemdash & $1.0349143$\\
32 & 1 & 2 & Physical & 14 & 24 & $1.0349143$\\
32 & 3 & -2 & Rectangular QR & 16 & \textemdash & $1.1066592$\\
32 & 3 & -2 & Augmented & 12 & \textemdash & $1.1066592$\\
32 & 3 & -2 & Physical & 14 & 24 & $1.1066592$\\
32 & 3 & 2 & Rectangular QR & 16 & \textemdash & Rank threshold\\
32 & 3 & 2 & Augmented & 12 & \textemdash & $1.1152873$\\
32 & 3 & 2 & Physical & 14 & 24 & $1.1564588$\\
32 & 3 & 2 & Rectangular QR & 20 & \textemdash & Rank threshold\\
32 & 3 & 2 & Augmented & 16 & \textemdash & $1.1152871$\\
32 & 3 & 2 & Physical & 12 & 20 & $1.163384$\\
32 & 3 & 2 & Physical & 16 & 26 & $1.2486202$\\
32 & 3 & 2 & Physical & 18 & 28 & $1.6861905$\\
32 & 3 & 2 & Physical & 20 & 30 & $1.1859772$\\
\end{longtable}\endgroup

\begingroup\footnotesize\setlength{\tabcolsep}{3pt}
\begin{longtable}{@{}rrrcrrrr@{}}
\caption{Independent polynomial-moment assemblies using a 64-bit significand. NT indicates normal--tangential face components and C indicates Cartesian components. Cycle denotes the cyclic choice of the reference vertex. The last column gives the relative backward error of each recorded solve. Roundoff can affect this diagnostic and the last reported digits of the ratios.}\label{app:moments}\\
\hline
$N$ & $\gamma$ & $m$ & Cycle & Basis & Degree & $\rho_2$ & Backward\\ \hline
\endfirsthead
\multicolumn{8}{l}{\itshape Table~\thetable\ (continued)}\\
\hline
$N$ & $\gamma$ & $m$ & Cycle & Basis & Degree & $\rho_2$ & Backward\\ \hline
\endhead
\hline\endfoot
4 & 3 & -2 & 0 & NT & 40 & $1.14566756809$ & $2.44\!\times\!10^{-20}$\\
4 & 3 & 2 & 1 & C & 40 & $292.135621366$ & $1.67\!\times\!10^{-20}$\\
8 & 3 & 2 & 0 & NT & 28 & $73.8222001064$ & $2.07\!\times\!10^{-20}$\\
16 & 3 & 2 & 0 & NT & 27 & $2.87089427582$ & $3.25\!\times\!10^{-20}$\\
32 & 3 & 2 & 0 & NT & 26 & $1.11528731574$ & $5.87\!\times\!10^{-20}$\\
32 & 3 & 2 & 1 & C & 32 & $1.1152873158$ & $4.78\!\times\!10^{-20}$\\
32 & 3 & 2 & 2 & NT & 29 & $1.11528731579$ & $4.48\!\times\!10^{-20}$\\
32 & 3 & -2 & 0 & NT & 26 & $1.10665916637$ & $7.68\!\times\!10^{-20}$\\
4 & 4 & -2 & 0 & NT & 50 & $1.15636658552$ & $1.06\!\times\!10^{-20}$\\
4 & 4 & -2 & 1 & C & 56 & $1.15636658552$ & $1.39\!\times\!10^{-20}$\\
4 & 4 & -2 & 2 & NT & 53 & $1.15636658552$ & $1.97\!\times\!10^{-20}$\\
4 & 4 & 2 & 0 & NT & 50 & $3827.8372262$ & $2.13\!\times\!10^{-20}$\\
4 & 4 & 2 & 1 & C & 56 & $3827.8372262$ & $2.10\!\times\!10^{-20}$\\
4 & 4 & 2 & 2 & NT & 53 & $3827.8372262$ & $1.59\!\times\!10^{-20}$\\
8 & 4 & -2 & 0 & NT & 42 & $1.16115784502$ & $2.24\!\times\!10^{-20}$\\
8 & 4 & -2 & 1 & C & 48 & $1.16115784502$ & $2.30\!\times\!10^{-20}$\\
8 & 4 & -2 & 2 & NT & 45 & $1.16115784502$ & $1.98\!\times\!10^{-20}$\\
8 & 4 & 2 & 0 & NT & 42 & $3.53733287941\!\times\!10^{4}$ & $3.71\!\times\!10^{-20}$\\
8 & 4 & 2 & 1 & C & 48 & $3.53733287941\!\times\!10^{4}$ & $1.37\!\times\!10^{-20}$\\
8 & 4 & 2 & 2 & NT & 45 & $3.53733287941\!\times\!10^{4}$ & $1.96\!\times\!10^{-20}$\\
16 & 4 & -2 & 0 & NT & 34 & $1.15336815036$ & $3.33\!\times\!10^{-20}$\\
16 & 4 & -2 & 1 & C & 40 & $1.15336815036$ & $4.84\!\times\!10^{-20}$\\
16 & 4 & -2 & 2 & NT & 37 & $1.15336815036$ & $3.09\!\times\!10^{-20}$\\
16 & 4 & 2 & 0 & NT & 34 & $1517.20892389$ & $3.54\!\times\!10^{-20}$\\
16 & 4 & 2 & 1 & C & 40 & $1517.20893399$ & $2.19\!\times\!10^{-20}$\\
16 & 4 & 2 & 2 & NT & 37 & $1517.20886112$ & $3.95\!\times\!10^{-20}$\\
\end{longtable}\endgroup

\begingroup\footnotesize\setlength{\tabcolsep}{3pt}
\begin{longtable}{@{}rrrrrrr@{}}
\caption{Physical-coordinate quadrature with $\gamma=4$ on the smooth sine problem.}\label{app:physical}\\
\hline
$N$ & $m$ & Volume & Corner & $\mathcal A_{2,h}$ & $U_{2,h}$ & $\rho_2$\\ \hline
\endfirsthead
\multicolumn{7}{l}{\itshape Table~\thetable\ (continued)}\\
\hline
$N$ & $m$ & Volume & Corner & $\mathcal A_{2,h}$ & $U_{2,h}$ & $\rho_2$\\ \hline
\endhead
\hline\endfoot
4 & -2 & 14 & 24 & $16.41427$ & $18.98092$ & $1.156367$\\
4 & 2 & 14 & 24 & $16.41427$ & $6.283115\!\times\!10^{4}$ & $3827.836$\\
8 & -2 & 14 & 24 & $10.42698$ & $12.10737$ & $1.161158$\\
8 & 2 & 14 & 24 & $10.42698$ & $3.697766\!\times\!10^{5}$ & $3.546345\!\times\!10^{4}$\\
16 & -2 & 14 & 24 & $6.244296$ & $7.201972$ & $1.153368$\\
16 & 2 & 14 & 24 & $6.244296$ & $1.060807\!\times\!10^{6}$ & $1.698842\!\times\!10^{5}$\\
\end{longtable}\endgroup

\section{Three-dimensional checks}\label{app:tetra}

We first test the commuting identity on one reference tetrahedron using
$u=(1+x/2-5y/8+3z/4)^{k+4}$. The cell and four faces carry 230 and
332 scalar coefficients in total for $k=2$ and $3$, respectively,
before assembly. The weak-Hessian test spaces have dimensions 35 and
56 per component. We project all three fields, reconstruct all nine
Hessian components and compare with the analytic Hessian using a
separate integration rule. The larger of the two relative $L^2$ errors
was of order $10^{-12}$ in the reference run.

For a global test take $u(x)=\prod_{i=1}^3 x_i(1-x_i)$ on the unit
cube with $A=I$, $f=\Delta u$, $k=0$, and $m=2$. Split each of the
$N^3$ Cartesian cubes into the six tetrahedra obtained by permuting
the three coordinate directions. Value and Cartesian gradient
traces are shared across every interior face. For $N=1,2,3$, the
augmented dimensions were 408, 2904, 9396. The residual fell from
$1.492\!\times\!10^{-1}$ to $2.212\!\times\!10^{-3}$ and the cell $L^2$ error from
$4.638\!\times\!10^{-3}$ to $2.118\!\times\!10^{-3}$. On the same scaled matrices, restarted
GMRES with threshold incomplete LU took 3, 4, 5 iterations at
relative residual tolerance $10^{-10}$ (drop tolerance $10^{-4}$,
fill factor 30, restart 60). The finest incomplete factors contained
about 1.64 million stored entries, counting both factor diagonals as in Figure~\ref{fig:factorwork}. These small solves check
global face assembly and provide a comparison with direct LU.
They leave the iteration count and memory cost on larger meshes open.

For the quadratic natural-weight element in Table~\ref{tab:cubequadratic},
each tetrahedron carries ten cell coefficients and 35 moments of the
contracted weak Hessian. Each face carries ten cubic value coefficients and
fifteen quartic coefficients for each Cartesian gradient component.
Only exterior value traces are prescribed. We use orthonormal face
bases in a common vertex ordering. The trace block in the augmented
system is then diagonal, so we eliminate the free face variables,
solve for the cell coefficients and residual moments, and recover the
traces. In panel (a) at $N=5$ this reduces the system dimension from
$121\,500$ to $33\,750$.
At $N=2$ we also factor the complete augmented matrix.
The two solves agree to within $10^{-13}$ in relative
coefficient norm and relative Hessian error.

The Duffy rules use seven Gauss points per coordinate for assembly and
nine for errors. Repeating the $N=5$ solve with nine and eleven points,
respectively, changes each reported error and the Hessian ratio by
less than $10^{-12}$ in relative terms. For an independent
check of the best approximation, $\|D^2u\|_\Omega^2=8/225$.
Subtracting the sum of the squared cell-mean Hessians, weighted by
cell volume, gives $\mathcal A_{2,h}(u)^2$. We evaluate each
polynomial mean in rational arithmetic. On all four grids the two
evaluations of $\mathcal A_{2,h}(u)$ agree to relative accuracy
$10^{-12}$.

\textit{Locally graded cube with an anisotropic jump.} Each of the six
tetrahedra of the corner cube has vertices $0,a,b,c$, with the three
rays ordered lexicographically. On one layer set
$a'=a/2$, $b'=b/2$, $c'=c/2$. Use the three tetrahedra
$(a',a,b,c)$, $(a',b',b,c)$ and $(a',b',c',c)$ between the outer
face and the inner one, and repeat inside $(0,a',b',c')$. The common
ordering gives matching diagonals on shared faces. The mesh therefore
remains conforming. Each layer adds eighteen tetrahedra to the mesh.
All are scaled copies from a fixed set of reference shapes. The
largest diameter-to-inradius ratio is below 18.2 on every level.
The interface $x_1=x_2$ is a union of faces. The sum of the tetrahedron
volumes on each side, computed in integer lattice coordinates, is $1/2$.

For the cell map $x=x_T+s_T z$, take $x_T$ as the first vertex and
$s_T$ as the largest extent along a coordinate axis. Let $r_T=Ns_T$. All face-gradient
unknowns represent physical gradients divided by $N$. In reference
coordinates their traces acquire a factor $r_T$, and the local
objective has weight $1/r_T$ after a common scaling. In the
weak-derivative formula the value-trace flux uses
$(A n)\cdot\nabla\varphi$ and the gradient trace is paired with
$(A n)\varphi$. The load is integrated from the analytic expression for
$A:D^2u$ on each side. Elimination gives 45 unknowns per tetrahedron,
or $97\,470$ on the finest grid. For these graded solves we
order cell blocks by geometric separators before sparse LU. After
recovering the traces we check the full augmented equations.

On the coarsest graded mesh we also solve the full augmented system.
The relative coefficient discrepancy is below $10^{-13}$.
On the finest grid, raising the assembly and error orders from $7,9$ to
$9,11$ changes the cell and Hessian errors by less than $10^{-11}$
in relative terms. Independent barycentric polynomial moments reproduce
the best-approximation denominator on all six levels to relative
accuracy $10^{-12}$. Projecting the exact cell values and shared
traces on a separate quadrature rule reproduces the assembled forcing
moments to relative accuracy $10^{-11}$ on the coarsest and
finest grids.

\smallskip\noindent\textit{A corner-singular solution with the same coefficient jump.}
On the unit cube set $u(x)=r^{-9/4}\prod_{i=1}^3x_i(1-x_i)$, with
$r=|x|_2$, $u(0)=0$, and $f=A:D^2u$ for the two tensors of
Table~\ref{tab:cubequadratic}(b). The solution has zero boundary trace.
Since $|D^2u|\le C r^{-5/4}$ and $\int_0^1 r^{-1/2}\,dr<\infty$,
$u\in H^2(\Omega)\cap H^1_0(\Omega)$ and $f\in L^2(\Omega)$.
Adding $N-1$ nested corner layers preserves the maximum mesh diameter.
Table~\ref{app:cornertable} gives the physical Hessian error $U_{2,h}$
and its ratio $\rho_2$ to the error of the cellwise mean Hessian.
\begin{table}[!htbp]\centering
\caption{Corner singularity in three dimensions. The uniform and
corner-refined meshes use the same fitted anisotropic jump, $k=2$ and $m=-2$.}
\label{app:cornertable}
\begin{tabular}{r|rrr|rrr}
\hline
& \multicolumn{3}{c|}{Uniform} & \multicolumn{3}{c}{Corner-refined}\\
$N$ & Cells & $U_{2,h}$ & $\rho_2$ & Cells & $U_{2,h}$ & $\rho_2$\\
\hline
2 & 48 & 1.2397 & 1.020 & 66 & 1.1577 & 1.024\\
3 & 162 & 1.1753 & 1.021 & 198 & 1.0320 & 1.035\\
4 & 384 & 1.1246 & 1.021 & 438 & 0.9435 & 1.045\\
5 & 750 & 1.0833 & 1.022 & 822 & 0.8798 & 1.054\\
6 & 1296 & 1.0487 & 1.022 & 1386 & 0.8326 & 1.061\\
7 & 2058 & 1.0190 & 1.022 & 2166 & 0.7966 & 1.066\\
\hline
\end{tabular}
\end{table}
On the six tetrahedra at the origin we integrate along rays to the
opposite face with $\rho=t^4$ and radial factor $\rho^2\,d\rho$.
Complex-step differentiation of the gradient checks the analytic Hessian.
Increasing the matrix, load and error Gauss orders from $(6,10,14)$ to
$(8,14,18)$ changes $U_{2,h}$ and its denominator by less than
$10^{-7}$ in relative terms on all twelve meshes
(Table~\ref{app:cubepair}).

\FloatBarrier

\begingroup\footnotesize\setlength{\tabcolsep}{3pt}
\begin{longtable}{@{}rrrrrrr@{}}
\caption{Independent integration on tetrahedra for the corner singularity. Subscripts 1 and 2 denote matrix, load and error Gauss orders $(6,10,14)$ and $(8,14,18)$, respectively. $B=\mathcal A_{2,h}(u)$ and $E=U_{2,h}$.}\label{app:cubepair}\\
\hline
$N$ & Layers & Cells & $E_1$ & $E_2$ & $B_1$ & $B_2$\\ \hline
\endfirsthead
\multicolumn{7}{l}{\itshape Table~\thetable\ (continued)}\\
\hline
$N$ & Layers & Cells & $E_1$ & $E_2$ & $B_1$ & $B_2$\\ \hline
\endhead
\hline\endfoot
2 & 0 & 48 & $1.239714415$ & $1.239714391$ & $1.215998852$ & $1.215998852$\\
2 & 1 & 66 & $1.15774557$ & $1.157745581$ & $1.130279654$ & $1.130279654$\\
3 & 0 & 162 & $1.175289661$ & $1.175289677$ & $1.151391315$ & $1.151391315$\\
3 & 2 & 198 & $1.031993712$ & $1.031993714$ & $0.9973399305$ & $0.9973399305$\\
4 & 0 & 384 & $1.124622683$ & $1.124622696$ & $1.101168901$ & $1.101168901$\\
4 & 3 & 438 & $0.9434652608$ & $0.9434652618$ & $0.9027482655$ & $0.9027482655$\\
5 & 0 & 750 & $1.083319556$ & $1.083319566$ & $1.060408844$ & $1.060408844$\\
5 & 4 & 822 & $0.879799992$ & $0.8797999926$ & $0.8347820575$ & $0.8347820574$\\
6 & 0 & 1296 & $1.048696139$ & $1.048696146$ & $1.026315437$ & $1.026315437$\\
6 & 5 & 1386 & $0.8326342016$ & $0.832634202$ & $0.7848471724$ & $0.7848471723$\\
7 & 0 & 2058 & $1.019036797$ & $1.019036802$ & $0.9971476861$ & $0.9971476861$\\
7 & 6 & 2166 & $0.7966465758$ & $0.7966465761$ & $0.7472215959$ & $0.7472215958$\\
\end{longtable}\endgroup
\FloatBarrier

\end{document}